%% file: main.tex
\documentclass{amsart}

\usepackage{amsmath,amssymb,amsthm,mathtools}
\usepackage[T1]{fontenc}
\usepackage{lmodern}
\usepackage{microtype}
\usepackage[hidelinks]{hyperref}
\newtheorem{theorem}{Theorem}[section]
\newtheorem{proposition}[theorem]{Proposition}
\newtheorem{corollary}[theorem]{Corollary}
\newtheorem{lemma}[theorem]{Lemma}
\theoremstyle{definition}
\newtheorem{definition}[theorem]{Definition}
\newtheorem{example}[theorem]{Example}
\theoremstyle{remark}
\newtheorem{remark}[theorem]{Remark}

\newtheorem*{theoremA}{Theorem A}
\newtheorem*{theoremB}{Theorem B}
\newtheorem*{theoremC}{Theorem C}
\newtheorem*{theoremD}{Theorem D}
\newtheorem*{theoremE}{Theorem E}
\newtheorem*{theoremF}{Theorem F}
\newtheorem*{theoremG}{Theorem G}

\theoremstyle{plain}
\newtheorem*{importproposition}{Proposition}
\newtheorem*{importlemma}{Lemma}
\theoremstyle{definition}
\newtheorem*{importdefinition}{Definition}
\theoremstyle{remark}

\DeclareMathOperator{\Tot}{Tot}
\DeclareMathOperator{\im}{im}
\DeclareMathOperator{\Hom}{Hom}
\DeclareMathOperator{\Alb}{Alb}
\DeclareMathOperator{\PBSB}{PBSB}
\DeclareMathOperator{\Bl}{Bl}

\hypersetup{
  pdftitle={Analytic Scissors and the Non-Kähler Barcode},
  pdfauthor={Ludmil Katzarkov; Kyoung-Seog Lee; Ernesto Lupercio; Laurent Meersseman},
  pdfsubject={Grothendieck rings, analytic Bittner presentations, non-Kahler double complexes, and zero divisors},
  pdfkeywords={Grothendieck ring; complex analytic space; Bittner theorem; non-Kahler geometry; Dolbeault double complex; Frolicher spectral sequence; LVM manifold; zero divisor}
}

\numberwithin{equation}{section}

\begin{document}

\date{}
\title[Analytic Scissors and Barcodes]{Analytic Scissors and the Non-K\"ahler Barcode}

\author[L. Katzarkov]{Ludmil Katzarkov}
\address{Simons Center for Geometry and Physics, Stony Brook University, Stony Brook, NY 11794-3636, USA}
\email{ludmil.katzarkov@scgp.stonybrook.edu}

\author[K.-S. Lee]{Kyoung-Seog Lee}
\address{Department of Mathematics, Pohang University of Science and Technology (POSTECH), 77 Cheongam-Ro, Nam-Gu, Pohang, Gyeongbuk 37673, Republic of Korea}
\email{kyoungseog@postech.ac.kr}

\author[E. Lupercio]{Ernesto Lupercio}
\address{Departamento de Matem\'aticas, Centro de Investigaci\'on y de Estudios Avanzados del Instituto Polit\'ecnico Nacional (CINVESTAV--IPN), Av. Instituto Polit\'ecnico Nacional 2508, San Pedro Zacatenco, Ciudad de M\'exico 07360, Mexico}
\email{lupercio@math.cinvestav.mx}
\thanks{Corresponding author: Ernesto Lupercio.}

\author[L. Meersseman]{Laurent Meersseman}
\address{LAREMA, UMR CNRS 6093, Universit\'e d'Angers, 2 boulevard Lavoisier, 49045 Angers Cedex 01, France}
\email{laurent.meersseman@univ-angers.fr}


\begin{abstract}
We give a Bittner presentation of the scissors ring $R_{\mathrm{an}}$
of analytic-constructible spaces definable in a fixed o-minimal expansion
$\mathcal R\supseteq\mathbb R_{\mathrm{an}}$.  Smooth compact complex
manifolds generate the ring, with relations given by disjoint unions
and blow-ups along smooth centres.  We prove the analytic Larsen--Lunts
isomorphism
\[
 R_{\mathrm{an}}/\bigl(I_{\mathrm{nor}}^{\mathrm{cpt}}+(\mathbb L)\bigr)
 \cong \mathbb Z[\PBSB_{\mathcal R}^{\mathrm{cpt}}].
\]
Here $\mathbb L=[\mathbb C]$ and $I_{\mathrm{nor}}^{\mathrm{cpt}}$ is
generated by the projective-bundle defects of normal bundles of smooth
centres in smooth compact manifolds.  The monoid on the right identifies
connected smooth compact definable complex manifolds up to bimeromorphism
and projective-bundle replacement.  We exhibit a projective bundle over a
compact complex torus which is not stably bimeromorphic to its base.

Stelzig's product and blow-up formulas for the Dolbeault double complex
give a ring homomorphism on $R_{\mathrm{an}}$, the non-K\"ahler barcode.
On smooth compact manifolds it records how the two Hodge filtrations
meet on de Rham cohomology.  It distinguishes two of Chen's nilmanifolds
with identical Betti, Dolbeault, Bott--Chern and Aeppli numbers and
identical dimensions on every Fr\"olicher page.  We also construct absolute
zero divisors among compact non-K\"ahler manifolds and relative zero
divisors from the elliptic fibration of a Hopf surface.
\end{abstract}

\maketitle
\section{Introduction}

Can cutting and pasting distinguish two compact complex manifolds whose
usual cohomological dimensions agree?  Consider two compact complex
threefolds $X_+$ and $X_-$ in Chen's family of nilmanifolds
\cite{ChenNilmanifolds}.  They have the same Betti, Dolbeault, Bott--Chern,
and Aeppli numbers, and the same dimensions on every Fr\"olicher page.
On $X_+$, a holomorphic two-form and its complex conjugate represent the
same nonzero de Rham class up to sign.  On $X_-$, the corresponding form
and its conjugate represent two independent classes.

We prove that this distinction survives cutting and pasting
(Theorem~\ref{thm:equal-shadows-distinct-classes}).

There is a second question.  What remains of a compact complex manifold
if, in addition to cutting and pasting, we allow bimeromorphic
modifications?  For algebraic varieties the theorem of Larsen and Lunts
\cite{LarsenLunts2003} leads to stable birational equivalence.  In complex
analytic geometry even a $\mathbf P^1$-bundle over a torus can fail to be
stably bimeromorphic to its base.

To see why this matters, write the scissor relation for a closed analytic
subspace $Z\subset X$ as
\[
 [X]=[Z]+[X\setminus Z].
\]
Blowing up a smooth centre replaces it by the projectivization of its
normal bundle and leaves its complement unchanged.  An additive
invariant unchanged by blow-ups must therefore take the same value on
the centre and the exceptional divisor.  Every holomorphic vector bundle
of positive rank on a smooth compact manifold occurs as such a normal
bundle.  Theorem~E identifies the quotient in which these replacements
and bimeromorphic modifications are allowed.

Both questions turn on the same presentation of the analytic scissors
ring.  It tells us which relations a bimeromorphic invariant must satisfy.
It also lets us use differential forms on smooth compact manifolds to
distinguish $[X_+]$ from $[X_-]$, even though a sequence of cuts may
pass through singular or noncompact spaces.

\subsection{Analytic scissors and compact geometry}

In algebraic geometry, Bittner's theorem presents the scissors ring in
characteristic zero by smooth complete varieties and the relation for
blowing up a smooth centre \cite{Bittner2004}.  If a compactification of
an open variety is changed by a blow-up on its boundary, the exceptional
divisor contributes once to the compactification and once to the
boundary.  Those two contributions cancel.  Weak factorization compares
compactifications by a sequence of such modifications \cite{AKMW2002}.

In the analytic setting, one must first say which open spaces admit this
argument.  The affine line sits inside the projective line with one
point at infinity.  The unit disc in the same affine chart has a boundary
circle, along which there is no complex divisor to resolve.  We work with
spaces built out of complements of closed complex analytic subsets in
compact analytic spaces, keeping track of the definable structure on each
complement.

Fix an o-minimal expansion $\mathcal R\supseteq\mathbb R_{\mathrm{an}}$.
We call such a complement, with its fixed $\mathcal R$-definable analytic
structure, a \emph{basic} space.  We take the complement to be dense
in each component of the compactification.  We allow finite filtrations by closed
definable analytic subspaces whose successive differences are basic.
The spaces so obtained form the category $\mathsf{AC}_{\mathcal R}$ of
analytic-constructible spaces.  We can refine the filtration so that
the pieces are smooth.  For each smooth basic piece $U$ we can then
choose a compactification
\[
 U=M\setminus D
\]
with $M$ smooth and compact and $D$ a reduced simple normal-crossing
divisor.

Why should different choices give the same answer?  For two such
compactifications of $U$, take the closure of the graph of the identity
of $U$ in their product.  Definability ensures that the closure is
analytic, even along the boundary.  Resolving it gives a common smooth
compactification \cite{PeterzilStarchenko,DefinableResolution}.
Analytic weak factorization now compares the two models by blow-ups and
blow-downs along smooth centres in the boundary.  At every step the
open set is still $U$.  Thus the cancellation described above applies
throughout the comparison.

Write $R_{\mathrm{an}}=K_0^{\mathrm{sc}}(\mathsf{AC}_{\mathcal R})$
for the resulting scissors ring and $\mathbb L=[\mathbb C]$ for the
Lefschetz class.  In the compact presentation $\mathcal B_{\mathrm{an}}$,
blowing up a smooth centre $Z$ in a smooth compact manifold $M$ imposes
the relation
\[
 [\Bl_Z M]-[\mathbf P(N_{Z/M})]=[M]-[Z].
\]
Indeed, the blow-up replaces $Z$ by the projectivized normal bundle
and preserves its complement.  The two intermediate presentations use smooth strata and
compactifications with normal-crossing boundary.

\begin{theoremA}[Analytic Bittner presentation]
There are canonical isomorphisms of commutative unital rings
\[
K_0^{\mathrm{sc}}(\mathsf{AC}_{\mathcal R})
\cong
K_0^{\mathrm{sm}}(\mathsf{AC}_{\mathcal R})
\cong
K_0^{\mathrm{gp}}(\mathsf{AC}_{\mathcal R})
\cong
\mathcal B_{\mathrm{an}}.
\]
Let
\[
X=\coprod_{a\in A}U_a,
\qquad
U_a=M_a\setminus D_a,
\qquad
D_a=\bigcup_{i=1}^{r_a}D_{a,i},
\]
be a finite smooth-basic frontier stratification with good compactifications, and put
\[
D_{a,I}=\bigcap_{i\in I}D_{a,i},
\qquad
D_{a,\varnothing}=M_a.
\]
The inverse compact presentation is
\[
[X]
\longmapsto
\sum_{a\in A}\sum_{I\subseteq[r_a]}
(-1)^{|I|}[D_{a,I}].
\]
This class is independent of the frontier stratification, the compactifications, the resolutions, the graph comparisons, and the weak factorizations.
\end{theoremA}

Thus an invariant of smooth compact manifolds extends uniquely to an
additive invariant on $R_{\mathrm{an}}$ if it is additive under disjoint
union and satisfies the blow-up relation.  If it also satisfies the
K\"unneth formula and takes the point to the unit, its extension is a
ring homomorphism.

We shall use two variants of Theorem~A.  For mixed Hodge theory we
restrict the compact manifolds to Fujiki class $\mathcal C$.  The
modifications, centres and boundary strata used in the proof remain
in this class.  We obtain a compact presentation of the corresponding
ring $R_{\mathcal C}$ and a natural homomorphism
\[
\iota_{\mathcal C}:R_{\mathcal C}\longrightarrow R_{\mathrm{an}}
\]
whose injectivity is open.

For families we keep the maps to a separated base $S$ and take products
over $S$.  Smooth scissors still agree with ordinary scissors.  If $S$
is compact, the relative ring has the compact presentation
\[
K_0^{\mathrm{sc}}(/S)
\cong
K_0^{\mathrm{sm}}(/S)
\cong
K_0^{\mathrm{gp}}(/S)
\cong
\mathcal B_{\mathrm{an}}(S).
\]
Here multiplication comes from the reduced fibre product over $S$.
For noncompact $S$ the analogous presentation by sources proper over
$S$ requires the finite relative completion and factorization property
$(\mathrm{RCF})_S$ of Appendix~\ref{app:rcf-condition}.

\subsection{The non-K\"ahler barcode}

To apply Theorem~A to differential forms we need to know how products
and blow-ups affect the Dolbeault double complex of a smooth compact
complex manifold $M$,
\[
\mathcal A_M^{\bullet,\bullet}
=
\bigl(\mathcal A^{\bullet,\bullet}(M),\partial,\bar\partial\bigr).
\]
Taking $\bar\partial$-cohomology gives the first Fr\"olicher page.
The two differentials together determine the later pages and the
relative position of the filtrations by holomorphic and antiholomorphic
degree on de Rham cohomology.  It is the relative position that
distinguishes $X_+$ from $X_-$.

By Stelzig's decomposition theorem, every bounded double complex over
$\mathbb C$ is a direct sum of squares and zigzags.  If both first pages
are finite-dimensional, only finitely many zigzags occur, even though
there may be infinitely many squares.  This applies to $\mathcal A_M$.
Discarding its squares leaves a finite double complex, unique up to
isomorphism \cite[Theorem~1.1 and Proposition~1.32]{StelzigDoubleComplexes}.

Squares disappear under $E_1$-equivalence.  The zigzags in the first
quadrant form an additive basis of the resulting effective ring $R_1^+$
of finite-dimensional bounded double complexes
\cite[Definition~10, Proposition~11, Theorem~17, and Corollary~18]{Stelzig2019}.
To multiply two basis elements, tensor their double complexes and
discard the squares.  A zigzag with just one vertex is a dot.  For
the dot in bidegree $(1,1)$ we write
\[
\tau=[D_{1,1}].
\]
Multiplication by $\tau$ shifts each
zigzag by $(1,1)$.  We shall want to divide out by the ideal $(\tau)$.
In the Laurent version of the ring $\tau$ is already invertible, so
this quotient would be zero.

For smooth compact $M,N$ and a holomorphic bundle $E$ of rank $r\geq1$
on $M$, Stelzig's formulas \cite{StelzigBlowup,StelzigDoubleComplexes}
give
\[
[\mathcal A_{M\times N}]_1
=
[\mathcal A_M]_1[\mathcal A_N]_1,
\]
\[
[\mathcal A_{\mathbf P(E)}]_1
=
(1+\tau+\cdots+\tau^{r-1})[\mathcal A_M]_1,
\]
and, for a smooth centre $Z\subset M$ of codimension $c\geq1$,
\[
[\mathcal A_{\operatorname{Bl}_Z M}]_1
=
[\mathcal A_M]_1
+
(\tau+\cdots+\tau^{c-1})[\mathcal A_Z]_1.
\]
Apply the projective-bundle
formula to the normal bundle of $Z$.  Subtracting the class of the
exceptional divisor from that of the blow-up leaves exactly
$[\mathcal A_M]_1-[\mathcal A_Z]_1$, as required by Theorem~A.

Stelzig also proposed using this relation to define a virtual Dolbeault
double complex for singular compact spaces and for compactifiable spaces
with a fixed equivalence class of compactifications
\cite[Remark~13]{StelzigBlowup}.  Theorem~A gives this construction
on the entire definable scissors ring.  It proves independence of the
compactifications and stratifications and gives a unique ring
homomorphism extending $M\mapsto[\mathcal A_M]_1$.  We call this
homomorphism $\mu_{\mathrm{bar}}$ the \emph{non-K\"ahler barcode}.

On restricting the compact generators to Fujiki class $\mathcal C$,
we can apply the same argument to the Hodge Euler class.

\begin{theoremB}[Hodge and barcode realizations]
On $R_{\mathcal C}$ there is a virtual compact-support Hodge realization
\[
\chi^{\mathrm{vir}}_{\mathrm{Hdg},c}:
R_{\mathcal C}
\longrightarrow
K_0(\mathsf{MHS}_{\mathbb Q}),
\qquad
\chi^{\mathrm{vir}}_{\mathrm{Hdg},c}(\mathbb L)
=
[\mathbb Q(-1)].
\]
If $X$ is basic and admits a compact witness of class $\mathcal C$,
then, even when $X$ is singular,
\[
 \chi^{\mathrm{vir}}_{\mathrm{Hdg},c}([X])
 =\sum_k(-1)^k[H_c^k(X,\mathbb Q)]
\]
with Fujiki's mixed Hodge structures.  For a space given by a finite
filtration with such strata, the virtual class is the sum of their
compact-support Euler classes.

There is also a unique unital ring homomorphism
\[
\mu_{\mathrm{bar}}:
R_{\mathrm{an}}
\longrightarrow
R_1^+,
\qquad
\mu_{\mathrm{bar}}(\mathbb L)=\tau,
\]
whose value on a smooth compact manifold is $[\mathcal A_M]_1$.  For a smooth-basic frontier stratification as in Theorem~A,
\[
\mu_{\mathrm{bar}}([X])
=
\sum_{a\in A}\sum_{I\subseteq[r_a]}
(-1)^{|I|}[\mathcal A_{D_{a,I}}]_1.
\]
If $X$ is nonempty, then
\[
\mu_{\mathrm{bar}}([X])\neq0.
\]
The map $\mathbb Z[t]\to R_{\mathrm{an}}$, $t\mapsto\mathbb L$, is injective
since the dots $\mu_{\mathrm{bar}}(\mathbb L^m)=[D_{m,m}]$ are linearly independent.
\end{theoremB}

On a smooth compact manifold we can exhibit a finite double complex
whose class is the barcode.  On singular or noncompact spaces we may
need a formal difference.  For instance,
\[
\mu_{\mathrm{bar}}([\mathbb C^*])
=
\tau-1.
\]
Indeed, deleting the origin from $\mathbb C$ subtracts the class of a
point from $\tau$.  The coefficient $-1$ of the dot in bidegree $(0,0)$
precludes a representation by a single double complex.

Taking dimensions on the first page recovers the unsigned virtual Dolbeault polynomial
\[
H_{\mathrm{Dol}}^{\mathrm{vir}}:
R_{\mathrm{an}}
\longrightarrow
\mathbb Z[u,v].
\]
On a compact complex manifold it is the ordinary unsigned Dolbeault polynomial.  On an algebraic variety $V$ it satisfies
\[
H_{\mathrm{Dol}}^{\mathrm{vir}}([V];u,v)
=
E_c(V;-u,-v),
\]
where $E_c$ is the compact-support Hodge--Deligne polynomial.  The polynomial forgets the shapes and orientations of the zigzags, which remain visible in the barcode.

We can read the multiplicities of the zigzags directly from cohomology
\cite{StelzigCohomologicalInvariants}.  The dots count the dimensions
of the image of the natural map from Bott--Chern to Aeppli cohomology.
The multiplicity of an oriented even zigzag with $2r$ vertices is
the rank of a differential on page $r$ of one of the two Fr\"olicher
spectral sequences.  An odd zigzag carries one de Rham class.  Its
endpoints tell us how far that class lies in each of the two
filtrations.

Consider the forms in the opening paragraph.  On $X_+$ their classes
are represented at the ends of a single zigzag
\[
 (0,2)\longleftarrow(0,1)\longrightarrow(1,1)
       \longleftarrow(1,0)\longrightarrow(2,0).
\]
In this summand each of the two degree-one vertices gives a relation
between its neighbours in degree two.  The two ends thus represent
the same class up to a choice of sign.  On $X_-$ the corresponding
zigzags are
\[
 (0,2)\longleftarrow(0,1)\longrightarrow(1,1)
 \qquad\text{and}\qquad
 (1,1)\longleftarrow(1,0)\longrightarrow(2,0).
\]
The two vertices of bidegree $(1,1)$ now belong to different
summands.  The end classes are independent.  How, then, can the
second Betti numbers agree?  After cancelling the common summands,
we find on $X_+$ an additional dot in bidegree $(1,1)$.  It supplies
the second of the two remaining degree-two classes.  The common
summands contribute six more on either manifold, so $b_2=8$ on both.
We compute the full difference in
Theorem~\ref{thm:equal-shadows-distinct-classes}.

\begin{theoremC}[Zigzags, Fr\"olicher pages, and the Tate boundary]
Every element of $R_1^+$ has a unique expansion in dots, oriented even zigzags, and odd zigzags of length at least three.  Tensor product followed by minimalization gives the ring product in $R_1^+$.

For each $r\geq1$, including $r=\infty$, there is a compatible unital ring homomorphism
\[
\mu_r:R_{\mathrm{an}}\longrightarrow R_r^+.
\]
Passage from page $r$ to page $r+1$ removes exactly the two orientations of the even zigzags of length $2r$.  On a compact manifold their coefficients are the ranks of the two page-$r$ differentials.

Writing $\tau_r$ for the image of the Tate dot, the identities $\mu_r(\mathbb L)=\tau_r$ induce compatible quotient homomorphisms
\[
\overline\mu_r:
R_{\mathrm{an}}/(\mathbb L)
\longrightarrow
R_r^+/(\tau_r).
\]
For smooth compact manifolds these quotient classes are invariant under bimeromorphism, projective-bundle replacement, and stable bimeromorphism.
\end{theoremC}

A zigzag visible on page $r$ lies in the image of multiplication
by $\tau_r$ precisely
when all its vertices are strictly inside the first quadrant.
The visible zigzags meeting either axis therefore form an additive
basis of $R_r^+/(\tau_r)$.  Stelzig proved bimeromorphic invariance
of these multiplicities on compact manifolds
\cite[Corollary~27]{Stelzig2019}.  A difference along the axes obstructs
stable bimeromorphism.  Equality there need not imply equality in
$R_{\mathrm{an}}/(\mathbb L)$.

\subsection{Bundle defects and stable geometry}

For a holomorphic vector bundle on a smooth compact base, the barcode
takes the same value on its projectivization as on the product of the
base and the projective fibre.  Does this equality already hold in
the scissors ring?  The algebraic projective-bundle formula rests on
Zariski local triviality.  The open sets that trivialize a holomorphic bundle in the Euclidean
topology need not be available for cutting and pasting.  We measure
the discrepancy for the total space and the projectivization separately.

For a bundle $E\to X$ of rank $r\geq1$, set
\[
\nu(E)
=
[\operatorname{Tot}(E)]-\mathbb L^r[X]
\]
whenever the total space belongs to the source category, and
\[
\delta(E)
=
[\mathbf P(E)]-(1+\mathbb L+\cdots+\mathbb L^{r-1})[X]
\]
whenever the projectivization belongs to the source category.  We may
therefore be able to form one of the two defects without knowing
whether the other is defined.

The tautological line relates the two defects.  The complement of $\mathbf P(E)$ in $\mathbf P(E\oplus\mathbf 1)$ is the total space of $E$, and deleting the zero sections identifies the punctured total spaces of $E$ and $\mathcal O_{\mathbf P(E)}(-1)$.  Applying the scissor relation to these two descriptions gives the identities below.

\begin{theoremD}[Bundle defects and analytic blow-ups]
Whenever all displayed classes are defined,
\[
(\mathbb L-1)\delta(E)
=
\nu(E)-
\nu\!\left(\mathcal O_{\mathbf P(E)}(-1)\right).
\]
Let $X$ be a smooth basic object of $\mathsf{AZ}_{\mathcal R}$, and let
$Z\subset X$ be a closed definable complex submanifold of constant
codimension $c\geq1$.  In particular, $X$ may be a compact complex
manifold.  With $E_Z=\mathbf P(N_{Z/X})$, one has in $R_{\mathrm{an}}$
\[
[\operatorname{Bl}_Z X]-[X]
=
(\mathbb L+\cdots+\mathbb L^{c-1})[Z]
+
\delta(N_{Z/X}).
\]
In the projective-bundle quotient this becomes
\[
[\operatorname{Bl}_Z X]-\mathbb L[E_Z]
=
[X]-\mathbb L^c[Z].
\]
\end{theoremD}

Modulo $\mathbb L$ the difference between a blow-up and its base is
$\delta(N_{Z/X})$.  To realize a given positive-rank bundle $E$ on a
smooth compact $X$ as a normal bundle, take the section of
$\mathbf P(E\oplus\mathbf 1)$ defined by the trivial summand.  Its
normal bundle is $\operatorname{Hom}(\mathbf 1,E)=E$.

Let $I_{\mathrm{nor}}^{\mathrm{cpt}}$ be the ideal generated by
$\delta(N_{Z/X})$ for smooth closed centres in smooth compact
manifolds.  Write $\PBSB_{\mathcal R}^{\mathrm{cpt}}$ for the monoid of
connected smooth compact definable complex manifolds modulo the
product-compatible equivalence generated by bimeromorphisms and the
relations
\[
\mathbf P(E)\sim X\qquad (\operatorname{rank} E\geq1).
\]

\begin{theoremE}[Analytic Larsen--Lunts theorem]
There is a canonical isomorphism
\[
R_{\mathrm{an}}/
\bigl(I_{\mathrm{nor}}^{\mathrm{cpt}}+(\mathbb L)\bigr)
\cong
\mathbb Z[\PBSB_{\mathcal R}^{\mathrm{cpt}}].
\]
The same statement holds internally in Fujiki class $\mathcal C$.
\end{theoremE}

Here is the bundle mentioned at the outset.  Take a compact complex
torus $T$ of dimension at least two with $\operatorname{NS}(T)=0$
and $a(T)=0$.  For a non-torsion $L\in\operatorname{Pic}^0(T)$ put
$P=\mathbf P_T(\mathcal O_T\oplus L)$.  The monoid in Theorem~E
identifies $P$ with $T$.  Yet the only stabilizations of equal dimension
have different algebraic dimensions, given by
\[
 a(P\times\mathbf P^k)=k,\qquad
 a(T\times\mathbf P^{k+1})=k+1.
\]
Thus ordinary stable bimeromorphism would separate the centre of a
blow-up from its exceptional divisor
(Theorem~\ref{thm:ordinary-sbim-too-fine}).

For smooth projective varieties this equivalence still detects ordinary
stable birational classes.  In particular, the difference $\Theta_{\mathrm{an}}$
of the two Calabi--Yau threefolds of Ito--Miura--Okawa--Ueda remains
nonzero after analytification, although $\mathbb L\Theta_{\mathrm{an}}=0$
(Corollary~\ref{cor:theta-analytic-survival}).

\subsection{Non-K\"ahler zigzags and the LVM rank wall}

Compact manifolds in Fujiki class $\mathcal C$ satisfy the $\partial\bar\partial$-lemma.  Their double complexes decompose into dots and squares, and the squares vanish in $R_1^+$.  Hence the comparison image of $R_{\mathcal C}$ lies in the dot subring
\[
\mathbb Z[\rho,\upsilon],
\qquad
\rho=[D_{0,1}],
\qquad
\upsilon=[D_{1,0}].
\]
Already on a scalar primary Hopf surface two longer zigzags occur.
Its finite Vaisman bicomplex splits as
\[
D_{0,0}\oplus L^-\oplus L^+\oplus D_{2,2},
\]
where $L^-$ and $L^+$ are primitive length-three odd zigzags of opposite orientation.

For the LVM manifolds of L\'opez de Medrano, Verjovsky, and Meersseman,
even the first page can vary with the complex structure on a fixed smooth
manifold \cite{LopezVerjovsky,Meersseman}.  The visible polytope describes
the smooth model in the examples below.  The indispensable weights,
those occurring with nonzero coordinate at every point of the defining
open set, also enter the Dolbeault calculation.  Their differences give
the matrix $B_\Lambda$ in the next theorem.  At full rank,
$\Gamma_\Lambda$ is the deck lattice of the covering in
Section~\ref{sec:lvm-rank-wall}, and $K_I$ is the subcomplex induced on $I$.

\begin{theoremF}[Hopf separation and the LVM rank wall]
The barcode takes the image of $R_{\mathcal C}$ into the subring
generated by dots,
\[
\mu_{\mathrm{bar}}(\im\iota_{\mathcal C})
\subseteq
\mathbb Z[\rho,\upsilon].
\]
For a scalar primary Hopf surface $H_\alpha$,
\[
[H_\alpha]\notin\im\iota_{\mathcal C}.
\]
The classes $\mathbb L^m[H_\alpha]$, $m\geq0$, are linearly independent modulo this image.

Let $X_\Lambda$ be an admissible minimally stable polytopal LVM manifold
whose visible polytope has dimension $d\geq1$.  Let $K$ be its visible
simplicial sphere on $N$ vertices and $B_\Lambda$ its indispensable
$m\times m$ complex matrix.  For $\det B_\Lambda\neq0$ and $0\leq p,q\leq N$, the
Dolbeault--Hochster theorem \cite[Theorem~13.11]{KatzarkovLeeLupercioMeerssemanDolbeaultHochster}
gives
\[
H^q(X_\Lambda,\Omega^p_{X_\Lambda})
\cong
\bigoplus_{\substack{I\subseteq[N],\ |I|=p\\
                         0\leq a\leq d,\ 0\leq s\leq m,\ a+s=q}}
\widetilde H^{a-1}(K_I;\mathbb C)
\otimes
\Lambda^s\Hom_{\mathbb Z}(\Gamma_\Lambda,\mathbb C).
\]
In this class, full rank is equivalent to the curvature map being an
isomorphism, to $h^{1,0}(X_\Lambda)=0$, and to degeneration of the
Fr\"olicher spectral sequence at $E_1$
\cite[Theorem~13.13]{KatzarkovLeeLupercioMeerssemanDolbeaultHochster}.
For $\delta=m-\operatorname{rank}_{\mathbb C} B_\Lambda>0$, the degree-one
identity $h^{1,0}+h^{0,1}=m+\delta>b_1=m$ already rules out
$E_1$-degeneration
\cite[Theorem~11.13]{KatzarkovLeeLupercioMeerssemanDolbeaultHochster}.
The rank-deficient and full-rank realizations of the visible square have
distinct Hodge diamonds on the same smooth moment-angle--torus model
\cite[Theorems~2.6 and~4.4 and Propositions~12.1--12.2]{KatzarkovLeeLupercioMeerssemanDolbeaultHochster}.
\end{theoremF}

Our earlier work \cite{KatzarkovLeeLupercioMeerssemanPNAS} describes
the stable range by a discrete diagonal quotient.  Numerical stability
alone does not ensure such a presentation.  The two realizations of
the square have the same polygon and stability parameter, yet $h^{1,0}$
is $1$ in one and $0$ in the other.
The hexagon shows that even at full rank a coefficient needs correction.

We recall the two polynomial corrections recorded in
\cite[\S19, p.~90, footnote~1]{KatzarkovLeeLupercioMeerssemanDolbeaultHochster}.
For $\ell\geq4$, formulas~(8)--(9) use a
normalized polygon polynomial.  With $s_\ell=\ell(\ell-3)/2$, that
polynomial is $P_{\ell-4}(u)/s_\ell$ in the notation of
Proposition~\ref{prop:polygonal-recursion}.  Indeed, summing the
induced-subgraph counts of Theorem~\ref{thm:full-rank-polygonal} gives
\[
 u^2P_{\ell-4}(u)
 =1+u^\ell-\bigl(1+(2-\ell)u+u^2\bigr)(1+u)^{\ell-2}.
\]
Accordingly, the initial numerator term $2u$ in the closed expression
printed after~(8) should read $2u^\ell$.  Equation~(12) makes a separate
substitution of $(1+u)^{\ell-4}$ for the normalized polynomial.  For the
full-rank hexagon this predicts $9u^2(1+u)^2=9u^2+18u^3+9u^4$.  The
induced-subgraph count gives $9u^2+16u^3+9u^4$.

\subsection{Zero divisors}

Corollary~\ref{cor:theta-analytic-survival} shows that $\mathbb L$
annihilates a nonzero difference of smooth projective threefolds.  We now obtain examples from compact
non-K\"ahler manifolds.  Poonen used the Albanese variety to detect a
failure of cancellation in the algebraic Grothendieck ring
\cite[Theorem~1 and \S\S4--5]{Poonen2002}.  We start with Shioda's
elliptic curves $E_1\not\cong E_2$ and $E_3$, for which
$E_1\times E_3\cong E_2\times E_3$ \cite[Example~III]{Shioda1977}.
Multiplying each curve by the same scalar Hopf surface gives compact
non-K\"ahler LVM manifolds with the same failure of cancellation.
Here the barcode cannot distinguish the first two manifolds, since
all elliptic curves have the same barcode.  Their compact Albanese
tori, however, recover $E_1$ and $E_2$.

We can instead fix an elliptic curve and compare two fibrations
over the projective line with that fibre.  A scalar Hopf surface
$H_\alpha$ is a torsor over $\mathbf P^1$ under the elliptic curve
$E_\alpha=\mathbb C^*/\alpha^{\mathbb Z}$.  Write
$h_\alpha=[H_\alpha\to\mathbf P^1]$ for its relative class and set
\[
 \Delta_\alpha=[E_\alpha\times\mathbf P^1\to\mathbf P^1]-h_\alpha .
\]
The torsor becomes trivial after pullback to itself, so $h_\alpha$
annihilates $\Delta_\alpha$.  The question is whether the ring can
distinguish the two fibrations, whose fibres are all isomorphic.
Liu and Sebag studied the corresponding question for torsors under
abelian varieties over fields of characteristic zero
\cite[Corollary~9]{LiuSebag}.  We use the torsor identity
$X\times A\cong X\times X$ for an $A$-torsor $X$ over a field.
It is the pullback to $X$ that trivializes the torsor.

\begin{theoremG}[Absolute and relative zero divisors]
There exist compact definable non-K\"ahler LVM manifolds $X_1,X_2,X_3$ such that
\[
[X_3]\neq0,
\qquad
[X_1]-[X_2]\neq0,
\qquad
[X_3]([X_1]-[X_2])=0
\]
in $R_{\mathrm{an}}$.  Hence $R_{\mathrm{an}}$ is not an integral domain.

In the relative ring
\[
R(\mathbf P^1)
=
K_0^{\mathrm{sc}}(\mathsf{AC}_{\mathcal R}/\mathbf P^1)
\]
one has
\[
h_\alpha\neq0,
\qquad
\Delta_\alpha\neq0,
\qquad
h_\alpha\Delta_\alpha=0.
\]
More generally, let $S$ be a separated base in the fixed-definable
category.  If $X,Y\to S$ are principal torsors under one commutative
group object $J\to S$, in the sense of
Definition~\ref{def:principal-definable-torsor}, then
\[
([X]-[Y])([X]+[Y]-[J])=0
\]
in $R(S)$.
\end{theoremG}

The Hopf surface contributes two length-three zigzags, whereas the
product $E_\alpha\times\mathbf P^1$ contributes only dots.  Thus even the
total spaces have different barcodes.  Forgetting the maps to
$\mathbf P^1$ detects both factors in the relative example.  It
does not preserve their product.  In fact the two resulting classes
have nonzero product in the absolute ring.

\subsection{Proofs and applications}

Sections~2--5 prove Theorem~A.  The main geometric step is to compare
compactifications while keeping their common open part fixed.
Section~6 applies the compact presentation within Fujiki class
$\mathcal C$.  For a basic space, even a singular one, resolution and
the relative cohomology sequence identify its virtual Hodge class with
the alternating class of its compactly supported cohomology.  The
descent condition in Section~6.3 concerns the finer problem of
constructing functorial mixed Hodge complexes.  The barcode uses
only the extension principle of Theorem~\ref{thm:universal-realization}.

Sections~7--9 construct the barcode homomorphism,
and Section~10 describes its coefficients and the two minimal
presentations given by the ABC and BCA constructions.  Sections~11
and~12 describe what remains on successive Fr\"olicher pages and
modulo the Tate dot.  One feature of
the construction is already visible on a compactification.  A stratum
of largest dimension contributes a top-degree dot that none of its
boundary terms can cancel.  This proves nonvanishing for every
nonempty space.  Sections~13--15 return to the source ring and prove
the projective-bundle-stable quotient theorem.

Section~16 computes the Hopf and nilmanifold barcodes, including the
degree-two distinction with which we began.  Section~17 asks how much
of the Dolbeault polynomial the visible polytope determines.
Sections~18--21 give the absolute and relative zero divisors of
Theorem~G.  Section~23 considers a possible refinement of the barcode
using the Bott--Chern/Aeppli pairing and explains why the resulting
Frobenius algebra fails the product and blow-up tests.

Two questions about zero divisors remain.  In Section~22 a line bundle
of order five gives a class $\beta$ with $(\mathbb L-1)\beta=0$.
Is $\beta$ nonzero?  More generally, do the zero divisors of
$R_{\mathrm{an}}$ form an ideal?  Section~24 explains the connection
between these questions.  Appendices~A--E give details of the
geometric comparisons and the calculations on differential forms.

We use $\mathbf P(E)$ for the bundle of lines in $E$, with tautological
line $\mathcal O_{\mathbf P(E)}(-1)$, and $R(S)$ for the relative
scissors ring over $S$.

\part{Analytic scissors and their realizations}

\section{Analytic-constructible spaces}
\label{sec:analytic-constructible}

If $U=\overline U\setminus D$ is the complement of a closed analytic subspace in a compactification, then $[U]=[\overline U]-[D]$. We take such opens, with their fixed definable analytic structures, as the basic pieces of the scissors ring.

Throughout the paper, $\mathcal R$ is a fixed o-minimal expansion of $\mathbb R_{\mathrm{an}}$, and parameters are allowed.  All analytic spaces are reduced, separated, finite-dimensional, and countable at infinity; morphisms are $\mathcal R$-definable holomorphic maps, and products and fibre products carry their reduced analytic structures.

\subsection{Analytic-Zariski objects}

\begin{definition}
\label{def:basic-analytic-zariski}
A \emph{basic analytic-Zariski object} is a fixed $\mathcal R$-definable analytic space $U$ admitting an $\mathcal R$-definable open immersion
\[
 j:U\hookrightarrow \overline U
\]
into a compact reduced $\mathcal R$-definable analytic space such that
\[
 U=\overline U\setminus D
\]
for a reduced closed $\mathcal R$-definable analytic subspace $D\subseteq\overline U$.  The open set $U$ is required to be dense in every irreducible component of $\overline U$.  We denote the resulting category by $\mathsf{AZ}_{\mathcal R}$.
\end{definition}

The compactification and its boundary show that $U$ belongs to $\mathsf{AZ}_{\mathcal R}$. The object is $U$ with its fixed definable analytic structure. We may discard any irreducible component of $\overline U$ contained in $D$, which accounts for the density condition.

For example, the inclusion of a coordinate disc in $\mathbf P^1$ is definable, but its complement has interior.  A proper closed analytic subset of $\mathbf P^1$ is finite, so this inclusion cannot serve as a compactification witness.

To cut a basic open along a closed analytic subspace, we first take the closure of the cut in a compact witness.

\begin{theorem}[Closure across an analytic boundary]
\label{thm:analytic-boundary-closure}
Let $X$ be a reduced $\mathcal R$-definable analytic space, let $D\subseteq X$ be a reduced closed $\mathcal R$-definable analytic subspace, and let
\[
 A\subseteq X\setminus D
\]
be a reduced closed $\mathcal R$-definable analytic subspace.  The topological closure $\overline A^{\,X}$ carries a canonical reduced closed $\mathcal R$-definable analytic structure, and
\[
 \overline A^{\,X}\cap(X\setminus D)=A.
\]
No purity or dimension hypothesis is required.
\end{theorem}

\begin{proof}
The assertion is local.  After a definable closed analytic embedding into a complex manifold, Peterzil--Starchenko's definable Remmert--Stein theorem gives the closure across $D$ without a dimension hypothesis \cite[Theorem~4.4]{PeterzilStarchenko}.  Definability of topological closure and uniqueness of the reduced analytic structure allow the local closures to glue.  Closedness of $A$ in $X\setminus D$ gives the final equality.  Proposition~\ref{prop:app-finite-analytic-closure} records the local form used below.
\end{proof}

This closure controls both pieces of a closed cut.

\begin{proposition}[Basic cuts]
\label{prop:basic-cuts}
Let $U=\overline U\setminus D$ be basic and let $Z\subseteq U$ be a reduced closed $\mathcal R$-definable analytic subspace.  Then $Z$ and $U\setminus Z$ belong to $\mathsf{AZ}_{\mathcal R}$.
\end{proposition}

\begin{proof}
Let $\overline Z$ be the reduced analytic closure of $Z$ in $\overline U$.  Theorem~\ref{thm:analytic-boundary-closure} gives
\[
 Z=\overline Z\setminus(\overline Z\cap D).
\]
This is a compact analytic-Zariski presentation of $Z$.

Set $F=(D\cup\overline Z)_{\mathrm{red}}$.  The complement is
\[
 U\setminus Z=\overline U\setminus F.
\]
Remove from $\overline U$ every irreducible component contained in $F$.  The union $\overline W$ of the remaining components is compact and analytic, and
\[
 U\setminus Z
 =
 \overline W\setminus(F\cap\overline W).
\]
The complement is dense in every component of $\overline W$.
\end{proof}

Products of basic objects remain basic.  If $U=\overline U\setminus D$ and $V=\overline V\setminus E$, then
\[
 U\times^{\mathrm{red}}V
 =
 (\overline U\times\overline V)_{\mathrm{red}}
 \setminus
 \bigl((D\times\overline V)\cup(\overline U\times E)\bigr)_{\mathrm{red}}.
\]
We shall use these product compactifications to extend multiplicative invariants from compact manifolds.

\subsection{The analytic-constructible category}

Successive closed cuts let us work with a space for which we have compact witnesses only on the pieces. We require these pieces to occur in a finite filtration.

\begin{definition}
\label{def:analytic-constructible}
An $\mathcal R$-definable analytic space $X$ is \emph{analytic-constructible} if it admits a finite filtration
\[
 \varnothing=X_{-1}\subseteq X_0\subseteq\cdots\subseteq X_n=X
\]
by reduced closed $\mathcal R$-definable analytic subspaces such that
\[
 X_i\setminus X_{i-1}\in\mathsf{AZ}_{\mathcal R}
\]
for every $i$.  The full category of these spaces is denoted by $\mathsf{AC}_{\mathcal R}$.
\end{definition}

We require such a filtration to exist. Its choice is no part of the object. An isomorphism between two objects is a definable biholomorphism of the underlying definable analytic spaces.

\begin{proposition}[Closure properties]
\label{prop:AC-closure}
The category $\mathsf{AC}_{\mathcal R}$ contains the empty space and a point and is closed under finite coproducts, finite reduced products, reduced closed $\mathcal R$-definable analytic subspaces, and their complements.  If
\[
 X\longrightarrow S\longleftarrow Y
\]
are morphisms with $S$ separated, then the reduced fibre product $X\times_S^{\mathrm{red}}Y$ belongs to $\mathsf{AC}_{\mathcal R}$.
\end{proposition}

\begin{proof}
Finite coproducts are obtained by concatenating filtrations.  Product filtrations have successive pieces given by finite disjoint unions of products of basic pieces, and the product formula above makes each such product basic.

For a closed analytic subspace $Z\subseteq X$, intersect $Z$ with a defining filtration of $X$.  Each new piece is a closed analytic cut of a basic piece and hence is basic by Proposition~\ref{prop:basic-cuts}.  The induced filtration of $X\setminus Z$ is obtained from the complementary basic cuts.  Finally, a reduced fibre product is the inverse image of the closed diagonal of $S$ inside the reduced product $X\times^{\mathrm{red}}Y$.
\end{proof}

The same argument shows that a finite analytic-Zariski stratification of an object may be refined without leaving the category.  The proof of the Bittner theorem requires the strata to be smooth and to satisfy the frontier condition.

\begin{definition}
\label{def:frontier-stratification}
A finite partition
\[
 X=\coprod_{\alpha\in A}S_\alpha
\]
into smooth $\mathcal R$-definable analytic subspaces locally closed
in the analytic Zariski topology is a \emph{smooth analytic frontier
stratification} if
\[
 S_\beta\cap\overline{S_\alpha}^{\,X}\neq\varnothing
 \quad\Longrightarrow\quad
 S_\beta\subseteq\overline{S_\alpha}^{\,X}.
\]
It is \emph{basic} if every $S_\alpha$ lies in $\mathsf{AZ}_{\mathcal R}$.
\end{definition}

\begin{theorem}[Smooth frontier stratification]
\label{thm:smooth-frontier}
Every object of $\mathsf{AC}_{\mathcal R}$ admits a finite smooth basic frontier stratification compatible with any prescribed finite family of analytic-Zariski locally closed definable subspaces.  Every finite family of such stratifications admits a common finite smooth basic frontier refinement.
\end{theorem}

\begin{proof}
Fix a filtration of $X$ by closed analytic subspaces whose successive differences are basic.  Together with this filtration, take the closed ambient parts and boundaries of the prescribed locally closed sets.  Proposition~\ref{prop:app-compatible-smooth-refinement} closes these finite data under analytic intersection, irreducible components, and singular loci.  The strata are the regular open parts indexed by the resulting finite closure poset.

Each stratum lies in one successive difference of the fixed filtration. Within that basic piece it is obtained by two closed analytic cuts, so it too is basic by Proposition~\ref{prop:basic-cuts}. The inclusions among the closures give the frontier condition. For several stratifications, carry out the same construction with all their strata and the fixed filtration. Each resulting stratum lies in a single stratum of each original partition, as required.
\end{proof}

Intersections of smooth strata can be singular. The smooth surfaces $z=0$ and $z=xy$ in $\mathbb C^3$ meet in the crossing $z=xy=0$. On this intersection, take the origin as one stratum and the two punctured axes as the other two. Theorem~\ref{thm:smooth-frontier} gives a compatible smooth refinement for any finite family.

We shall use common refinements to compare sums over two different partitions into smooth strata. Appendix~\ref{app:definable-analytic-compactification} gives the closure and refinement arguments.

\section{Compactifications and graph comparison}
\label{sec:compactifications}

Two compactifications of the same smooth basic open can have different boundary strata.  To compare the alternating sums of their classes, we start with the identity map of the open.  Its graph has an analytic closure in the product of the two compact witnesses.

\subsection{Graphs at infinity}

A \emph{definable modification} is a proper definable holomorphic map which is an isomorphism over an open subset dense in every irreducible component of the source and target.  Proposition~\ref{prop:app-compact-diagrams} records the definability of the finite compact analytic diagrams used below.

We begin with a definable biholomorphism of analytic-Zariski opens.  Let
\[
 U=X\setminus D_X,
 \qquad
 V=Y\setminus D_Y
\]
be analytic-Zariski opens in compact reduced $\mathcal R$-definable analytic spaces.  Assume that each open is dense in every irreducible component, and let $f:U\xrightarrow{\sim}V$ be a definable biholomorphism.  Denote by
\[
 G_f=\overline{\Gamma_f}^{\,(X\times Y)_{\mathrm{red}}}
\]
the reduced closure of its graph.

\begin{theorem}[Graph comparison]
\label{thm:graph-comparison}
The space $G_f$ is compact, reduced, and $\mathcal R$-definable analytic.  The two projections
\[
 X\xleftarrow{\ p_X\ }G_f\xrightarrow{\ p_Y\ }Y
\]
are proper definable modifications and satisfy
\[
 p_X^{-1}(U)=\Gamma_f=p_Y^{-1}(V).
\]
Thus $X$ and $Y$ are bimeromorphic through a comparison fixed over the given open objects.
\end{theorem}

\begin{proof}
Theorem~\ref{thm:analytic-boundary-closure} gives the reduced definable analytic structure on the closure of the graph in $X\times Y$.  The graph of $f$ is already closed in $U\times Y$. The graph of $f^{-1}$ gives the same conclusion over $V$, so each projection is an isomorphism over the corresponding open. These opens and the graph are dense in every component of their respective spaces. The proper projections are therefore modifications.  Proposition~\ref{prop:app-finite-graph-comparison} gives the simultaneous form for finitely many compactifications.
\end{proof}

The graph construction also compares finitely many witnesses at once.

\begin{corollary}[Finite common refinement]
\label{cor:finite-common-refinement}
Let $X_1,\ldots,X_m$ be compactification witnesses of one fixed basic object $U$.  The reduced closure of the multi-diagonal
\[
 U\longrightarrow (X_1\times\cdots\times X_m)_{\mathrm{red}}
\]
is a compact definable analytic space whose projection to every $X_i$ is a proper modification and is the identity over $U$.
\end{corollary}

\begin{proof}
The boundary of the product is the union of the inverse images of the individual boundaries. It is closed analytic, so Theorem~\ref{thm:analytic-boundary-closure} applies to the multi-diagonal. Each projection is a modification by the argument of Theorem~\ref{thm:graph-comparison}.
\end{proof}

When $U$ is smooth, the common comparison may be made smooth without changing $U$.

\begin{proposition}[Smooth common refinement]
\label{prop:smooth-common-refinement}
Two compactification witnesses of a smooth basic object admit a common smooth compact definable refinement whose maps to both witnesses are proper modifications and are the identity over $U$.
\end{proposition}

\begin{proof}
Resolve the compact graph comparison by a finite sequence of blow-ups with smooth compact centres.  The graph is smooth over $U$, so the centres may be chosen in its complement.  Proposition~\ref{prop:app-compact-diagrams} equips the finite compact analytic diagram with its $\mathcal R$-definable structure.  The resulting compact manifold is unchanged over $U$ and maps properly to both witnesses.
\end{proof}

A common smooth refinement fixed over all of $U$ exists precisely when $U$ is smooth.  For singular $U$, the graph still gives a common reduced compact refinement. Its resolution may be chosen to be an isomorphism over the smooth locus of $U$.  Singular objects enter the compact presentation through smooth frontier strata.

\subsection{Good compactifications}

The graph comparison produces a common compact object with analytic boundary.  Resolution and principalization turn this boundary into a divisor with simple normal crossings.

\begin{definition}
\label{def:good-pair}
A \emph{good pair} is a pair $(M,D)$ in which $M$ is a finite disjoint union of smooth compact $\mathcal R$-definable complex manifolds and $D\subseteq M$ is a reduced simple normal-crossing divisor.  The empty divisor is allowed.  The open complement is denoted
\[
 U(M,D)=M\setminus D.
\]
\end{definition}

If $D=D_1\cup\cdots\cup D_r$ is its decomposition into smooth irreducible components, we write
\[
 D_I=\left(\bigcap_{i\in I}D_i\right)_{\mathrm{red}},
 \qquad
 D_\varnothing=M.
\]
Every $D_I$ is smooth and compact, with the empty space admitted.

\begin{theorem}[Good compactification]
\label{thm:good-compactification}
For each compactification witness $U=\overline U\setminus B$ of a
smooth basic object $U$ there is a good compactification $U=M\setminus D$
and a map $M\to\overline U$ which is a finite composition of definable
modifications supported in the boundary and restricts to the identity on $U$.
\end{theorem}

\begin{proof}
Begin with a compact witness $U=\overline U\setminus B$.  Since $U$ is smooth, the singular locus of $\overline U$ is contained in $B$.  Bierstone--Milman's resolution of the compact analytic space
$\overline U$ is a finite sequence of blow-ups with smooth centres
and is an isomorphism over $U$.  Principalization of the boundary
ideal on the resulting smooth manifold gives a total transform with
SNC support \cite[Theorems~13.2 and~1.10]{DefinableResolution},
\cite[\S\S1.2.1--1.2.3]{AKMW2002}.  Proposition~\ref{prop:app-compact-diagrams} makes this finite compact analytic diagram $\mathcal R$-definable without changing the fixed definable structure on the source.
\end{proof}

A closed cut of the open part can be included in the same construction.

\begin{theorem}[Simultaneous compactification]
\label{thm:simultaneous-compactification}
Let $U$ be smooth and basic, and let $Z\subseteq U$ be smooth, reduced, closed, analytic, and definable.  There is a good compactification $U=M\setminus D$ for which the reduced closure $\overline Z\subseteq M$ is smooth and transverse to every stratum of $D$.  Near each point of $\overline Z$ there are coordinates in which
\[
 D=V(z_1\cdots z_s),
 \qquad
 \overline Z=V(z_{s+1},\ldots,z_{s+c}).
\]
In particular, $(\overline Z,D|_{\overline Z})$ is a good pair.  If
\[
 \pi:\widetilde M=\operatorname{Bl}_{\overline Z}M\longrightarrow M,
\]
then
\[
 \left(\widetilde M,
       \bigl(\pi^{-1}(D\cup\overline Z)\bigr)_{\mathrm{red}}
 \right)
\]
is a good compactification of $U\setminus Z$.
\end{theorem}

\begin{proof}
Split off components contained in $Z$.  In a good compactification of $U$,
resolve the reduced closure of $Z$ with the SNC boundary as initial
exceptional data.  Since $Z$ is smooth, the centres lie off $U$.
Embedded resolution gives the displayed coordinates for the strict
transform \cite[Theorems~1.6 and~11.14]{DefinableResolution},
\cite[\S\S1.2.1--1.2.2]{AKMW2002}.  Only now do we blow up this smooth
closure to compactify $U\setminus Z$, as in
Proposition~\ref{prop:app-local-simultaneous-compactification}.
\end{proof}

Corollary~\ref{cor:finite-common-refinement} and Theorem~\ref{thm:good-compactification} give a common good compactification dominating any finite family of witnesses of a smooth basic object.

\subsection{Boundary factorization}

By Theorem~\ref{thm:graph-comparison}, the identity on the common open extends to a bimeromorphic map between two good compactifications. Weak factorization expresses this map as a chain of blow-ups and blow-downs fixed over the open. We can then compare the boundary sums one blow-up at a time.

A smooth closed submanifold $C\subseteq M$ is \emph{log-admissible} for the SNC divisor $D$ if $C\subseteq D$ and, locally, $D$ is a union of coordinate hyperplanes and $C$ is a coordinate subspace.  The reduced total inverse image of $D$ under the blow-up of such a centre is again SNC.

\begin{theorem}[Fixed-open factorization]
\label{thm:fixed-open-factorization}
Let
\[
 U=M_0\setminus D_0=M_n\setminus D_n
\]
be two good compactifications of the same fixed smooth basic object.  There is a finite sequence
\[
 (M_0,D_0)
 \dashleftarrow
 (M_1,D_1)
 \dashrightarrow\cdots\dashrightarrow
 (M_N,D_N)
 =(M_n,D_n)
\]
in which every arrow, in one orientation, is the blow-up of a smooth compact definable centre $C_i\subseteq D_i$ log-admissible for the current boundary.  Each $D_i$ is the reduced complement of $U$ and is SNC.  Every map restricts to the identity on $U$.
\end{theorem}

\begin{proof}
By Theorem~\ref{thm:graph-comparison}, the identity on $U$ extends to a
bimeromorphic map between the two smooth compact endpoints.  Apply analytic
weak factorization \cite[Theorem~0.3.1(2), (3), (5), (6)]{AKMW2002}.
The smooth centres are disjoint from $U$ and have normal crossings with the
inverse image of the relevant endpoint boundary.  For the factorization
constructed by AKMW this reduced inverse image is SNC at every stage:
the boundary is principalized on the resolved models, and the intervening
toroidal factorization uses nonsingular strict toroidal embeddings
(Appendix~\ref{app:fixed-open-factorization}).  Each centre is therefore
log-admissible for the boundary of the manifold being blown up.  Proposition~\ref{prop:app-compact-diagrams}
equips every intermediate, centre, and arrow in the finite compact analytic
diagram with its $\mathcal R$-definable structure.
\end{proof}

Section~\ref{sec:fujiki-relative} uses the same factorization for compactifications over a compact base. The maps to the base extend over each intermediate space, and each blow-up centre is smooth as a total space.

\section{Good pairs and the analytic Bittner theorem}
\label{sec:analytic-bittner}

Smooth frontier stratifications reduce scissors to smooth pieces and their closed cuts.  For a piece $U=M\setminus D$ the proposed compact class is $\sum_I(-1)^{|I|}[D_I]$.  We must show that this sum is additive under a cut of $U$ and unchanged by a blow-up in $D$.  Fixed-open factorization then identifies the sums from any two good compactifications.

\subsection{Smooth scissors}

Define the scissors ring
\[
 K_0^{\mathrm{sc}}(\mathsf{AC}_{\mathcal R})
 =
 \frac{
  \mathbb Z\{[X]\mid X\in\mathsf{AC}_{\mathcal R}\}
 }{
  [\varnothing]=0,
  \ [X]=[Z]+[X\setminus Z]
 },
\]
where $Z\subseteq X$ ranges over reduced closed $\mathcal R$-definable analytic subspaces.  Multiplication is
\[
 [X][Y]=[X\times^{\mathrm{red}}Y].
\]

Let $K_0^{\mathrm{sm}}(\mathsf{AC}_{\mathcal R})$ be the split Grothendieck group generated by smooth objects, modulo
\[
 [U]=[Z]+[U\setminus Z]
\]
for every smooth reduced closed $\mathcal R$-definable analytic subspace $Z$ of a smooth object $U$.  Cartesian product makes it a commutative unital ring.  Sending a smooth generator to the same analytic space defines
\[
 i_{\mathrm{sm}}:
 K_0^{\mathrm{sm}}(\mathsf{AC}_{\mathcal R})
 \longrightarrow
 K_0^{\mathrm{sc}}(\mathsf{AC}_{\mathcal R}).
\]

\begin{theorem}[Smooth-scissors theorem]
\label{thm:smooth-scissors}
The map $i_{\mathrm{sm}}$ is an isomorphism of commutative unital rings.  For any finite smooth frontier stratification
\[
 X=\coprod_{\alpha\in A}S_\alpha,
\]
its inverse is
\[
 \sigma([X])=\sum_{\alpha\in A}[S_\alpha]_{\mathrm{sm}}.
\]
The sum is independent of the chosen stratification.
\end{theorem}

\begin{proof}
Let $\mathcal S$ be a smooth frontier stratification. Theorem~\ref{thm:smooth-frontier} gives a smooth basic frontier stratification $\mathcal T$ refining it. Inside one stratum $S\in\mathcal S$, choose a refining stratum $T$ whose closure in $S$ is minimal. If $T$ had a boundary in $S$, the frontier condition would place the closure of another refining stratum in that boundary, contradicting minimality. Thus $T$ is smooth and closed analytic in the smooth object $S$, so the smooth-cut relation gives
\[
 [S]_{\mathrm{sm}}=[T]_{\mathrm{sm}}+[S\setminus T]_{\mathrm{sm}}.
\]
The complementary pieces still satisfy the frontier condition.  Induction on their number yields
\[
 [S]_{\mathrm{sm}}
 =
 \sum_{T\subseteq S}[T]_{\mathrm{sm}}.
\]
Summing over the strata of $\mathcal S$ identifies its sum with that of the basic refinement.  Applying Theorem~\ref{thm:smooth-frontier} compatibly to the union of the strata of any two choices supplies a common smooth basic frontier refinement, so the displayed sum depends only on $X$.

We may therefore define $\sigma([X])$ by the sum in the statement.  Given a reduced closed analytic cut $Z\subseteq X$, choose a smooth basic frontier stratification compatible with $Z$.  Each stratum lies wholly in $Z$ or in $X\setminus Z$, so the two corresponding sums add to $\sigma([X])$.  Thus $\sigma$ respects the ordinary scissors relation.  The product of two smooth basic frontier stratifications is again smooth, basic, and frontier; its strata are the products of the original strata.  This proves multiplicativity and identifies the point with the unit.

For any $X$, successive closed cuts in the ordinary scissors group give $[X]=\sum_\alpha[S_\alpha]$, hence $i_{\mathrm{sm}}\sigma([X])=[X]$. For a smooth generator $U$, apply the same minimal-closure argument to a smooth basic frontier stratification of $U$. Each cut is now smooth, so $[U]_{\mathrm{sm}}=\sum_\alpha[S_\alpha]_{\mathrm{sm}}$ and $\sigma i_{\mathrm{sm}}([U]_{\mathrm{sm}})=[U]_{\mathrm{sm}}$. For a smooth basic generator this is Lemma~\ref{lem:app-frontier-peeling}.
\end{proof}

It remains to express the smooth pieces in terms of compact manifolds. For this we keep track of the boundary of each good compactification.

\subsection{The compact blow-up ring and the good-pair ring}

Let $\mathcal B_{\mathrm{an}}$ be the split Grothendieck ring generated by smooth compact $\mathcal R$-definable complex manifolds, with the primary relation
\[
 [\operatorname{Bl}_Z M]-[E]=[M]-[Z]
\]
for every smooth closed centre $Z\subseteq M$ of componentwise positive codimension, where $E$ is the exceptional divisor.  Multiplication is Cartesian product and the point is the unit.  This compact ring retains the actual exceptional divisor.  Projective-bundle relations enter later through a separate quotient.

Cartesian product preserves the primary relation: the blow-up of $M\times N$ along $Z\times N$ is $\operatorname{Bl}_Z M\times N$, and its exceptional divisor is $E\times N$.  Thus the stated multiplication is well defined before the compact ring is compared with scissors.

We next define the relations carried by good pairs.  Let $(M,D)$ be a good pair and let $Y\subseteq M$ be a smooth closed definable submanifold transverse to every stratum of $D$.  Put
\[
 D_Y=(D\cap Y)_{\mathrm{red}},
 \qquad
 \pi:M_Y=\operatorname{Bl}_Y M\longrightarrow M,
\]
and
\[
 D_Y^+=\bigl(\pi^{-1}(D\cup Y)\bigr)_{\mathrm{red}}.
\]
Both $(Y,D_Y)$ and $(M_Y,D_Y^+)$ are good pairs.  The corresponding cut relation is
\[
 [(M,D)]=[(Y,D_Y)]+[(M_Y,D_Y^+)].
\]

For $Y$ a union of connected components, the blow-up is the
complementary union, with its restricted boundary.  Thus this cut
also gives split additivity, equally for pairs over a fixed base.

If $C\subseteq D$ is smooth, compact, definable, and log-admissible, write
\[
 M_C=\operatorname{Bl}_C M,
 \qquad
 D_C=\bigl(\pi^{-1}D\bigr)_{\mathrm{red}}.
\]
The boundary-modification relation is
\[
 [(M_C,D_C)]=[(M,D)].
\]

The product of good pairs is
\[
 (M,D)\times(N,E)
 =
 \left(
 M\times N,
 \bigl((D\times N)\cup(M\times E)\bigr)_{\mathrm{red}}
 \right).
\]
Both relation families are stable under this product.  We denote the resulting commutative unital ring by
\[
 K_0^{\mathrm{gp}}(\mathsf{AC}_{\mathcal R}).
\]

The first relation cuts the open complement along $Y\setminus D_Y$.  The second changes its compactification.  We verify both relations for the alternating boundary class in the compact blow-up ring.

\subsection{The alternating boundary class}

For a good pair $(M,D)$ with $D=D_1\cup\cdots\cup D_r$, define
\[
 e(M,D)
 =
 \sum_{I\subseteq[r]}(-1)^{|I|}[D_I]_{\mathcal B_{\mathrm{an}}}.
\]
The empty subset contributes $[M]$.  The product formula for SNC intersections gives
\[
 e\bigl((M,D)\times(N,E)\bigr)=e(M,D)e(N,E).
\]

\begin{lemma}[Pair-cut identity]
\label{lem:pair-cut-identity}
For a good-pair cut as above,
\[
 e(M,D)=e(Y,D_Y)+e(M_Y,D_Y^+).
\]
\end{lemma}

\begin{proof}
For $I\subseteq[r]$, set $Y_I=Y\cap D_I$.  Transversality makes every nonempty $Y_I$ smooth and of the expected codimension on each component that it meets.  Components on which the cut is tautological may be separated by split additivity, so the compact blow-up relation is applied only to positive-codimension centres.  Let $\widetilde D_I$ be the strict transform of $D_I$ and let $E_I$ be the exceptional divisor of
\[
 \operatorname{Bl}_{Y_I}D_I\longrightarrow D_I.
\]
The boundary of $M_Y$ consists of the strict transforms of the $D_i$ together with the exceptional divisor.  In its inclusion--exclusion expansion, first fix the subset $I$ of original boundary labels and then pair the term without the exceptional divisor with the term containing it.  This gives
\[
 e(M_Y,D_Y^+)
 =
 \sum_{I\subseteq[r]}(-1)^{|I|}
 \bigl([\widetilde D_I]-[E_I]\bigr).
\]
The primary blow-up relation on $D_I$ gives
\[
 [\widetilde D_I]-[E_I]=[D_I]-[Y_I].
\]
After multiplication by $(-1)^{|I|}$ and summation, the $[D_I]$ terms give $e(M,D)$ and the $[Y_I]$ terms give $e(Y,D_Y)$.  Rearranging yields the asserted identity.
\end{proof}

\begin{lemma}[Boundary invariance]
\label{lem:boundary-invariance}
Let $C\subseteq D$ be smooth, compact, and log-admissible.  Then
\[
 e\left(
 \operatorname{Bl}_C M,
 (\pi^{-1}D)_{\mathrm{red}}
 \right)
 =e(M,D).
\]
\end{lemma}

\begin{proof}
Put $C_I=C\cap D_I$, and denote by $\widetilde D_I$ and $E_I$ the strict transform and exceptional divisor over $D_I$.  Log-admissibility gives simultaneous coordinate equations for $C$ and $D$, so every nonempty $C_I$ is smooth.  Pairing the terms in the transformed boundary expansion according to whether the new exceptional label occurs gives
\[
 \sum_{I\subseteq[r]}(-1)^{|I|}
 \bigl([\widetilde D_I]-[E_I]\bigr).
\]
On every component for which $C_I$ has positive codimension in $D_I$, the compact blow-up relation gives
\[
 [\widetilde D_I]-[E_I]=[D_I]-[C_I].
\]
The same equality is tautological when $C_I$ is empty.  If a component of $D_I$ is contained in $C_I$, its strict transform is empty and the corresponding identity follows after separating that component by split additivity; thus no codimension-zero blow-up relation is being imposed.  It remains to evaluate the centre contribution.  Every connected component of $C$ is contained in at least one boundary component.  Fix such a boundary label on that connected component.  Pairing subsets $I$ according to the presence of this label gives
\[
 \sum_{I\subseteq[r]}(-1)^{|I|}[C_I]=0.
\]
The cancellation holds component by component on $C$.  The transformed alternating class is therefore $e(M,D)$.
\end{proof}

The two lemmas show that $e$ defines a unital ring homomorphism
\[
 \varepsilon_{\mathrm{gp}}:
 K_0^{\mathrm{gp}}(\mathsf{AC}_{\mathcal R})
 \longrightarrow
 \mathcal B_{\mathrm{an}}.
\]

\begin{theorem}[Good-pairs presentation]
\label{thm:good-pairs-presentation}
The homomorphism $\varepsilon_{\mathrm{gp}}$ is an isomorphism.  Its inverse is induced by
\[
 [M]\longmapsto[(M,\varnothing)].
\]
For every good pair,
\[
 [(M,D)]
 =
 \sum_{I\subseteq[r]}(-1)^{|I|}[(D_I,\varnothing)]
\]
in $K_0^{\mathrm{gp}}(\mathsf{AC}_{\mathcal R})$.
\end{theorem}

\begin{proof}
Send a smooth compact manifold $M$ to $(M,\varnothing)$. To check the blow-up relation, let $Z\subseteq M$ be a smooth centre, put $B=\operatorname{Bl}_Z M$, and write $E$ for the exceptional divisor. Cutting $(M,\varnothing)$ along $Z$ gives
\[
 [(M,\varnothing)]
 =
 [(Z,\varnothing)]+[(B,E)].
\]
Cutting $(B,\varnothing)$ along the Cartier divisor $E$ gives
\[
 [(B,\varnothing)]
 =
 [(E,\varnothing)]+[(B,E)],
\]
since the blow-up of an invertible ideal is the identity.  Subtraction yields
\[
 [(B,\varnothing)]-[(E,\varnothing)]
 =
 [(M,\varnothing)]-[(Z,\varnothing)].
\]
Thus the empty-boundary assignment respects the sole relation defining the compact blow-up ring and descends to a homomorphism
\[
 \alpha:\mathcal B_{\mathrm{an}}
 \longrightarrow
 K_0^{\mathrm{gp}}(\mathsf{AC}_{\mathcal R}).
\]

For the boundary expansion, induct lexicographically on $(\dim M,r)$.
The assertion is immediate for $D=\varnothing$.  Otherwise put
$D'=D_1\cup\cdots\cup D_{r-1}$.  Cut $(M,D')$ along $D_r$.
Since blowing up a Cartier divisor is the identity, we obtain
\[
 [(M,D)]=[(M,D')]-[(D_r,D'|_{D_r})].
\]
The first term has one fewer boundary component.  The second has
smaller ambient dimension, even if some $D_i\cap D_r$ are disconnected.
In its expansion we may group the disjoint components of each
$D_i\cap D_r$ under the label $i$ by split additivity, since no
nonempty intersection uses two components with the same label.
The two expansions give respectively the subsets omitting $r$ and,
with the minus sign, those containing $r$.

On an empty-boundary compact generator, $\varepsilon_{\mathrm{gp}}\alpha$ is the identity by definition.  On an arbitrary good pair, the boundary expansion shows that $\alpha\varepsilon_{\mathrm{gp}}$ is the identity.  Hence the two maps are inverse without appeal to the scissors ring or to compactification independence.
\end{proof}

\subsection{The intrinsic compactification class}

The open-complement assignment
\[
 j_{\mathrm{gp}}:
 K_0^{\mathrm{gp}}(\mathsf{AC}_{\mathcal R})
 \longrightarrow
 K_0^{\mathrm{sc}}(\mathsf{AC}_{\mathcal R}),
 \qquad
 [(M,D)]\longmapsto[M\setminus D],
\]
is a unital ring homomorphism.  A good-pair cut maps to the corresponding closed scissors decomposition of the open complement, and a boundary modification preserves that complement.

Let $U$ be smooth and basic.  Choose a good compactification $U=M\setminus D$ and set
\[
 \gamma(U)=[(M,D)]_{\mathrm{gp}}.
\]

\begin{proposition}[Intrinsic smooth-basic class]
\label{prop:intrinsic-basic-class}
The class $\gamma(U)$ is independent of the good compactification.  It is invariant under definable biholomorphism, multiplicative under products, unital, and satisfies
\[
 \gamma(U)=\gamma(Z)+\gamma(U\setminus Z)
\]
for every smooth reduced closed definable analytic subspace $Z\subseteq U$.
\end{proposition}

\begin{proof}
Two good compactifications are connected by Theorem~\ref{thm:fixed-open-factorization}.  Every elementary arrow, oriented as a blow-up, has a smooth log-admissible centre contained in the current boundary.  It is therefore one of the defining boundary-modification relations in the good-pair ring.  Applying these relations successively proves independence of the chosen compactification.

A definable biholomorphism is treated by closing its graph in the product of two good compactifications, resolving the graph away from the fixed open, and applying the same fixed-open factorization.  Product compactifications prove multiplicativity, and $(\mathrm{pt},\varnothing)$ gives the unit.

For the cut, choose the simultaneous compactification of Theorem~\ref{thm:simultaneous-compactification}.  The good-pair cut relation for the closure $\overline Z\subseteq M$ has the form
\[
 [(M,D)]
 =
 [(\overline Z,D|_{\overline Z})]
 +
 \left[
 \left(
 \operatorname{Bl}_{\overline Z}M,
 (\pi^{-1}(D\cup\overline Z))_{\mathrm{red}}
 \right)
 \right].
\]
The first open complement is $Z$.  The second is the inverse image of $M\setminus(D\cup\overline Z)$ and is canonically $U\setminus Z$, because the blow-up is an isomorphism away from its centre.  This proves smooth-cut additivity using only simultaneous compactification and the defining good-pair cut relation.
\end{proof}

Now let $X$ be any object of $\mathsf{AC}_{\mathcal R}$.  Choose a finite smooth basic frontier stratification
\[
 X=\coprod_{a\in A}U_a
\]
and define
\[
 \kappa_{\mathrm{gp}}([X])
 =
 \sum_{a\in A}\gamma(U_a).
\]
To compare this sum with the one obtained from a refinement, work inside a single old stratum and peel off a new stratum whose closure is minimal under inclusion.  Lemma~\ref{lem:app-frontier-peeling} makes it a smooth closed cut of the old stratum, and Proposition~\ref{prop:intrinsic-basic-class} gives the corresponding equality of $\gamma$-classes.  Induction proves invariance under refinement.  The common-refinement clause of Theorem~\ref{thm:smooth-frontier} then proves independence of the original stratification.

For a reduced closed analytic subspace $Z\subseteq X$, take a smooth basic frontier stratification compatible with $Z$. Its sum separates into the terms for $Z$ and those for $X\setminus Z$, so $\kappa_{\mathrm{gp}}$ respects the ordinary scissors relation. Taking product stratifications and using the multiplicativity of $\gamma$ makes $\kappa_{\mathrm{gp}}$ a unital ring homomorphism.

\begin{theorem}[Analytic Bittner theorem]
\label{thm:analytic-bittner}
There are canonical isomorphisms of commutative unital rings
\[
 \boxed{
 K_0^{\mathrm{sc}}(\mathsf{AC}_{\mathcal R})
 \cong
 K_0^{\mathrm{sm}}(\mathsf{AC}_{\mathcal R})
 \cong
 K_0^{\mathrm{gp}}(\mathsf{AC}_{\mathcal R})
 \cong
 \mathcal B_{\mathrm{an}}.
 }
\]
The inverse of $j_{\mathrm{gp}}$ is $\kappa_{\mathrm{gp}}$.  If
\[
 X=\coprod_{a\in A}U_a,
 \qquad
 U_a=M_a\setminus D_a,
 \qquad
 D_a=\bigcup_{i=1}^{r_a}D_{a,i},
\]
is any finite smooth basic frontier stratification with good compactifications, then
\[
 \boxed{
 \kappa_{\mathcal B}([X])
 =
 \sum_{a\in A}
 \sum_{I\subseteq[r_a]}
 (-1)^{|I|}[D_{a,I}]_{\mathcal B_{\mathrm{an}}}.
 }
\]
The right-hand side is independent of every stratification, compactification, resolution, graph comparison, and weak factorization used in its construction.
\end{theorem}

\begin{proof}
Theorem~\ref{thm:smooth-scissors} identifies ordinary and smooth scissors. Theorem~\ref{thm:good-pairs-presentation} identifies good pairs with the compact blow-up ring. To complete the chain, we check that taking the open complement, $j_{\mathrm{gp}}$, inverts the sum $\kappa_{\mathrm{gp}}$ over the strata.

Choose a smooth basic frontier stratification of $X$.  Then
\[
 \begin{aligned}
 j_{\mathrm{gp}}\kappa_{\mathrm{gp}}([X])
 &=
 \sum_a[M_a\setminus D_a]_{\mathrm{sc}}\\
 &=
 \sum_a[U_a]_{\mathrm{sc}}\\
 &=
 [X]_{\mathrm{sc}}.
 \end{aligned}
\]
For a good-pair generator, the open complement $M\setminus D$ is itself smooth and basic.  Use its one-stratum decomposition and the same good pair as its compactification.  Then
\[
 \kappa_{\mathrm{gp}}j_{\mathrm{gp}}([(M,D)])
 =[(M,D)].
\]
These identities give $K_0^{\mathrm{sc}}\cong K_0^{\mathrm{gp}}$ and complete the chain of isomorphisms. Applying $\varepsilon_{\mathrm{gp}}$ to $\kappa_{\mathrm{gp}}$ gives the alternating formula. Fixed-open factorization makes each compactification class independent of the witness. Common refinement and successive closed cuts make their sum independent of the stratification. The resolutions and graph comparisons served to establish these two facts.
\end{proof}

\subsection{Elementary calculations}

Compactify the affine line by adding its point at infinity. This gives
\[
 [\mathbb C]
 \longmapsto
 [\mathbf P^1]-[\mathrm{pt}],
\]
and hence
\[
 [\mathbb C^*]
 \longmapsto
 [\mathbf P^1]-2[\mathrm{pt}].
\]
For a rational nodal curve $N$ with normalization $\mathbf P^1$ and one node,
\[
 \kappa_{\mathcal B}([N])
 =
 [\mathbf P^1]-[\mathrm{pt}].
\]
Indeed, the smooth stratum is $\mathbf P^1$ with the two preimages of the node removed, and the node contributes one point.

The open surface $\mathbf P^2\setminus\{p\}$ acquires a good compactification after blowing up $p$.  If $E$ is the exceptional curve, then
\[
 \kappa_{\mathcal B}([\mathbf P^2\setminus\{p\}])
 =
 [\operatorname{Bl}_p\mathbf P^2]-[E]
 =
 [\mathbf P^2]-[\mathrm{pt}].
\]

For the affine plane, blowing up a point of the line at infinity in $(\mathbf P^2,L_\infty)$ replaces the boundary by the strict transform of $L_\infty$ and the exceptional divisor. Lemma~\ref{lem:boundary-invariance} gives the same compact class for both pairs. We can also compactify each factor of $\mathbb C\times\mathbb C$, giving
\[
 \kappa_{\mathcal B}([\mathbb C^2])
 =
 \bigl([\mathbf P^1]-[\mathrm{pt}]\bigr)^2,
\]
as required by multiplicativity.

In each example we can evaluate any compact invariant satisfying disjoint-union additivity and the primary blow-up relation on the terms of the boundary sum. The same prescription applies stratum by stratum to every analytic-constructible space.

\section{\texorpdfstring{Fujiki class $\mathcal C$ and relative scissors}{Fujiki class C and relative scissors}}
\label{sec:fujiki-relative}

For the Hodge realization we need compact generators whose cohomology carries a pure Hodge structure. Fujiki class $\mathcal C$ supplies such generators and contains the smooth centres and boundary strata used to compare them. In the torsor calculations we must also remember the maps to the base, since multiplication there is fibre product. Over a compact base we can keep these maps throughout the compact presentation.

\subsection{\texorpdfstring{The class-$\mathcal C$ analytic category}{The class-C analytic category}}

A compact reduced complex-analytic space belongs to Fujiki class $\mathcal C$ when each irreducible component is a surjective meromorphic image of a compact K\"ahler manifold.  After resolving indeterminacy, the meromorphic map may be replaced by a surjective holomorphic map, giving Fujiki's definition \cite[\S1.1]{Fujiki1980}.  By Varouchas's theorem, a connected compact complex manifold belongs to this class precisely when it is bimeromorphic to a compact K\"ahler manifold \cite[Chap.~IV, \S3, Theorem~5, pp.~50--51]{Varouchas1989}.

\begin{definition}
\label{def:class-C-basic}
A basic analytic-Zariski object $U\in\mathsf{AZ}_{\mathcal R}$ belongs to $\mathsf{AZ}^{\mathcal C}_{\mathcal R}$ if it admits a compactification
\[
 U=\overline U\setminus D
\]
with $\overline U$ in Fujiki class $\mathcal C$.  The category $\mathsf{AC}^{\mathcal C}_{\mathcal R}$ is the full subcategory of $\mathsf{AC}_{\mathcal R}$ formed by the spaces admitting a finite closed-analytic filtration whose successive differences lie in $\mathsf{AZ}^{\mathcal C}_{\mathcal R}$.
\end{definition}

We can test the class-$\mathcal C$ condition on any compact witness of the fixed open.

\begin{proposition}[Independence of the compact witness]
\label{prop:class-C-witness}
If one compactification witness of a fixed basic object $U$ lies in class $\mathcal C$, then every compactification witness of $U$ lies in class $\mathcal C$.
\end{proposition}

\begin{proof}
Let
\[
 U=\overline U_0\setminus D_0
   =\overline U_1\setminus D_1
\]
be two witnesses and assume that $\overline U_0$ belongs to $\mathcal C$.  The closure of the identity graph gives a compact comparison
\[
 G\longrightarrow\overline U_0,
 \qquad
 G\longrightarrow\overline U_1,
\]
whose two maps are modifications and restrict to the identity on $U$.  Modification invariance places $G$ in class $\mathcal C$.  Closure of class $\mathcal C$ under surjective meromorphic images then places $\overline U_1$ in the same class.
\end{proof}

Closed analytic subspaces of compact class-$\mathcal C$ spaces remain in class $\mathcal C$, as do products, modifications, projective morphisms, and the exceptional strata of a smooth blow-up.  These facts place the entire compactification argument of Sections~\ref{sec:compactifications} and~\ref{sec:analytic-bittner} inside the restricted category.

\begin{theorem}[Internal class-$\mathcal C$ geometry]
\label{thm:class-C-closure}
The category $\mathsf{AC}^{\mathcal C}_{\mathcal R}$ is closed under finite coproducts, finite reduced products, admissible reduced closed analytic subspaces, their complements, finite compatible analytic-Zariski stratifications, smooth frontier refinements, and reduced fibre products over separated definable analytic bases.

Every smooth basic object of $\mathsf{AC}^{\mathcal C}_{\mathcal R}$ has a good compactification $U=M\setminus D$ with $M$ smooth compact of class $\mathcal C$.  Simultaneous compactifications of smooth cuts, graph comparisons, resolutions, principalizations, smooth centres, exceptional divisors, normal-crossing intersections, and all intermediate pairs in fixed-open weak factorization remain in class $\mathcal C$.
\end{theorem}

\begin{proof}
For a closed cut $Z\subseteq U=\overline U\setminus D$, the closure $\overline Z$ is a compact analytic subspace of the class-$\mathcal C$ witness, and
\[
 Z=\overline Z\setminus(\overline Z\cap D).
\]
The complementary cut is represented by removing $D\cup\overline Z$ from the union of the irreducible components on which that complement is dense.  Both pieces therefore remain basic of class $\mathcal C$.  Applying this observation successively to a fixed class-$\mathcal C$ filtration proves closure under admissible closed subspaces and complements.  Products are represented by products of compact witnesses.  A reduced fibre product over a separated base is a closed analytic subspace of the product of the two open objects; its closure in the product witness is a compact analytic subspace and hence belongs to class $\mathcal C$.

Suppose now that $U$ is basic in the ambient category and has a
class-$\mathcal C$ filtration.  In any compact witness of $U$, close
each layer across the preceding closed set and the outer boundary
by Theorem~\ref{thm:analytic-boundary-closure}.  Its closure is a
compact witness of the layer, hence belongs to class $\mathcal C$
by Proposition~\ref{prop:class-C-witness}.  The closures cover the
witness of $U$ by density.  Every irreducible component lies in one
of them, so the witness itself is of class $\mathcal C$.

The closure-family construction of Proposition~\ref{prop:app-compatible-smooth-refinement} uses only closed analytic subspaces, finite intersections, irreducible components, and singular loci inside the fixed basic layers.  It is therefore internal to class $\mathcal C$.  Proposition~\ref{prop:app-classC-internality} treats the remaining compact operations: graph comparison and resolution are compact modifications, blow-ups and factorization intermediates are projective over class-$\mathcal C$ spaces, and centres, exceptional divisors, and SNC intersections are compact analytic subspaces.  This proves every assertion without using the class-$\mathcal C$ Bittner presentation.
\end{proof}

On a compact space we can test the class-$\mathcal C$ condition on the space itself.

\begin{corollary}[Compact-object detection]
\label{cor:class-C-compact-detection}
For a compact reduced definable analytic space $X$,
\[
 X\in\mathsf{AC}^{\mathcal C}_{\mathcal R}
 \quad\Longleftrightarrow\quad
 X\in\mathcal C.
\]
\end{corollary}

\begin{proof}
The reverse implication uses the one-piece compactification $X=X\setminus\varnothing$.  For the forward implication, take a class-$\mathcal C$ filtration of $X$.  The closure in $X$ of each successive basic piece is another compactification witness of that piece and hence belongs to class $\mathcal C$ by Proposition~\ref{prop:class-C-witness}.  Induction over the filtration shows that every irreducible component of $X$ occurs in a compact class-$\mathcal C$ subspace.
\end{proof}

Let
\[
 R_{\mathcal C}
 =K_0^{\mathrm{sc}}(\mathsf{AC}^{\mathcal C}_{\mathcal R})
\]
and let $\mathcal B_{\mathcal C}$ be the compact blow-up ring generated by smooth compact class-$\mathcal C$ manifolds.

\begin{theorem}[Class-$\mathcal C$ Bittner presentation]
\label{thm:class-C-bittner}
There are canonical isomorphisms of commutative unital rings
\[
 \boxed{
 K_0^{\mathrm{sc}}(\mathsf{AC}^{\mathcal C}_{\mathcal R})
 \cong
 K_0^{\mathrm{sm}}(\mathsf{AC}^{\mathcal C}_{\mathcal R})
 \cong
 K_0^{\mathrm{gp}}(\mathsf{AC}^{\mathcal C}_{\mathcal R})
 \cong
 \mathcal B_{\mathcal C}.
 }
\]
If
\[
 X=\coprod_{a\in A}U_a,
 \qquad
 U_a=M_a\setminus D_a,
\]
is a finite smooth basic frontier stratification with class-$\mathcal C$ good compactifications, then the inverse compact class is
\[
 \boxed{
 \kappa_{\mathcal B}^{\mathcal C}([X])
 =
 \sum_{a\in A}\sum_{I\subseteq[r_a]}
 (-1)^{|I|}[D_{a,I}]_{\mathcal B_{\mathcal C}}.
 }
\]
\end{theorem}

\begin{proof}
Theorem~\ref{thm:class-C-closure} shows first that smooth basic frontier refinements and smooth cuts stay in the restricted category, so the proof of Theorem~\ref{thm:smooth-scissors} gives the first isomorphism internally.  Good compactifications, simultaneous compactifications, boundary blow-ups, and every SNC intersection also remain in class $\mathcal C$; hence the pair-cut and boundary-invariance calculations give the internal good-pairs presentation.  Finally, fixed-open factorization stays in class $\mathcal C$, so the intrinsic smooth-basic class and the frontier sum are independent of all choices.  The two inverse identities from Theorem~\ref{thm:analytic-bittner} now apply verbatim and give the stated alternating formula.
\end{proof}

Forgetting the class-$\mathcal C$ condition gives a commutative square
\[
\begin{array}{ccc}
 \mathcal B_{\mathcal C}
 &\longrightarrow&
 R_{\mathcal C}\\
 \big\downarrow&&\big\downarrow\scriptstyle\iota_{\mathcal C}\\
 \mathcal B_{\mathrm{an}}
 &\longrightarrow&
 R_{\mathrm{an}},
\end{array}
\]
whose horizontal arrows are the Bittner isomorphisms.  Thus the two vertical kernels, and likewise the two vertical cokernels, correspond under the horizontal maps.  The vanishing of these kernels remains open.  We use $\operatorname{im}\iota_{\mathcal C}$ for the class-$\mathcal C$ comparison image in $R_{\mathrm{an}}$.

\subsection{Relative scissors over a separated base}

Let $S\in\mathsf{AC}_{\mathcal R}$ be separated.  A relative object is a definable holomorphic map $f:X\to S$.

\begin{definition}
\label{def:relative-scissors}
The relative scissors ring
\[
 R(S)=K_0^{\mathrm{sc}}(\mathsf{AC}_{\mathcal R}/S)
\]
is generated by isomorphism classes $[X\xrightarrow f S]$, subject to
\[
 [X\xrightarrow f S]
 =
 [Z\xrightarrow{f|_Z}S]
 +
 [X\setminus Z\xrightarrow{f|_{X\setminus Z}}S]
\]
for every admissible reduced closed analytic subspace $Z\subseteq X$.  Its product and unit are
\[
 [X\to S]\,[Y\to S]
 =[(X\times_S Y)_{\mathrm{red}}\to S],
 \qquad
 1_S=[S\xrightarrow{\mathrm{id}}S].
\]
We write
\[
 \mathbb L_S=[\mathbb C\times S\to S].
\]
\end{definition}

Since $S$ is separated, its diagonal is closed analytic. Its inverse image in $X\times Y$ is the fibre product, whose reduction therefore belongs to the category. Iterated reduced fibre products agree under either association.

The relative smooth presentation is generated by maps $X\to S$ whose total space $X$ is smooth, modulo smooth closed cuts.  The structural map itself may have singular fibres.

\begin{theorem}[Relative smooth scissors]
\label{thm:relative-smooth-scissors}
For every separated base $S$, the canonical map
\[
 K_0^{\mathrm{sm}}(\mathsf{AC}_{\mathcal R}/S)
 \longrightarrow
 R(S)
\]
is an isomorphism of abelian groups.  If
\[
 X=\coprod_{a\in A}U_a
\]
is a finite smooth basic frontier stratification, its inverse sends
\[
 [X\xrightarrow f S]
 \longmapsto
 \sum_{a\in A}[U_a\xrightarrow{f|_{U_a}}S]_{\mathrm{sm}}.
\]
\end{theorem}

\begin{proof}
For a relative generator $f:X\to S$, stratify $X$ into smooth basic pieces and give each piece the restriction of $f$. Lemma~\ref{lem:app-frontier-peeling} shows that refining a stratum preserves its class over $S$, since every piece still carries the restriction of the same map. Taking a common refinement makes the sum independent of the stratification.

For a relative closed cut choose a stratification compatible with the closed subspace. Each stratum then lies on one side of the cut, so the sum respects the relation in $R(S)$. Successive closed cuts prove both inverse identities as in the absolute case. Throughout the argument we have only restricted the given maps to $S$.
\end{proof}

The relative rings carry the usual operations.  A map $h:S\to T$ gives additive postcomposition
\[
 h_!:R(S)\longrightarrow R(T),
\]
and a map $g:T\to S$ gives the unital pullback
\[
 g^*:R(S)\longrightarrow R(T)
\]
by reduced fibre product.  Cartesian squares satisfy base change, and postcomposition and pullback satisfy the projection formula.  External product gives
\[
 R(S)\otimes R(T)
 \longrightarrow
 R(S\times T).
\]
The structural map $S\to\mathrm{pt}$ gives the additive forgetting homomorphism
\[
 \operatorname{For}_S:R(S)\longrightarrow R_{\mathrm{an}}.
\]
Forgetting the base sends a fibre product to its total space.  For the relative unit,
\[
 1_S^2=1_S
\]
in $R(S)$.  The absolute square of $\operatorname{For}_S(1_S)=[S]$ is $[S\times S]$.

\subsection{Compact bases and transported multiplication}

Assume that $S$ is compact.  Let $\mathcal B_{\mathrm{an}}(S)$ be the split abelian group generated by maps
\[
 p:M\longrightarrow S
\]
with $M$ smooth compact, modulo
\[
 [\operatorname{Bl}_Z M\to S]-[E_Z\to S]
 =
 [M\to S]-[Z\to S]
\]
for every smooth positive-codimension centre $Z\subset M$.  The displayed maps to $S$ are induced by $p$.

A relative good pair over $S$ is a triple $(M,D;p)$, where $(M,D)$ is a good pair and $p:M\to S$ is definable and holomorphic.  The relative good-pair group in the theorem below is generated by these triples.  The good-pair cut and boundary-modification relations are imposed with the restricted or induced maps to $S$.  Open complement gives an additive homomorphism to $R(S)$; all compact comparisons below retain the map to $S$.

\begin{theorem}[Relative Bittner presentation over a compact base]
\label{thm:relative-bittner}
For every compact separated base $S$, there are canonical additive isomorphisms
\[
 \boxed{
 R(S)
 \cong
 K_0^{\mathrm{sm}}(\mathsf{AC}_{\mathcal R}/S)
 \cong
 K_0^{\mathrm{gp}}(\mathsf{AC}_{\mathcal R}/S)
 \cong
 \mathcal B_{\mathrm{an}}(S).
 }
\]
Let
\[
 X=\coprod_{a\in A}U_a,
 \qquad
 U_a=M_a\setminus D_a,
\]
be a finite smooth basic frontier stratification, and let $p_a:M_a\to S$ extend the structural map on $U_a$.  Then
\[
 \boxed{
 \kappa_{\mathcal B,S}([X\xrightarrow f S])
 =
 \sum_{a\in A}\sum_{I\subseteq[r_a]}
 (-1)^{|I|}
 [D_{a,I}\xrightarrow{p_a|_{D_{a,I}}}S].
 }
\]
The class is independent of the stratification and of every relative compactification, resolution, common refinement, and fixed-base factorization.
\end{theorem}

\begin{proof}
Let $u:U\to S$ be a map with $U$ smooth and basic, and choose a compactification $\overline U$ of $U$. Since $S$ is compact, the closure of the graph in $\overline U\times S$ is compact. Resolve this closure away from $U$ and principalize the boundary. Projection to $S$ now extends $u$ to the resulting good compactification.

To compare two such completions, take the closure of the identity graph. By Proposition~\ref{prop:app-relative-comparison}, the maps to $S$ agree on the common resolution. Each intermediate space in the fixed-open factorization has a unique compatible map to $S$, and every elementary arrow is over $S$. This gives boundary invariance over the base. For a smooth closed cut $Z\subset U$, include its closure in the embedded resolution of the graph compactification. The strict transform is smooth and transverse to the boundary, and projection still gives the map to $S$. Blowing up this strict transform gives the relative good-pair cut. The compact blow-up calculation thus holds with all structural maps in place.

We have thus assigned a class to any map $U\to S$ with $U$ smooth and basic, independently of its relative good compactification.  A smooth basic frontier stratification of the total space and Lemma~\ref{lem:app-frontier-peeling} extend it to every relative object.  Common refinement proves stratification independence, and compatibility with relative closed cuts makes the extension descend to $R(S)$.  The open-complement map and this frontier sum are inverse on relative generators and on relative good-pair generators.  Composing with the relative boundary expansion gives the displayed alternating formula and proves all stated independence assertions.
\end{proof}

The compact presentation acquires its ring structure from $R(S)$.  If $\beta_S:\mathcal B_{\mathrm{an}}(S)\to R(S)$ denotes the additive comparison, set
\[
 \boxed{
 a\star_S b
 =
 \kappa_{\mathcal B,S}\bigl(\beta_S(a)\beta_S(b)\bigr).
 }
\]
To multiply two compact generators $M\to S$ and $N\to S$, form their reduced fibre product. If it is singular, stratify it into smooth basic pieces and take the alternating boundary sum for a good compactification of each. With this product $\star_S$ and its transported unit, the maps in Theorem~\ref{thm:relative-bittner} are isomorphisms of commutative unital rings.

The unit can already be virtual.  Let $S$ be an irreducible compact curve with a single node and no other singularities, let $\nu:\widetilde S\to S$ be its normalization, and let $p$ be the node.  Then
\[
 \boxed{
 1_{\mathcal B,S}
 =
 [\widetilde S\xrightarrow{\nu}S]-[p\to S].
 }
\]
Indeed, the normalization contains two points above $p$, so its relative class is the smooth locus of $S$ together with two copies of the point.

Postcomposition on compact generators gives proper pushforward.  Pullback along an arbitrary map of compact bases is defined by transport through scissors.  When the base change is smooth, or more generally preserves smoothness and the Rees construction, pullback is represented by the ordinary fibre product of compact generators.  For a general base change, the transported class is obtained by applying $\kappa_{\mathcal B}$ to the reduced fibre product.

If $S$ is compact and belongs to $\mathsf{AC}^{\mathcal C}_{\mathcal R}$, the same construction is internal to class $\mathcal C$ and gives
\[
 \boxed{
 K_0^{\mathrm{sc}}(\mathsf{AC}^{\mathcal C}_{\mathcal R}/S)
 \cong
 K_0^{\mathrm{sm}}(\mathsf{AC}^{\mathcal C}_{\mathcal R}/S)
 \cong
 K_0^{\mathrm{gp}}(\mathsf{AC}^{\mathcal C}_{\mathcal R}/S)
 \cong
 \mathcal B_{\mathcal C}(S)
 }
\]
as rings with transported multiplication.

For a separated noncompact base $S$, the analogous presentation requires
proper SNC completions of smooth basic sources, simultaneous completion
of smooth cuts and log-admissible factorization over $S$, as specified
in Appendix~\ref{app:rcf-condition}.  Under this condition $(\mathrm{RCF})_S$,
the formula of Theorem~\ref{thm:relative-bittner} gives
\[
 R(S)
 \cong
 K_0^{\mathrm{gp,prop}}(/S)
 \cong
 \mathcal B_{\mathrm{an}}^{\mathrm{prop}}(S),
\]
with multiplication transported from relative scissors.  Compact bases satisfy $(\mathrm{RCF})_S$.  The general noncompact case remains conditional on this finite relative completion and factorization statement.  Appendix~\ref{app:relative-classC} gives the class-$\mathcal C$ closure statements, the relative operations, and the transported compact product.

\section{Mixed-Hodge realizations}
\label{sec:mixed-hodge-realizations}

On a smooth compact manifold of Fujiki class $\mathcal C$ the Hodge
Euler class is an alternating sum of pure Hodge structures.  The
compact presentation extends it to a virtual class on $R_{\mathcal C}$.
When can we compute this class from the cohomology with compact
supports of the space itself?

For a basic space, Fujiki's relative cohomology answers this question.
The proof in Section~6.4 uses resolution of singularities and exactness
for compact pairs.  Sections~6.2 and~6.3 address the finer problem of
constructing the filtered complexes themselves.  We allow rational
mixed Hodge structures without a polarizability hypothesis on their
weight-graded pieces.

\subsection{Compact invariants and analytic scissors}

Let $g$ denote either $\mathrm{an}$ or $\mathcal C$, and write
\[
 \beta_g:\mathcal B_g\xrightarrow{\sim}R_g
\]
for the corresponding Bittner isomorphism.

\begin{theorem}[Extension from compact generators]
\label{thm:universal-realization}
Let $A$ be an abelian group, and let $\rho(M)\in A$ be an isomorphism-invariant function of smooth compact generators.  It extends uniquely to an additive homomorphism
\[
 \mu_\rho:R_g\longrightarrow A
\]
if and only if it is additive under finite disjoint union, sends the empty space to zero, and satisfies
\[
 \rho(\operatorname{Bl}_Z M)-\rho(E_Z)
 =
 \rho(M)-\rho(Z)
\]
for every smooth closed centre $Z\subset M$ of componentwise positive codimension.

If $A$ is a commutative unital ring, the extension is a unital ring homomorphism precisely when
\[
 \rho(M\times N)=\rho(M)\rho(N),
 \qquad
 \rho(\mathrm{pt})=1.
\]
For a good pair $(M,D)$,
\[
 \mu_\rho(M,D)
 =
 \sum_{I\subseteq[r]}(-1)^{|I|}\rho(D_I),
\]
and for an object $X$ of the corresponding category with a smooth
basic frontier stratification indexed by $\Lambda$,
\[
 \boxed{
 \mu_\rho([X])
 =
 \sum_{a\in\Lambda}\sum_{I\subseteq[r_a]}
 (-1)^{|I|}\rho(D_{a,I}).
 }
\]
\end{theorem}

\begin{proof}
The relations in $\mathcal B_g$ are precisely additivity under
disjoint union and the blow-up relation.  Hence $\rho$ defines an
additive map $\widetilde\rho:\mathcal B_g\to A$ exactly under the
stated conditions.  The only possible extension is then
$\widetilde\rho\circ\beta_g^{-1}$.  The two formulas follow by
substituting the boundary expansions of
Theorems~\ref{thm:analytic-bittner} and~\ref{thm:class-C-bittner}.

When $A$ is a ring, it suffices to check multiplicativity on the
compact generators.  Their product in $\mathcal B_g$ is the Cartesian
product, and the unit is the class of a point.
\end{proof}

The same statement holds over a compact base after replacing ordinary multiplication by the transported product $\star_S$.  Multiplicativity must then be checked for that product and its transported unit.

\subsection{The logarithmic mixed-Hodge complex}

For a smooth basic open $U$, logarithmic forms on a good
compactification compute ordinary cohomology.  The cohomology of the
compactification relative to its boundary computes cohomology with
compact supports.

Let
\[
 (M,D),
 \qquad
 D=\bigcup_{i=1}^rD_i,
 \qquad
 U=M\setminus D,
 \qquad
 j:U\hookrightarrow M,
\]
be a class-$\mathcal C$ good pair.  The logarithmic de Rham complex
\[
 \Omega_M^\bullet(\log D)
\]
has Hodge filtration
\[
 \boxed{
 F^p\Omega_M^\bullet(\log D)
 =
 \Omega_M^{\ge p}(\log D)
 }
\]
and increasing pole-number filtration
\[
 W_m\Omega_M^k(\log D)
 =
 \begin{cases}
 0,&m<0,\\[1mm]
 \Omega_M^{k-m}\wedge\Omega_M^m(\log D),&0\le m\le k,\\[1mm]
 \Omega_M^k(\log D),&m\ge k.
 \end{cases}
\]
For $m\ge0$, put
\[
 D^{[m]}=\coprod_{|I|=m}D_I,
 \qquad
 D^{[0]}=M,
\]
and let $\varepsilon_m$ be the sign line determined by the ordering of the $m$ boundary components meeting along each $D_I$.

We use the construction in the filtered derived category.  Choose a filtered injective representative of $Rj_*\mathbb Q_U$ and give it the canonical truncation filtration
\[
 W_mRj_*\mathbb Q_U=\tau_{\leq m}Rj_*\mathbb Q_U.
\]
The logarithmic Poincar\'e morphism is the comparison
\[
 \alpha_{M,D}:
 (Rj_*\mathbb Q_U,W)\otimes_{\mathbb Q}\mathbb C
 \longrightarrow
 (\Omega_M^\bullet(\log D),W)
\]
in the filtered derived category.  Where $D$ has equation $z_1\cdots z_\ell=0$,
the class dual to the positive coordinate circle about $z_i=0$ maps to
$(2\pi i)^{-1}dz_i/z_i$.  This fixes the rational normalization and the
Tate twists below.

Fujiki gives the functorial Hodge decomposition on smooth compact
manifolds of class $\mathcal C$ \cite[\S1.1(4)]{Fujiki1980},
\cite[pp.~249--250]{Fujiki} and the mixed
Hodge structures on their analytic-Zariski opens and relative cohomology
\cite[Proposition~1.4.1]{Fujiki1980}.  For the local comparison we use Deligne's construction of the
Poincar\'e residue, the logarithmic Poincar\'e lemma and the integral
lattice in \cite[\S\S3.1.5, 3.1.8--3.1.9]{DeligneHodgeII}.  The passage from this filtered pair to a cohomological mixed-Hodge complex and its d\'ecalage is formalized in \cite[Example~8.1.12, Theorem~8.1.15, and Proposition~8.1.20]{DeligneHodgeIII}.  We record the verification because it fixes the rational object, the weight convention, and the functoriality used later.

\begin{theorem}[Fujiki--Deligne logarithmic mixed-Hodge complex]
\label{thm:log-mhc}
The rational complex $Rj_*\mathbb Q_U$ with its canonical truncation filtration and the filtered logarithmic complex $(\Omega_M^\bullet(\log D),W,F)$ form a cohomological mixed $\mathbb Q$-Hodge complex
\[
 \mathsf{Hdg}_{\log}(M,D).
\]
Its weight-graded pieces are
\[
 \boxed{
 \operatorname{Gr}_m^W\mathsf{Hdg}_{\log}(M,D)
 \simeq
 Ra_{m*}\bigl(\mathsf{Hdg}(D^{[m]})\otimes\varepsilon_m\bigr)(-m)[-m],
 }
\]
where $a_m:D^{[m]}\to M$ is the finite morphism obtained from the closed immersions $D_I\hookrightarrow M$.

Its hypercohomology is $H^k(U,\mathbb Q)$.  The cohomological weight filtration is the d\'ecalage of the pole-number filtration:
\[
 \boxed{
 W_nH^k(U,\mathbb C)
 =
 \operatorname{Im}\!\left(
 \mathbb H^k(M,W_{n-k}\Omega_M^\bullet(\log D))
 \longrightarrow H^k(U,\mathbb C)
 \right),
 }
\]
and
\[
 \boxed{
 F^pH^k(U,\mathbb C)
 =
 \operatorname{Im}\!\left(
 \mathbb H^k(M,F^p\Omega_M^\bullet(\log D))
 \longrightarrow H^k(U,\mathbb C)
 \right).
 }
\]
The weight and Hodge spectral sequences are
\[
 E_1^{-m,q}
 =
 H^{q-2m}(D^{[m]},\varepsilon_m)(-m)
 \Longrightarrow
 H^{q-m}(U,\mathbb Q)
\]
and
\[
 E_1^{p,q}
 =
 H^q(M,\Omega_M^p(\log D))
 \Longrightarrow
 H^{p+q}(U,\mathbb C).
\]
They degenerate at $E_2$ and $E_1$, respectively.
\end{theorem}

\begin{proof}
Deligne's residue map gives
\[
 \operatorname{Gr}_m^W\Omega_M^\bullet(\log D)
 \simeq
 Ra_{m*}(\Omega_{D^{[m]}}^\bullet\otimes\varepsilon_m)[-m].
\]
The change of order of the logarithmic factors acts through $\varepsilon_m$.  The local calculation with $(\Delta^*)^\ell\times\Delta^{n-\ell}$ identifies the corresponding rational graded piece with
\[
 Ra_{m*}(\varepsilon_m\otimes\mathbb Q(-m))[-m].
\]
Here $a_m$ is finite, hence $Ra_{m*}=a_{m*}$; each component of its source maps by a closed immersion, although their disjoint union need not do so.  These two residue descriptions are compatible under $\alpha_{M,D}$.

Each $D_I$ is a smooth compact manifold of class $\mathcal C$.  Fujiki's functorial Hodge decomposition therefore makes its rational cohomology a pure Hodge structure.  In total degree $k$, the $m$th graded term comes from $H^{k-m}(D^{[m]},\varepsilon_m)$ and the twist $(-m)$; its weight is
\[
 (k-m)+2m=k+m.
\]
Each graded piece for the pole filtration is therefore a pure Hodge
complex of the required weight.  Together with the filtered logarithmic
Poincar\'e quasi-isomorphism this verifies the axioms of a cohomological
mixed Hodge complex.

D\'ecalage of the pole filtration gives the formula for $W_nH^k$.
In the weight spectral sequence the entire row $E_1^{\bullet,q}$ is
pure of weight $q$.  Its differential $d_1$ is the alternating sum
of the Gysin maps, so the row remains pure on taking cohomology.
Every subsequent differential connects different weights and must
vanish.  This proves degeneration at $E_2$.  Strictness of the Hodge filtration in a mixed-Hodge complex gives degeneration of the logarithmic Hodge-to-de Rham sequence at $E_1$.  For the general degeneration statements see
\cite[\S8.1.9(iv)--(v)]{DeligneHodgeIII} and for the logarithmic
case see \cite[\S\S3.2.5--3.2.13]{DeligneHodgeII}.

Finally, let $h:(M,D)\to(N,E)$ be a morphism of SNC pairs with
$h^{-1}(E)\subseteq D$.  Ordinary pullback on the rational complex
and pullback of logarithmic forms define a morphism compatible with
$W$, $F$, residues and $\alpha$.  This is the analytic form of Deligne's compactified-pair functoriality \cite[\S3.2.11]{DeligneHodgeII}, with the class-$\mathcal C$ Hodge structures supplied by Fujiki.  The graph argument below reduces an arbitrary map of open objects to this case.  Appendix~\ref{app:mixed-hodge-descent} gives the local residue calculation and the comparison of choices in full.
\end{proof}

The shift in the weight filtration is already visible on the punctured
line.  For
\[
 \mathbb C^*=\mathbf P^1\setminus\{0,\infty\},
\]
the class of $dz/z$ spans $H^1(\mathbb C^*,\mathbb C)$.  It has
one logarithmic factor and lies in cohomological degree one, so its
weight is two.  Thus
\[
 \begin{gathered}
 H^1(\mathbb C^*,\mathbb Q)=\mathbb Q(-1),\\
 W_1H^1=0,
 \qquad
 W_2H^1=H^1,
 \qquad
 F^1H^1(\mathbb C^*)=H^1(\mathbb C^*).
 \end{gathered}
\]

\subsection{Canonicity and singular descent}

Choose two good compactifications of $U$ and a third dominating both.
Each pullback is a morphism of mixed Hodge structures inducing the
identity on $H^k(U,\mathbb Q)$.  The two compactifications therefore
give the same Hodge and weight filtrations on this vector space.

Write $P$ for the pole-number filtration denoted by $W$ on the complexes in Theorem~\ref{thm:log-mhc}, and retain $W$ for the weight filtration on cohomology.  On derived global sections, boundary pullback is an $F$-filtered quasi-isomorphism on the complex model and a $\operatorname{Dec}P$-filtered quasi-isomorphism on both the rational and complex models.  The pole spectral sequences are identified from $E_2$ onward.  Appendix~\ref{app:boundary-comparison} proves these assertions and gives a boundary blow-up for which the $E_1$ terms change.  The underlying rational pullback represents the identity of $R\Gamma(U,\mathbb Q)$, so the global mixed Hodge complexes are isomorphic in the localization at underlying rational quasi-isomorphisms.

For a definable holomorphic map $f:U\to V$, close its graph in chosen good compactifications and resolve it to a diagram
\[
 (M,D_M)
 \xleftarrow{\ q\ }
 (T,E)
 \xrightarrow{\ g\ }
 (N,D_N),
\]
where $q$ is a boundary modification inducing the identity on $U$ and $g|_U=f$.

\begin{theorem}[Intrinsic mixed Hodge structures on smooth basic objects]
\label{thm:smooth-basic-mhs}
For every $k\ge0$, there is a contravariant functor
\[
 \mathbf H^k_{\mathcal R,\mathcal C}:
 (\mathsf{SmAZ}^{\mathcal C}_{\mathcal R})^{\mathrm{op}}
 \longrightarrow
 \mathsf{MHS}_{\mathbb Q}
\]
whose underlying vector space is $H^k(U,\mathbb Q)$.  Every class-$\mathcal C$ good compactification computes this mixed Hodge structure through Theorem~\ref{thm:log-mhc}.  For a map represented by the diagram above,
\[
 \boxed{
 \mathbf H^k_{\mathcal R,\mathcal C}(f)
 =
 (q^*)^{-1}g^*.
 }
\]
The map is independent of the compactifications, graph closure, resolution, common refinement, and factorization.  The resulting mixed Hodge structure agrees naturally with Fujiki's on the corresponding class-$\mathcal C$ meromorphic space \cite[Proposition~1.4.1]{Fujiki1980}.
If $U$ is of pure dimension $d$, cup product followed by trace gives a perfect
pairing of mixed Hodge structures
\[
 H_c^k(U,\mathbb Q)\otimes H^{2d-k}(U,\mathbb Q)\longrightarrow\mathbb Q(-d),
\]
where $H_c^k(U,\mathbb Q)$ carries the relative mixed Hodge structure of a
class-$\mathcal C$ good compactification and its boundary.
\end{theorem}

\begin{proof}
For a morphism of good pairs, the functoriality verified in Theorem~\ref{thm:log-mhc} gives a morphism of logarithmic mixed Hodge complexes.  Fujiki's functorial Hodge decomposition on the compact strata is the analytic input \cite[pp.~249--250]{Fujiki}.  Deligne compares compactifications by the resolved-graph argument in \cite[\S3.2.11]{DeligneHodgeII}.  A boundary modification induces the identity on rational cohomology, hence an isomorphism of mixed Hodge structures.  Applying this to the two maps from a common good domination identifies the weight and Hodge filtrations on $H^k(U,\mathbb Q)$.

For a map $f$, the resolved graph diagram consists of morphisms of good pairs.  Define $f^*=(q^*)^{-1}g^*$ on mixed Hodge structures.  Its underlying rational map is the ordinary cohomological pullback.  Any two resolved graph diagrams admit a common domination; functoriality for morphisms of pairs gives a commutative diagram there, and cancellation of the invertible boundary pullbacks makes the two formulas equal.  Applying the same construction to a common resolution of the graph of a composite proves composition.  The identity graph proves the identity axiom.  For the pairing, apply
Fujiki's duality theorem to a good compactification of $U$
\cite[Theorem~1.7.1]{Fujiki1980}.  Appendix~\ref{app:smooth-basic-duality}
identifies the ordinary and compact-support structures entering this pairing.
\end{proof}

Cut an irreducible rational projective curve $N$ at its only singular
point, an ordinary node.  The two pieces are $\mathbb C^*$ and a point.
Their disjoint union has the same scissors class as $N$ and hence
the same compact-support Hodge Euler class.  Yet the two spaces have
different weights in ordinary first cohomology,
\[
 H^1(N,\mathbb Q)=\mathbb Q(0),\qquad
 H^1(\mathbb C^*\amalg\mathrm{pt},\mathbb Q)=\mathbb Q(-1).
\]
Indeed, the normalization of $N$ is $\mathbf P^1$.  The normalization
sequence identifies $H^1(N,\mathbb Q)$ with the cokernel of the
diagonal map $\mathbb Q(0)\to\mathbb Q(0)^2$ to the cohomology in
degree zero of the two points over the node.  For the disjoint union
we have just computed the contribution of $\mathbb C^*$.  To recover
the individual groups we need the maps that describe how the pieces
are attached.

Cirici and Guill\'en construct a functorial weight filtration for analytic
spaces equipped with an equivalence class of compactifications
\cite[Theorem~6.1 and Remark~6.4]{CiriciGuillen}.  For a basic space
the graph comparison identifies the class of its definable witnesses.
We formulate a sufficient condition for the logarithmic complexes to
give functorial mixed Hodge complexes on singular spaces.

For a finite diagram shape $J$, let $\mathsf D_{\mathrm H}^b(J)$ denote the localization of commuting $J$-diagrams of bounded rational mixed Hodge complexes at maps that are underlying rational quasi-isomorphisms at each vertex.  Write $\mathsf D_{\mathrm H}^b$ when $J$ is a point.

The \emph{finite mixed-Hodge descent condition} $(\mathrm{FMHD})_X$ on an object $X\in\mathsf{AC}^{\mathcal C}_{\mathcal R}$ requires a nonempty system of admissible cubical models satisfying clauses (1)--(3) below.  Clause (4) specifies its functorial form on a subcategory.
\begin{enumerate}
\item Each model is a finite proper cubical augmentation of $X$ by smooth class-$\mathcal C$ basic objects giving rational cohomological descent.
\item The face maps admit simultaneous compactifications by smooth pairs with SNC boundary on the components meeting the open part.  Components contained in the boundary have empty open part and contribute the zero complex.  The pullbacks form a commuting diagram on global logarithmic cochain models, so the alternating face maps define the cubical simple.
\item Any two admissible models over $X$ are connected by finite iterated cubical comparisons.  These may change cubical shape or introduce further cubical directions.  After taking simples and a common good truncation, the resulting zigzags of underlying rational quasi-isomorphisms induce path-independent comparisons in $\mathsf D_{\mathrm H}^b$ satisfying the cocycle identity.
\item For functorial descent, the same constructions apply to the finite inverse diagrams of spaces under consideration.  For a diagram indexed by $I$, the comparisons in $\mathsf D_{\mathrm H}^b(I^{\mathrm{op}})$ are natural in maps of diagrams.  These include the diagrams for compositions, products, admissible closed--open decompositions (in particular the cuts used in a smooth basic stratification) and Mayer--Vietoris squares.  Their relative and compact-support models realize the localization, Mayer--Vietoris and K\"unneth maps, with proper pullback for compact supports.  On each smooth basic
stratum $M\setminus D$ the compact-support model is identified
compatibly with the relative complex of the compact pair $(M,D)$.
\end{enumerate}

\begin{theorem}[Conditional singular mixed-Hodge descent]
\label{thm:singular-basic-mhs}
Let $\mathsf D$ be a full subcategory of $\mathsf{AC}^{\mathcal C}_{\mathcal R}$ on which $(\mathrm{FMHD})$ holds functorially.  There are contravariant functors
\[
 \mathsf{Hdg}_{\mathcal R,\mathcal C}:
 \mathsf D^{\mathrm{op}}
 \longrightarrow
 \mathsf D_{\mathrm H}^b
\]
and
\[
 \mathsf{Hdg}_{c,\mathcal R,\mathcal C}:
 \mathsf D^{\mathrm{op}}_{\mathrm{prop}}
 \longrightarrow
 \mathsf D_{\mathrm H}^b
\]
whose rational realizations compute $H^k(X,\mathbb Q)$ and $H_c^k(X,\mathbb Q)$.  They are compatible with admissible closed-open decompositions, analytic-Zariski Mayer--Vietoris squares, and products.

Suppose the $(\mathrm{FMHD})$ augmentation
\[
 (\overline X_\bullet,X_\bullet)\longrightarrow(\overline X,X)
\]
is a finite class-$\mathcal C$ cubical hyperresolution.  Suppose also
that in each smooth compact term the boundary
\[
 D_\alpha=\overline X_\alpha\setminus X_\alpha
\]
is a union of whole components and a reduced SNC divisor on the
remaining components.  With the zero-complex convention of clause~(2)
we then have
\[
 \boxed{
 \mathsf{Hdg}_{\mathcal R,\mathcal C}(X)
 \simeq
 s_{\mathrm{MHC}}\bigl(
 \alpha\longmapsto
 R\Gamma\bigl(\overline X_\alpha,\mathsf{Hdg}_{\log}(\overline X_\alpha,D_\alpha)\bigr)
 \bigr).
 }
\]
The finite iterated comparisons canonically identify the bounded models arising from different compactifications and hyperresolutions.
\end{theorem}

\begin{proof}
Form the simple on the cochain diagram of clause (2) before localization.  Clause (1) identifies the underlying rational complex with $R\Gamma(X,\mathbb Q)$.  The comparison arrows of clause (3) become invertible in $\mathsf D_{\mathrm H}^b$, and the cocycle identity identifies the models consistently for three choices.  Clause (4) applies this comparison to arrows and composable pairs, giving functoriality.  The compact-support diagrams of the same clause give the functor
with proper pullback.  On basic strata these diagrams use compact
pairs.  On a filtered object they include the attaching maps.  The compatible diagrams for cuts, covers and products give the localization and Mayer--Vietoris triangles and the K\"unneth isomorphisms.
\end{proof}

Cutting at the node gives $[N]=[\mathbf P^1]-[\mathrm{pt}]$.  The
Hodge Euler class forgets the diagonal map that determines $H^1(N)$.
In \emph{Mixed Hodge Theory and Analytic Scissors}
\cite[Theorem~5.22 and \S5.27]{KLLMMixedHodgeScissors}
we construct bounded mixed Hodge complexes on
$\mathsf{AZ}^{\mathcal C}_{\mathcal R}$ that retain such maps
functorially and respect localization and products.

\subsection{The compact-support Hodge realization}

Let
\[
 K_{\mathrm{Hdg}}=K_0(\mathsf{MHS}_{\mathbb Q}),
 \qquad
 \mathbb T=[\mathbb Q(-1)].
\]
For a smooth compact class-$\mathcal C$ manifold $M$, set
\[
 \rho_{\mathrm{Hdg}}(M)
 =
 \sum_k(-1)^k[H^k(M,\mathbb Q)].
\]
K\"unneth gives multiplicativity.  If $Z\subset M$ is smooth and closed of codimension $c\geq1$, then
\[
 H^k(\operatorname{Bl}_Z M)
 \cong
 H^k(M)
 \oplus
 \bigoplus_{i=1}^{c-1}H^{k-2i}(Z)(-i),
\]
and
\[
 H^k(E_Z)
 \cong
 \bigoplus_{i=0}^{c-1}H^{k-2i}(Z)(-i).
\]
The usual cohomological splittings respect Hodge types, since their
maps are pullbacks, products with powers of the hyperplane class and
the Gysin map for the exceptional divisor.  Subtracting the two
Euler classes gives the primary blow-up relation, component by
component if the codimension varies.

\begin{theorem}[Virtual compact-support Hodge realization]
\label{thm:virtual-hodge-realization}
There is a unique unital ring homomorphism
\[
 \boxed{
 \chi^{\mathrm{vir}}_{\mathrm{Hdg},c}:
 R_{\mathcal C}
 \longrightarrow
 K_{\mathrm{Hdg}}
 }
\]
such that
\[
 \chi^{\mathrm{vir}}_{\mathrm{Hdg},c}([M])
 =
 \sum_k(-1)^k[H^k(M,\mathbb Q)]
\]
for every smooth compact class-$\mathcal C$ manifold.  It satisfies
\[
 \boxed{
 \chi^{\mathrm{vir}}_{\mathrm{Hdg},c}(\mathbb L)
 =\mathbb T.
 }
\]
For a smooth basic frontier stratification with class-$\mathcal C$ good compactifications,
\[
 \boxed{
 \chi^{\mathrm{vir}}_{\mathrm{Hdg},c}([X])
 =
 \sum_{a\in A}\sum_{I\subseteq[r_a]}(-1)^{|I|}
 \sum_k(-1)^k[H^k(D_{a,I},\mathbb Q)].
 }
\]
For every basic $X$ with a class-$\mathcal C$ compact witness,
\[
 \chi^{\mathrm{vir}}_{\mathrm{Hdg},c}([X])
 =\sum_k(-1)^k[H_c^k(X,\mathbb Q)]
\]
with Fujiki's mixed Hodge structures.  The same formula holds on any
subcategory satisfying $(\mathrm{FMHD})$ functorially, with the
structures of Theorem~\ref{thm:singular-basic-mhs}.
\end{theorem}

\begin{proof}
The compact calculation and Theorem~\ref{thm:universal-realization}
give the ring homomorphism and the stratum formula.
The identity $\mathbb L=[\mathbf P^1]-[\mathrm{pt}]$ gives the Tate class.

For a compact reduced space $Y$ of class $\mathcal C$, write
$e(Y)=\sum_k(-1)^k[H^k(Y,\mathbb Q)]$.  We prove
$e(Y)=\chi^{\mathrm{vir}}_{\mathrm{Hdg},c}([Y])$ by induction on dimension.
The smooth case holds by construction.  Otherwise put
$Z=\operatorname{Sing}Y$ and take a resolution $\pi:\widetilde Y\to Y$
which is an isomorphism off $Z$, with no component lying over $Z$.
Put $E=(\pi^{-1}Z)_{\mathrm{red}}$.  Pullback
\[
 H^k(Y,Z;\mathbb Q)\longrightarrow H^k(\widetilde Y,E;\mathbb Q)
\]
is a morphism of mixed Hodge structures by
\cite[Proposition~1.4.1 and the following paragraph, p.~638]{Fujiki1980}.
It is an isomorphism since both sides compute the compactly supported
cohomology of $Y\setminus Z$.  The two relative exact sequences give
\[
 e(Y)=e(\widetilde Y)-e(E)+e(Z).
\]
The same relation holds in the scissors ring.  Both $E$ and $Z$ are
of class $\mathcal C$ and of smaller dimension, so induction applies.

Now write $X=Y\setminus D$ with $Y$ compact of class $\mathcal C$.
Theorem~\ref{thm:graph-comparison} places all definable witnesses in
one meromorphic compactification class.  Fujiki defines the structure
on $H_c^k(X,\mathbb Q)$ by $H^k(Y,D;\mathbb Q)$.  The exact sequence
of this pair gives
\[
 \sum_k(-1)^k[H_c^k(X,\mathbb Q)]
 = e(Y)-e(D)=\chi^{\mathrm{vir}}_{\mathrm{Hdg},c}([X]).
\]

Under functorial $(\mathrm{FMHD})$, clause~(4) gives localization
along a smooth basic stratification.  On each stratum the relative
complex of a good compactification gives the same alternating sum
over smooth compact boundary intersections as in the stratum formula.
\end{proof}

Taking Hodge characters gives a ring homomorphism
\[
 E_{\mathcal C,c}:R_{\mathcal C}\longrightarrow\mathbb Z[u,v]
\]
with
\[
 E_{\mathcal C,c}(\mathbb L)=uv.
\]
For a basic $X$ with a class-$\mathcal C$ compact witness, or on a
subcategory satisfying $(\mathrm{FMHD})$ functorially, we have
\[
 E_{\mathcal C,c}(X;u,v)
 =
 \sum_{k,p,q}(-1)^k
 \dim_{\mathbb C}
 \operatorname{Gr}_F^p\operatorname{Gr}_{p+q}^W
 H_c^k(X,\mathbb C)\,u^pv^q.
\]
If $X$ is nonempty of complex dimension $n$, then
\[
 \boxed{
 [u^nv^n]E_{\mathcal C,c}(X;u,v)
 =c_n(X),
 }
\]
where $c_n(X)$ is the number of $n$-dimensional irreducible components.  In particular, every nonempty effective class is nonzero in $R_{\mathcal C}$.

On algebraic varieties we recover Deligne's compact-support Hodge
Euler class.  Indeed, both constructions agree on smooth projective
varieties, which generate the algebraic scissors ring
\cite{Bittner2004}.  If
\[
 a_{\mathcal C}:K_0(\operatorname{Var}_{\mathbb C})\longrightarrow R_{\mathcal C}
\]
is analytification followed by the class-$\mathcal C$ comparison, then
\[
 \boxed{
 \chi^{\mathrm{vir}}_{\mathrm{Hdg},c}\circ a_{\mathcal C}
 =
 \chi^{\mathrm{Del}}_{\mathrm{Hdg},c}.
 }
\]
The image of $a_{\mathcal C}$ is proper.  Choose a simple complex torus $T$
of dimension at least two with $\operatorname{NS}(T)=0$
\cite[Definition~1.2 and Theorem~1.3]{BandmanZarhin2023}.  Under the
correspondence between complex tori up to isogeny and rational Hodge
structures of type $\{(1,0),(0,1)\}$, simplicity of $T$ gives simplicity
of $H^1(T,\mathbb Q)$ \cite[Introduction]{CharlesTori}.  A polarization
would make $T$ an abelian variety, contrary to $\operatorname{NS}(T)=0$.

Take the weight-one graded piece and pass to the Grothendieck group
of pure weight-one Hodge structures modulo the subgroup generated by
polarizable structures.  Every algebraic compact-support class maps
to zero.  The class $\chi^{\mathrm{vir}}_{\mathrm{Hdg},c}([T])$ maps
to $-[H^1(T,\mathbb Q)]$, which is nonzero since every simple
constituent of a polarizable pure Hodge structure is polarizable.  Hence
\[
 \boxed{
 [T]\notin\operatorname{im}(a_{\mathcal C}).
 }
\]
This separation concerns the algebraic comparison image.  It gives no injectivity statement for $a_{\mathcal C}$ or for $\iota_{\mathcal C}:R_{\mathcal C}\to R_{\mathrm{an}}$.

On algebraic varieties the signed Hodge polynomial determines the dot coefficients of the barcode, as shown in Theorem~\ref{thm:barcode-algebraic-calibration}.  To construct the barcode on $R_{\mathrm{an}}$, we return to Theorem~\ref{thm:universal-realization} and use the Dolbeault double complexes of all smooth compact complex manifolds as the compact invariant.

\section{Effective double complexes}
\label{sec:effective-double-complexes}

For a smooth compact complex manifold, the Dolbeault double complex determines both Fr\"olicher spectral sequences and the relative position of the two filtrations on de Rham cohomology.  To retain its indecomposable summands, we use the split Grothendieck group.  Exact-sequence relations would identify double complexes with different zigzag decompositions.

A bounded double complex over $\mathbb C$ is a bigraded vector space
\[
 A=\bigoplus_{(p,q)\in\mathbb Z^2}A^{p,q}
\]
with finite bidegree support and differentials
\[
 \partial:A^{p,q}\longrightarrow A^{p+1,q},
 \qquad
 \bar\partial:A^{p,q}\longrightarrow A^{p,q+1},
\]
satisfying
\[
 \partial^2=\bar\partial^2=0,
 \qquad
 \partial\bar\partial+\bar\partial\partial=0.
\]
The total differential is $d=\partial+\bar\partial$.  The column and row filtrations give two Fr\"olicher spectral sequences, denoted
\[
 {}^{\bar\partial}E_r(A),
 \qquad
 {}^{\partial}E_r(A).
\]
Their first pages are the $\bar\partial$- and $\partial$-cohomology groups.

There are two elementary shapes. A \emph{square} has a one-dimensional space at each vertex of a unit square and isomorphisms along its four edges. A \emph{zigzag} has one-dimensional spaces along a path of alternating horizontal and vertical steps. Its arrows are isomorphisms and at each interior vertex both point in or both point out. The length counts the vertices. A single vertex is a \emph{dot}.

\begin{definition}[$E_r$-equivalence]
\label{def:Er-equivalence}
For $1\le r<\infty$, a morphism $f:A\to B$ is an $E_r$-equivalence if it induces isomorphisms on both spectral sequences at page $r$:
\[
 {}^{\bar\partial}E_r(f),
 \qquad
 {}^{\partial}E_r(f).
\]
An $E_\infty$-equivalence is an isomorphism on total cohomology which is strict for the two induced filtrations.
\end{definition}

An $E_r$-equivalence is an $E_s$-equivalence for every $s\ge r$.  Requiring both spectral sequences makes the equivalence compatible with complex conjugation and with the real structure carried by differential forms.

A double complex is effective when
\[
 A^{p,q}=0
 \qquad\text{for }p<0\text{ or }q<0.
\]
Let $\mathsf{DC}^{+,b}_{\mathrm{fd}}$ be the category of finite-dimensional bounded effective double complexes.  The finite-dimensional condition means
\[
 \sum_{p,q}\dim_{\mathbb C}A^{p,q}<\infty.
\]
If a compact complex manifold $M$ has positive dimension, even its space of smooth functions is infinite-dimensional. Theorem~\ref{thm:finite-reduction} gives its Dolbeault double complex a finite representative up to $E_1$-equivalence.

For homogeneous $a\in A^{p,q}$, put $|a|=p+q$.  The tensor product carries the differentials
\[
 \partial(a\otimes b)
 =\partial a\otimes b+(-1)^{|a|}a\otimes\partial b,
\]
\[
 \bar\partial(a\otimes b)
 =\bar\partial a\otimes b+(-1)^{|a|}a\otimes\bar\partial b.
\]
These formulas make the localized finite-dimensional category symmetric monoidal.  Its unit is the one-dimensional double complex concentrated in bidegree $(0,0)$.

\begin{definition}[Effective page ring]
\label{def:effective-page-ring}
For $r\in\mathbb Z_{\ge1}\cup\{\infty\}$, set
\[
 \boxed{
 R_r^+
 =
 K_0^\oplus\bigl(\mathsf{DC}^{+,b}_{\mathrm{fd}}[E_r^{-1}]\bigr).
 }
\]
The relation is
\[
 [A\oplus B]=[A]+[B],
\]
and multiplication is induced by tensor product.
\end{definition}

We localize at the $E_r$-equivalences of Definition~\ref{def:Er-equivalence}, using both Fr\"olicher spectral sequences as in \cite[Definition~10]{Stelzig2019}. Stelzig's isomorphism criterion \cite[Proposition~11]{Stelzig2019} says that two bounded double complexes are $E_r$-isomorphic precisely when their multiplicities agree for every odd zigzag and every even zigzag of length at least $2r$.  His construction of the localized Grothendieck rings and their multiplication is given in \cite[Lemma~15, Proposition~16, and Theorem~17]{Stelzig2019}, with the first-quadrant form in \cite[Corollary~18]{Stelzig2019}.

Finite-dimensional first-quadrant complexes form a full subcategory of Stelzig's bounded category, closed under finite direct sums and tensor products. Every summand of a first-quadrant complex is again supported in the first quadrant, and every zigzag with this support belongs to the subcategory. We may therefore compare two effective complexes there by deleting their squares and the even zigzags invisible on page $r$.

The $+$ records support in the first quadrant. Group completion allows negative coefficients. Since the only additive relations come from direct sums, the group retains the multiplicities of the indecomposables visible on page $r$. Tensor product distributes over direct sum and preserves $E_r$-equivalences by the K\"unneth isomorphisms on both spectral sequences. It gives $R_r^+$ its commutative unital ring structure.

\subsection{Finite reduction}

Every bounded double complex is a direct sum of squares and zigzags,
uniquely up to isomorphism and ordering
\cite[Theorem~1.1]{StelzigDoubleComplexes}.  Boundedness puts a bound
on the length of a zigzag.  Even so, a given shape can occur infinitely
often if the spaces in the double complex are infinite-dimensional.

\begin{theorem}[Finite reduction]
\label{thm:finite-reduction}
Let $A$ be a bounded effective double complex whose two $E_1$-pages are finite-dimensional.  Then there is a decomposition
\[
 A\cong A_{\mathrm{min}}\oplus A_{\square},
\]
where $A_{\mathrm{min}}$ is a finite-dimensional direct sum of zigzags and $A_{\square}$ is a possibly infinite direct sum of squares.  The isomorphism class of $A_{\mathrm{min}}$ is independent of the decomposition.  The projection
\[
 A\longrightarrow A_{\mathrm{min}}
\]
is an $E_1$-equivalence.  We may therefore define, for every $r\ge1$ including $r=\infty$,
\[
 \boxed{
 [A]_r=[A_{\mathrm{min}}]\in R_r^+.
 }
\]
This class is independent of all choices.  If $A$ and $B$ satisfy the same hypotheses, then
\[
 [A\oplus B]_r=[A]_r+[B]_r,
 \qquad
 [A\otimes B]_r=[A]_r[B]_r.
\]
\end{theorem}

\begin{proof}
Apply the general square-and-zigzag decomposition.  Every zigzag has nonzero cohomology in at least one of the two first pages.  Finite-dimensionality of both first pages therefore permits only finitely many zigzag summands, counted with multiplicity; their sum is the finite-dimensional bicomplex $A_{\mathrm{min}}$.  All remaining summands are squares.  Uniqueness in the decomposition theorem makes the isomorphism class of $A_{\mathrm{min}}$ intrinsic, and squares are $E_1$-acyclic, so the projection is an $E_1$-equivalence.

Direct sums preserve this reduction.  Tensor product preserves $E_1$-equivalences by the two K\"unneth isomorphisms over $\mathbb C$.  Tensoring the two projections consequently identifies the $E_r$-class of $A\otimes B$ with that of the finite-dimensional bicomplex $A_{\mathrm{min}}\otimes B_{\mathrm{min}}$, for every $r\ge1$.  This proves the formulas.
\end{proof}

Thus $[A]_r$ is independent of the choice of finite summand. In Section~\ref{sec:zigzags-minimal} the ABC and BCA constructions give functorial models of this same minimal class.

\subsection{Squares and zigzags}

The finite-dimensional decomposition theorem gives a noncanonical direct-sum decomposition into squares and zigzags, with uniquely determined multiplicities of every shape \cite[Theorem~3]{Stelzig2019}.  Its consequence in the split Grothendieck group is canonical.  The passage from the decomposition to $E_r$-classes uses the two-spectral-sequence criterion of \cite[Proposition~11]{Stelzig2019}; the resulting unrestricted and first-quadrant Grothendieck rings are computed in \cite[Theorem~17 and Corollary~18]{Stelzig2019}.

\begin{theorem}[Zigzag basis]
\label{thm:zigzag-basis}
Let $\mathfrak Z_r^+$ be the set of effective odd zigzags together with the effective even zigzags of length at least $2r$.  Then
\[
 \boxed{
 R_r^+
 \cong
 \bigoplus_{S\in\mathfrak Z_r^+}\mathbb Z[S].
 }
\]
Squares vanish in every $R_r^+$.  An even zigzag of length $2\ell$ survives precisely for $\ell\ge r$, and every odd zigzag survives at every page.  Thus
\[
 R_\infty^+
 \cong
 \bigoplus_{S\in\mathfrak Z_{\mathrm{odd}}^+}\mathbb Z[S].
\]
\end{theorem}

\begin{proof}
Let $A$ be an object of $\mathsf{DC}^{+,b}_{\mathrm{fd}}$.  Its square-and-zigzag decomposition contains only summands supported in the first quadrant.  Remove the squares and the even zigzags of length strictly less than $2r$, and denote the remaining direct sum by $A^{(r)}$.  The projection from $A$ to $A^{(r)}$ is an $E_r$-equivalence for both spectral sequences, and $A^{(r)}$ is still finite-dimensional, bounded, and effective.

Conversely, an isomorphism in the localization induces isomorphisms
of the bifiltered total cohomology and, for finite $r$, of both spectral
sequences from page $r$ on.  Indeed, each of these functors inverts the
maps being localized.  The two filtrations recover the odd multiplicities
and the ranks of the page differentials recover the surviving even ones
\cite[Propositions~6 and~11]{Stelzig2019}.  Thus $A^{(r)}$ is unique up to
isomorphism.  Every finite multiplicity function on $\mathfrak Z_r^+$ is realized by the corresponding direct sum of first-quadrant zigzags.  The commutative monoid of localized isomorphism classes under direct sum is consequently the free commutative monoid on $\mathfrak Z_r^+$, and its group completion is the displayed free abelian group.  This is precisely the additive first-quadrant specialization of \cite[Theorem~17 and Corollary~18]{Stelzig2019}.  Proposition~16 of that paper shows that tensor product respects the same reductions, so this additive identification is compatible with the ring structure.
\end{proof}

Equality in $R_r^+$ means coefficientwise equality of the visible zigzag multiplicities; no splitting of the double complex is chosen, since the class records the uniquely determined multiplicity function.  Odd zigzags carry total cohomology together with the two limiting filtrations, whereas an even zigzag of length $2\ell$ carries a single differential on page $\ell$.  The basis therefore separates the persistent bifiltered classes from the successive Fr\"olicher differentials.

Let $D_{a,b}$ denote the dot in bidegree $(a,b)$.  We write
\[
 \rho=[D_{0,1}],
 \qquad
 \upsilon=[D_{1,0}].
\]
For each orientation of the even zigzag of length $2\ell$, choose the translate whose support has minimum row and minimum column both zero. Write $x_\ell$ for the class with page-$\ell$ differential from $(0,\ell-1)$ to $(\ell,0)$ and $y_\ell$ for the class of its transpose. Every effective even zigzag of this length is a unique translate of one of the two. Translation by $(a,b)$ multiplies its class by $\upsilon^a\rho^b$.

\begin{proposition}[Page quotients]
\label{prop:page-quotients}
Passing from page one to page $r$ kills precisely the generators $x_\ell,y_\ell$ with $\ell<r$.  Hence
\[
 \boxed{
 R_r^+
 \cong
 R_1^+/(x_1,\ldots,x_{r-1},y_1,\ldots,y_{r-1})
 }
 \qquad(r<\infty),
\]
and
\[
 \boxed{
 R_\infty^+
 \cong
 R_1^+/(x_\ell,y_\ell\mid\ell\ge1).
 }
\]
\end{proposition}

\begin{proof}
The localization functor from $E_1$-equivalence to $E_r$-equivalence sends an odd zigzag and an even zigzag of length at least $2r$ to the basis element of the same shape.  It sends an even zigzag of length $2\ell$ with $\ell<r$ to zero.  Theorem~\ref{thm:zigzag-basis}, using the criterion of \cite[Proposition~11]{Stelzig2019}, therefore identifies the additive kernel with the free span of precisely those page-invisible shapes.

The page map is a ring homomorphism, so its kernel contains the ideal generated by all $x_\ell,y_\ell$ with $\ell<r$. Conversely, each basis element of the kernel is a dot translate of one of these generators and therefore lies in the ideal. This proves the quotient formula for finite $r$. For $r=\infty$ the same argument includes every even length.
\end{proof}

Composing the barcode with these quotient maps will give the
successive page invariants in Section~\ref{sec:motivic-frolicher}.

\subsection{Conjugation and the Tate dot}

Define the conjugate transpose of a double complex by
\[
 (\mathfrak cA)^{p,q}=\overline{A^{q,p}},
\]
with the two differentials exchanged.  This operation is monoidal and preserves $E_r$-equivalences.  It induces a ring involution
\[
 \mathfrak c_r:R_r^+\longrightarrow R_r^+.
\]
A real double complex consists of an isomorphism
\[
 \sigma:A\xrightarrow{\sim}\mathfrak cA
\]
satisfying
\[
 \mathfrak c(\sigma)\circ\sigma=\operatorname{id}_A.
\]
This datum is carried by the double complex of forms through complex conjugation.  A class fixed by $\mathfrak c_r$ need not possess a representative equipped with such descent data.

The dot in bidegree $(1,1)$ plays the role of a Tate class.

\begin{definition}[Tate dot]
\label{def:tate-dot}
Set
\[
 \boxed{
 \tau=[D_{1,1}]=\rho\upsilon.
 }
\]
For a double complex $A$, tensoring with $D_{1,1}$ shifts every bidegree by $(1,1)$.
\end{definition}

\begin{theorem}[Effectivity of the Tate dot]
\label{thm:tate-dot-effectivity}
For every $r$, the element $\tau\in R_r^+$ is nonzero, noninvertible, and a non-zero-divisor.  On the zigzag basis,
\[
 \tau[S]=[S+(1,1)].
\]
If $R_r$ denotes the unrestricted $\mathbb Z^2$-graded ring, then
\[
 \boxed{
 R_r^+[\tau^{-1}]\xrightarrow{\sim}R_r.
 }
\]
Consequently $R_r/(\tau)=0$.  The effective quotient $R_r^+/(\tau)$ is nonzero.
\end{theorem}

\begin{proof}
Diagonal translation preserves zigzag type and length, and distinct zigzags have distinct translates.  Multiplication by $\tau$ is therefore injective on the free abelian group generated by the zigzags.  Every zigzag in its image is supported in the strict interior $p,q\ge1$, so the unit dot $D_{0,0}$ is not in the image.  Every unrestricted zigzag becomes effective after a sufficiently large diagonal translation, which gives the localization isomorphism.
\end{proof}

\begin{proposition}[Boundary zigzags]
\label{prop:boundary-zigzags}
Additively,
\[
 \boxed{
 R_r^+/(\tau)
 \cong
 \bigoplus_{\substack{S\in\mathfrak Z_r^+\\
 \operatorname{supp}(S)\cap(\{p=0\}\cup\{q=0\})\ne\varnothing}}
 \mathbb Z[S].
 }
\]
\end{proposition}

\begin{proof}
A zigzag is divisible by $\tau$ exactly when its support lies in the strict interior of the first quadrant.  The free zigzag basis gives the assertion.
\end{proof}

The boundary zigzags form an additive basis of the quotient.  To multiply two basis elements, decompose their tensor product and discard the summands supported in the interior.  Section~\ref{sec:tate-boundary} applies this quotient to compact bimeromorphic maps.

\section{Compact double-complex identities}
\label{sec:compact-double-complex-identities}

Let $M$ be a smooth compact complex manifold.  Its Dolbeault double complex is
\[
 \mathcal A_M
 =
 \bigl(\mathcal A^{\bullet,\bullet}(M),\partial,\bar\partial\bigr).
\]
It is effective, has finite bidegree support, and has finite-dimensional $E_1$-pages.  Thus it defines a class
\[
 [\mathcal A_M]_1\in R_1^+.
\]
Here the brackets denote the class of the finite minimal reduction of Theorem~\ref{thm:finite-reduction}. Conjugation on forms fixes this class under $\mathfrak c_1$. To give a chosen finite representative a real structure one must specify the conjugation on it.

The Bittner presentation requires the behaviour of $[\mathcal A_M]_1$ under products and blow-ups.  The projective-bundle calculation enters the blow-up relation through its exceptional divisor $\mathbf P(N_{Z/M})$.

\subsection{Products and diagonal shifts}

For compact complex manifolds $M$ and $N$, exterior product of forms gives a morphism
\[
 \mathcal A_M\otimes\mathcal A_N
 \longrightarrow
 \mathcal A_{M\times N}.
\]
The tensor differentials use the total-degree signs fixed in Section~\ref{sec:effective-double-complexes}.

\begin{theorem}[Compact K\"unneth identity]
\label{thm:compact-double-complex-kunneth}
Exterior product is an $E_1$-equivalence.  Consequently
\[
 \boxed{
 [\mathcal A_{M\times N}]_1
 =
 [\mathcal A_M]_1[\mathcal A_N]_1.
 }
\]
Disjoint union gives addition and $[\mathcal A_{\mathrm{pt}}]_1=1$.
\end{theorem}

\begin{proof}
The column spectral sequence begins with Dolbeault cohomology.  The Dolbeault K\"unneth theorem identifies its first page with the tensor product of the first pages of $M$ and $N$.  Complex conjugation gives the same statement for the row spectral sequence.  Thus exterior product is an $E_1$-equivalence.  The statements about disjoint union and the point are immediate from forms.
\end{proof}

For an integer $i\ge0$, write $A[i]$ for the diagonal shift
\[
 A[i]^{p,q}=A^{p-i,q-i}.
\]
Then
\[
 [A[i]]_1=\tau^i[A]_1.
\]
The sign of this shift is fixed by
\[
 [\mathcal A_{\mathbf P^1}]_1=1+\tau.
\]

\subsection{Projective bundles}

Let $V\to M$ be a holomorphic vector bundle of rank $e\geq1$, and let $\mathbf P(V)$ parametrize lines in the fibres.  Choose a Hermitian metric and let $\omega$ be a real $(1,1)$-form representing the first Chern class of the tautological line bundle.  Pullback from $M$, followed by multiplication by $1,\omega,\ldots,\omega^{e-1}$, gives the comparison with the fibre cohomology of $\mathbf P^{e-1}$.

\begin{theorem}[Projective-bundle identity]
\label{thm:compact-projective-bundle}
There is an $E_1$-equivalence
\[
 \mathcal A_{\mathbf P(V)}
 \simeq_1
 \bigoplus_{i=0}^{e-1}\mathcal A_M[i].
\]
Hence
\[
 \boxed{
 [\mathcal A_{\mathbf P(V)}]_1
 =
 (1+\tau+\cdots+\tau^{e-1})[\mathcal A_M]_1.
 }
\]
\end{theorem}

\begin{proof}
The powers $1,\omega,\ldots,\omega^{e-1}$ restrict to the standard basis of the Dolbeault cohomology of each projective fibre.  The Dolbeault Leray--Hirsch theorem identifies the first page of the direct sum with that of $\mathbf P(V)$.  Conjugation preserves $\omega$, so the transposed first page is identified as well.  This is Stelzig's projective-bundle comparison
\cite[Theorem~26(1)]{Stelzig2019}.
\end{proof}

The comparison is an additive $E_1$-equivalence of double complexes.  Its $E_1$-class depends only on the rank of $V$ and the class of the base, including holomorphically nontrivial bundles.

\subsection{Blow-ups}

Let $Z\subset M$ be a smooth closed submanifold of constant codimension $c\geq1$, let
\[
 \widetilde M=\operatorname{Bl}_Z M,
 \qquad
 E_Z=\mathbf P(N_{Z/M}).
\]
The exceptional quotient contributes the positive diagonal shifts of the centre.  Stelzig's comparison gives the following $E_1$-decomposition \cite{StelzigBlowup,StelzigDoubleComplexes}.

\begin{theorem}[Compact blow-up identity]
\label{thm:compact-double-complex-blowup}
There is an $E_1$-equivalence
\[
 \mathcal A_{\widetilde M}
 \simeq_1
 \mathcal A_M
 \oplus
 \bigoplus_{i=1}^{c-1}\mathcal A_Z[i].
\]
Consequently
\[
 \boxed{
 [\mathcal A_{\widetilde M}]_1
 =
 [\mathcal A_M]_1
 +
 (\tau+\cdots+\tau^{c-1})[\mathcal A_Z]_1,
 }
\]
and
\[
 \boxed{
 [\mathcal A_{E_Z}]_1
 =
 (1+\tau+\cdots+\tau^{c-1})[\mathcal A_Z]_1.
 }
\]
In particular,
\[
 \boxed{
 [\mathcal A_{\widetilde M}]_1-[\mathcal A_{E_Z}]_1
 =
 [\mathcal A_M]_1-[\mathcal A_Z]_1.
 }
\]
\end{theorem}

\begin{proof}
For $c=1$ the blow-up is the identity.  For $c\geq2$ apply
Stelzig's decomposition \cite[Theorem~26(3)]{Stelzig2019}
on each connected component.  In the comparison of
\cite[Theorem~10]{StelzigBlowup}, the two maps are pushforward to
currents on $M$ and restriction to $E_Z$ modulo pullback from $Z$.
The projective-bundle formula identifies the latter contribution
with the shifts $1,\ldots,c-1$.  Subtracting the full projective-bundle
formula for $E_Z$ gives the last identity.
\end{proof}

A disconnected centre is treated componentwise, with its codimension allowed to vary from one open-and-closed component to another.  If $Z=\coprod_\alpha Z_\alpha$ with codimensions $c_\alpha\geq1$, then
\[
 [\mathcal A_{\operatorname{Bl}_Z M}]_1
 -\tau[\mathcal A_{E_Z}]_1
 =
 [\mathcal A_M]_1
 -\sum_\alpha\tau^{c_\alpha}[\mathcal A_{Z_\alpha}]_1.
\]

In particular, for a centre of constant codimension $c\geq1$ the weighted identity reads
\[
 \boxed{
 [\mathcal A_{\widetilde M}]_1
 -\tau[\mathcal A_{E_Z}]_1
 =
 [\mathcal A_M]_1
 -\tau^c[\mathcal A_Z]_1.
 }
\]
\begin{example}[A point on a surface]
For $\widetilde M=\operatorname{Bl}_p\mathbf P^2$,
\[
 [\mathcal A_{\widetilde M}]_1
 =1+2\tau+\tau^2.
\]
The exceptional divisor has class $1+\tau$, and the weighted centre term is $\tau^2$.
\end{example}

The compact assignment
\[
 M\longmapsto[\mathcal A_M]_1
\]
is therefore split additive, multiplicative, unital, and compatible with the primary blow-up relation.  These are exactly the compact hypotheses of Theorem~\ref{thm:universal-realization}.

The projective-bundle formula also annihilates the compact projective-bundle defect.  Applied to $V\oplus\mathbf1$, it gives
\[
 [\mathcal A_{\mathbf P(V\oplus\mathbf1)}]_1
 -[\mathcal A_{\mathbf P(V)}]_1
 =\tau^e[\mathcal A_M]_1.
\]
The complement of $\mathbf P(V)$ in $\mathbf P(V\oplus\mathbf1)$ is the total space of $V$. When a bundle extends across a good compactification, the same computation applies on each boundary intersection. Section~\ref{sec:bundle-defects} treats the resulting bundle relations and the larger ideals defined by all admissible bundles.

Every $E_1$-identity above survives on every later page.  Writing $\tau_r$ for the image of $\tau$ in $R_r^+$, one has
\[
 [\mathcal A_{M\times N}]_r
 =
 [\mathcal A_M]_r[\mathcal A_N]_r,
\]
\[
 [\mathcal A_{\mathbf P(V)}]_r
 =
 (1+\tau_r+\cdots+\tau_r^{e-1})[\mathcal A_M]_r,
\]
and the corresponding primary blow-up relation in $R_r^+$.  In Section~\ref{sec:motivic-frolicher} they give compatible realizations of the barcode on successive pages.

\section{The motivic barcode}
\label{sec:motivic-barcode}

The compact identities of Section~\ref{sec:compact-double-complex-identities} allow us to evaluate the alternating boundary formula of Theorem~\ref{thm:analytic-bittner} in $R_1^+$.  This extends the double-complex class from smooth compact manifolds to every analytic-constructible space.

\subsection{Construction and intrinsic formula}

On the compact blow-up ring define
\[
 \mu_{\mathrm{bar}}^B([M])=[\mathcal A_M]_1.
\]

\begin{theorem}[Motivic barcode]
\label{thm:motivic-barcode}
There is a unique unital ring homomorphism
\[
 \boxed{
 \mu_{\mathrm{bar}}:
 R_{\mathrm{an}}
 \longrightarrow
 R_1^+
 }
\]
whose value on a smooth compact complex manifold is $[\mathcal A_M]_1$.

Let
\[
 X=\coprod_{a\in A}U_a,
 \qquad
 U_a=M_a\setminus D_a,
 \qquad
 D_a=\bigcup_{i=1}^{r_a}D_{a,i},
\]
be a smooth-basic frontier stratification with good compactifications.  Then
\[
 \boxed{
 \mu_{\mathrm{bar}}([X])
 =
 \sum_{a\in A}\sum_{I\subseteq[r_a]}
 (-1)^{|I|}[\mathcal A_{D_{a,I}}]_1.
 }
\]
The right-hand side is independent of all choices entering the stratification and compactification.
\end{theorem}

\begin{proof}
Theorem~\ref{thm:compact-double-complex-kunneth} and Theorem~\ref{thm:compact-double-complex-blowup} make the compact assignment a multiplicative blow-up invariant.  The universal realization theorem gives a homomorphism on $\mathcal B_{\mathrm{an}}$, and Theorem~\ref{thm:analytic-bittner} transports it to $R_{\mathrm{an}}$.  The displayed expression is the alternating boundary formula for the inverse Bittner class.
\end{proof}

On a smooth compact manifold the finite minimal reduction of its Dolbeault double complex represents the barcode. For a singular or noncompact space the boundary formula gives a virtual class. Each compact term has nonnegative zigzag coefficients, but boundary terms can enter the sum with a minus sign.

The construction is compatible with the class-$\mathcal C$ comparison map:
\[
 \mu_{\mathrm{bar}}\circ\iota_{\mathcal C}
 =
 \mu_{\mathrm{bar}}^{\mathcal C},
\]
where the right-hand side is obtained from the internal class-$\mathcal C$ Bittner presentation.  No injectivity property of $\iota_{\mathcal C}$ enters this identity.

\subsection{The Lefschetz class and elementary calculations}

The projective-line calculation fixes the Tate convention:
\[
 [\mathcal A_{\mathbf P^1}]_1=1+\tau.
\]
Since $\mathbb L=[\mathbf P^1]-[\mathrm{pt}]$ in $R_{\mathrm{an}}$, one obtains
\[
 \boxed{
 \mu_{\mathrm{bar}}(\mathbb L)=\tau.
 }
\]
The distinct dots $D_{m,m}$ imply that
\[
 \mathbb Z[t]\longrightarrow R_{\mathrm{an}},
 \qquad
 t\longmapsto\mathbb L,
\]
is injective.  In particular,
\[
 \mathbb L^m\neq0
 \qquad(m\ge0).
\]
This calculation alone does not test regularity of $\mathbb L$ in the source
ring.  Corollary~\ref{cor:theta-analytic-survival} below supplies a nonzero
annihilator and proves that $\mathbb L$ is a zero divisor.

The basic examples are
\[
 \mu_{\mathrm{bar}}([\mathbf P^n])
 =1+\tau+\cdots+\tau^n,
\]
\[
 \mu_{\mathrm{bar}}([\mathbb C^n])=\tau^n,
\]
and
\[
 \boxed{
 \mu_{\mathrm{bar}}([\mathbb C^*])=\tau-1.
 }
\]
For a smooth compact curve $C$ of genus $g$,
\[
 \mu_{\mathrm{bar}}([C])
 =1+g\rho+g\upsilon+\tau.
\]
Removing $s$ points subtracts $s$.  An irreducible complete rational curve with one node and no other
singularities has barcode $1+\tau-2+1=\tau$ by normalization.

The coefficient of $D_{0,0}$ in $\tau-1$ is $-1$. An effective double complex with a finite minimal reduction has nonnegative zigzag multiplicities, so none represents this class. The smooth forms on $\mathbb C^*$ have infinite-dimensional Dolbeault cohomology. The finite expression $\tau-1$ comes from removing two points from $\mathbf P^1$.

Complex conjugation on compact forms and uniqueness of the realization give
\[
 \boxed{
 \mathfrak c_1\circ\mu_{\mathrm{bar}}
 =
 \mu_{\mathrm{bar}}.
 }
\]
Thus every motivic barcode class is fixed by the involution.  A fixed virtual class need not have an actual representative with real descent data.

\subsection{Polynomial shadows and algebraic calibration}

Taking the $\bar\partial$-cohomology dimensions defines a ring homomorphism
\[
 \operatorname{Dol}_1:R_1^+\longrightarrow\mathbb Z[u,v],
\]
\[
 \operatorname{Dol}_1([A])
 =
 \sum_{p,q}\dim_{\mathbb C}H_{\bar\partial}^{p,q}(A)u^pv^q.
\]
It satisfies
\[
 \operatorname{Dol}_1(\upsilon)=u,
 \qquad
 \operatorname{Dol}_1(\rho)=v,
 \qquad
 \operatorname{Dol}_1(\tau)=uv.
\]

\begin{definition}[Virtual Dolbeault realization]
\label{def:virtual-dolbeault}
Set
\[
 \boxed{
 H_{\mathrm{Dol}}^{\mathrm{vir}}
 =
 \operatorname{Dol}_1\circ\mu_{\mathrm{bar}}:
 R_{\mathrm{an}}
 \longrightarrow
 \mathbb Z[u,v].
 }
\]
\end{definition}

For a smooth compact manifold $M$,
\[
 H_{\mathrm{Dol}}^{\mathrm{vir}}([M])
 =
 \sum_{p,q}h_{\bar\partial}^{p,q}(M)u^pv^q.
\]
For singular and noncompact spaces the polynomial is the image of the virtual barcode class.

Let
\[
 a_{\mathrm{an}}:
 K_0(\operatorname{Var}_{\mathbb C})
 \longrightarrow R_{\mathrm{an}}
\]
be analytification, and let $E_c$ be the compact-support Hodge--Deligne polynomial.  Define the signed dot embedding
\[
 \jmath_{\mathrm{dot}}:\mathbb Z[u,v]\hookrightarrow R_1^+,
 \qquad
 u\longmapsto-\upsilon,
 \quad
 v\longmapsto-\rho.
\]

\begin{theorem}[Algebraic calibration]
\label{thm:barcode-algebraic-calibration}
The diagram
\[
 \begin{array}{ccc}
 K_0(\operatorname{Var}_{\mathbb C})
 &\xrightarrow{\ a_{\mathrm{an}}\ }&
 R_{\mathrm{an}}\\[2mm]
 \big\downarrow\scriptstyle E_c
 &&
 \big\downarrow\scriptstyle\mu_{\mathrm{bar}}\\[2mm]
 \mathbb Z[u,v]
 &\xrightarrow{\ \jmath_{\mathrm{dot}}\ }&
 R_1^+
 \end{array}
\]
commutes.  Hence every algebraic barcode is a sum of dots, and
\[
 H_{\mathrm{Dol}}^{\mathrm{vir}}(a_{\mathrm{an}}([V]);u,v)
 =E_c(V;-u,-v).
\]
\end{theorem}

\begin{proof}
Both composites are ring maps.  Bittner's theorem reduces their comparison to smooth projective varieties.  The $\partial\bar\partial$-lemma decomposes the corresponding $E_1$-classes into Hodge dots.  The signs in $E_c$ are absorbed by
\[
 u\longmapsto-\upsilon,
 \qquad
 v\longmapsto-\rho.
\]
\end{proof}

A nonzero non-dot coefficient therefore excludes membership in the algebraic comparison image.  The converse would require information beyond the barcode.  The calibration also fixes the relation between the two polynomial realizations: the unsigned virtual Dolbeault polynomial and the compact-support Hodge--Deligne polynomial differ on algebraic classes by the substitutions $u\mapsto-u$ and $v\mapsto-v$.

\subsection{Dimension and nonvanishing}

If $X$ has complex dimension at most $n$, every zigzag of $\mu_{\mathrm{bar}}([X])$ is supported in the square $[0,n]\times[0,n]$.  The upper-right coefficient has a direct geometric interpretation.

\begin{theorem}[Top-corner detector]
\label{thm:barcode-top-corner}
Let $X\in\mathsf{AC}_{\mathcal R}$ be nonempty of dimension $n$.  Choose a smooth-basic frontier stratification as in Theorem~\ref{thm:motivic-barcode}.  Then
\[
 \boxed{
 [u^nv^n]H_{\mathrm{Dol}}^{\mathrm{vir}}([X];u,v)
 =
 \sum_a\#\{C\in\pi_0(M_a):\dim_{\mathbb C} C=n\}
 >0.
 }
\]
Consequently
\[
 \boxed{
 X\neq\varnothing
 \quad\Longrightarrow\quad
 \mu_{\mathrm{bar}}([X])\neq0
 \quad\Longrightarrow\quad
 [X]\neq0
 }
\]
in $R_{\mathrm{an}}$.
\end{theorem}

\begin{proof}
On a connected compact complex $n$-fold $C$, Serre duality gives
$h^{n,n}_{\bar\partial}(C)=h^{0,0}_{\bar\partial}(C)=1$.  Components of
smaller dimension and all nonempty intersections involving a boundary
divisor contribute zero in bidegree $(n,n)$.  The open stratum $U_a$
is dense in every component of $M_a$, and some stratum has dimension
$n$.  Summing over the connected components gives the formula and
its strict positivity.  Each such top-dimensional component also
contributes a dot at $(n,n)$, since $H^{2n}(C,\mathbb C)$ is
one-dimensional and both filtrations jump at $n$.
\end{proof}

For a single nonempty space the top coefficient is positive. In a difference $[X]-[Y]$ the top coefficients can cancel, and even a nonzero difference may have zero barcode.

\subsection{Bundles and the relative case}

Suppose a bundle extends over a good compactification on each stratum of a smooth basic frontier stratification (Definition~\ref{def:frontier-compact-extendability}).  The compact bundle formulas on the boundary intersections show that the barcode kills its vector- and projective-bundle defects.  Section~\ref{sec:bundle-defects} compares the corresponding ideals.

For a separated base $S$, composition with additive forgetting gives
\[
 \mu_{\mathrm{bar},S}^{\mathrm{forg}}
 =
 \mu_{\mathrm{bar}}\circ\operatorname{For}_S:
 (R(S),+)\longrightarrow(R_1^+,+).
\]
For $S=\mathbf P^1$, the relative unit is idempotent, but its forgotten barcode $1+\tau$ has square $(1+\tau)^2\ne 1+\tau$. A product identity over $S$ must therefore be proved in $R(S)$ before applying the additive map.

In Section~\ref{sec:relative-hopf-zero-divisor} a fibre-product isomorphism gives the relation for the Hopf torsor, and the coefficients of two length-three zigzags detect its defect.  We next describe how to recover such coefficients from the compact double complex.

\section{Zigzags and minimal bicomplexes}
\label{sec:zigzags-minimal}

Theorem~\ref{thm:motivic-barcode} assigns a virtual double-complex class
to every analytic scissors class.  To read off its coefficients we first
work on a single double complex.  Removing its square summands leaves
a sum of zigzags, its minimal model.  Write $\mathfrak A_1^+$ for the
split Grothendieck group of finite-dimensional first-quadrant minimal
bicomplexes.

The natural map $\iota_A:H_{BC}(A)\to H_A(A)$ separates the dots
from the corners of longer zigzags.  Its image is $H_{\mathrm{dot}}(A)$,
and its kernel and cokernel fit into the exact sequence
\begin{equation}
\label{eq:bc-a-exact}
 0\longrightarrow\ker\iota_A\longrightarrow H_{BC}(A)
 \xrightarrow{\iota_A}H_A(A)\longrightarrow\operatorname{coker}\iota_A
 \longrightarrow0.
\end{equation}
The maps $[x]\mapsto[\partial x]$ and $[x]\mapsto[\bar\partial x]$ from $H_A(A)$
to $\ker\iota_A$ vanish on $\im\iota_A$.  They thus induce maps from
$\operatorname{coker}\iota_A$ to $H_{BC}(A)$.  These two pairs of maps,
extended by zero on their target summands, are the differentials of
Stelzig's functorial models \cite[Definition~1.31]{StelzigDoubleComplexes}
\begin{equation}
\label{eq:abc-bca-definitions}
 \begin{aligned}
 H_{\mathrm{ABC}}(A)&=H_A(A)\oplus\ker\iota_A,\\
 H_{\mathrm{BCA}}(A)&=H_{BC}(A)\oplus\operatorname{coker}\iota_A .
 \end{aligned}
\end{equation}
In the homotopy category of bicomplexes one takes morphisms modulo
those factoring through sums of squares \cite[\S1.2]{StelzigDoubleComplexes}.

\begin{theorem}[Minimal presentations]
\label{thm:minimal-presentations}
For a bounded first-quadrant $A$ with finite-dimensional $E_1$-pages,
both models are noncanonically isomorphic to $A_{\mathrm{min}}$ as bicomplexes
and to $A$ in the homotopy category of bicomplexes.  Inclusion induces an
additive isomorphism $\Phi:\mathfrak A_1^+\xrightarrow{\sim}R_1^+$.
\end{theorem}

\begin{proof}
Decompose $A$ into squares and zigzags \cite[Theorem~1.1]{StelzigDoubleComplexes}.
Both models recover each zigzag with its arrows and kill the contractible
squares.  This gives Stelzig's noncanonical isomorphisms
\cite[Proposition~1.32]{StelzigDoubleComplexes} and the finite reduction
of Theorem~\ref{thm:finite-reduction}.
On the zigzag bases of Theorem~\ref{thm:zigzag-basis}, $\Phi$ is the identity.
\end{proof}

\subsection{The coefficient dictionary}

Let $F_1$ and $F_2$ be the two filtrations on total cohomology induced by columns and rows.  For a finite-dimensional bifiltered vector space $H$, define
\[
 \operatorname{gr}_{F_1}^{p}\operatorname{gr}_{F_2}^{q}H
 =
 \frac{F_1^pH\cap F_2^qH}
 {(F_1^{p+1}H\cap F_2^qH)+(F_1^pH\cap F_2^{q+1}H)}.
\]
Write
\[
 [A]_1=\sum_{S\in\mathfrak Z_1^+}b_S(A)[S].
\]
The sum is finite.  For an actual bicomplex the coefficients are nonnegative integers.

\begin{theorem}[Zigzag coefficients]
\label{thm:zigzag-coefficients}
The coefficients of $[A]_1$ are given by the following formulas.

For a dot $D_{p,q}$,
\[
 \boxed{
 b_{D_{p,q}}(A)
 =\dim_{\mathbb C}H_{\mathrm{dot}}^{p,q}(A).
 }
\]
For an oriented even zigzag $S_{i,\ell}^{p,q}$ of length $2\ell$,
\[
 \boxed{
 b_{S_{i,\ell}^{p,q}}(A)
 =\dim_{\mathbb C}\operatorname{im}d_{i,\ell}^{p,q},
 \qquad i\in\{1,2\}.
 }
\]
For an odd zigzag $S_d^{p,q}$,
\[
 \boxed{
 b_{S_d^{p,q}}(A)
 =\dim_{\mathbb C}
 \operatorname{gr}_{F_1}^{p}\operatorname{gr}_{F_2}^{q}
 H_{\mathrm{dR}}^d(A).
 }
\]
\end{theorem}

\begin{proof}
The map $H_{BC}\to H_A$ is the identity on a dot and zero on every longer zigzag; squares contribute to neither group.  This proves the first formula.  An even zigzag of length $2\ell$ supports one differential on page $\ell$ of one Fr\"olicher spectral sequence, and no other zigzag contributes to its image.  An odd zigzag carries a one-dimensional total cohomology class.  Its endpoints determine the two filtration jumps, so the simultaneous graded piece isolates its shape.
\end{proof}

For $z\in R_{\mathrm{an}}$, coefficient extraction from the motivic barcode defines additive homomorphisms
\[
 b_S:R_{\mathrm{an}}\longrightarrow\mathbb Z,
 \qquad
 \mu_{\mathrm{bar}}(z)=\sum_S b_S(z)[S].
\]
These integers may be negative.  The class $\tau-1$ of $\mathbb C^*$ already exhibits this virtual behaviour.

\subsection{Tensor product and minimalization}

\begin{theorem}[Multiplication in the zigzag basis]
\label{thm:zigzag-multiplication}
Tensor two minimal bicomplexes and take either minimal model of the result.
Both choices induce the same product $\star$, making $\Phi$ an isomorphism
of commutative unital rings.  If $N_{S,T}^{U}$ is the multiplicity of $U$
in the minimalization of $S\otimes T$, then for $z,w\in R_{\mathrm{an}}$,
\[
 b_U(zw)=\sum_{S,T}N_{S,T}^{U}\,b_S(z)b_T(w).
\]
\end{theorem}

\begin{proof}
Under $\Phi$ either product is the tensor product in $R_1^+$.  Expanding
both factors in the zigzag basis gives the formula; the structure constants
are nonnegative because they count summands
\cite[Proposition~16]{Stelzig2019}.
\end{proof}

In these coordinates the barcode and its value on a smooth compact
manifold $M$ are
\begin{align}
 \mu_{\mathrm{zig}}&=\Phi^{-1}\circ\mu_{\mathrm{bar}},
   \label{eq:motivic-zigzag-map}\\
 \mu_{\mathrm{zig}}([M])&=[H_{\mathrm{ABC}}(\mathcal A_M)]
                       =[H_{\mathrm{BCA}}(\mathcal A_M)].
   \label{eq:compact-abc-bca}
\end{align}
For a general scissors class the coefficients are signed multiplicities.
They come from a minimal bicomplex precisely when all are nonnegative.
Conjugation of forms and
translation by the Tate dot give, respectively,
\begin{equation}
 \label{eq:zigzag-conjugation-translation}
 b_S(z)=b_{\mathfrak cS}(z),\qquad \tau\star[S]=[S+(1,1)].
\end{equation}

\subsection{Bott--Chern and Aeppli shadows}

Bott--Chern cohomology counts sink corners of the zigzags, and Aeppli cohomology counts source corners.  Thus
\[
 BC_z(u,v)
 =\sum_S b_S(z)
 \sum_{(p,q)\in\operatorname{Sink}(S)}u^pv^q,
\]
\[
 A_z(u,v)
 =\sum_S b_S(z)
 \sum_{(p,q)\in\operatorname{Source}(S)}u^pv^q
\]
define additive homomorphisms $R_1^+\to\mathbb Z[u,v]$.

\begin{proposition}[The separate shadows are nonmultiplicative]
\label{prop:bc-a-nonmultiplicative}
Neither $BC_z(u,v)$ nor $A_z(u,v)$ is a ring homomorphism.  For the horizontal and vertical length-two zigzags,
\[
 x_1\star y_1=0,
\]
and the separate shadows satisfy
\[
 BC_{x_1}=u,
 \qquad
 BC_{y_1}=v,
 \qquad
 A_{x_1}=A_{y_1}=1.
\]
\end{proposition}

\begin{proof}
The tensor product $x_1\otimes y_1$ is a square, so its Bott--Chern and Aeppli polynomials both vanish. The products of the polynomials of the two factors are $BC_{x_1}BC_{y_1}=uv$ and $A_{x_1}A_{y_1}=1$.
\end{proof}

The failure also occurs on the image of the scissors ring.
In Section~\ref{sec:bc-a-frobenius} we find that each total dimension
is $5$ for a scalar Hopf surface and $23$ for its square.

\section{The motivic Fr\"olicher tower}
\label{sec:motivic-frolicher}

Passing from page $r$ to page $r+1$ removes precisely the even zigzags of length $2r$. The quotient maps of Proposition~\ref{prop:page-quotients} therefore give successive realizations of the barcode.  For $1\le r\le s\le\infty$, write
\[
 q_{r,s}:R_r^+\longrightarrow R_s^+
\]
for page forgetting, and put
\[
 \tau_r=q_{1,r}(\tau).
\]

\begin{theorem}[Motivic Fr\"olicher tower]
\label{thm:motivic-frolicher-tower}
For $r\in\mathbb Z_{\ge1}\cup\{\infty\}$, define
\[
 \boxed{
 \mu_r=q_{1,r}\circ\mu_{\mathrm{bar}}:
 R_{\mathrm{an}}\longrightarrow R_r^+.
 }
\]
Each $\mu_r$ is a unital ring homomorphism, and
\[
 \mu_s=q_{r,s}\circ\mu_r,
 \qquad
 \mu_r(\mathbb L)=\tau_r,
 \qquad
 \mathfrak c_r\circ\mu_r=\mu_r.
\]
For finite $r<s$,
\[
 \boxed{
 \ker q_{r,s}
 =\bigl(x_\ell^{(r)},y_\ell^{(r)}\mid r\le\ell<s\bigr),
 }
\]
and
\[
 \boxed{
 \ker q_{r,\infty}
 =\bigl(x_\ell^{(r)},y_\ell^{(r)}\mid\ell\ge r\bigr).
 }
\]
Additively these kernels are free on the corresponding translated even zigzags.
\end{theorem}

\begin{proof}
Lemma~15 of \cite{Stelzig2019} gives the K\"unneth isomorphisms on both spectral sequences, so the page maps are ring homomorphisms.  They preserve conjugation and diagonal translation, which gives the first assertions.  Proposition~11 of the same paper shows that a length-$2\ell$ even zigzag survives on page $r$ exactly for $r\le\ell$ and vanishes on page $\ell+1$.  The free effective bases of Theorem~\ref{thm:zigzag-basis} therefore identify the displayed kernels coefficientwise.  Each kernel contains the ideal generated by its indicated $x_\ell^{(r)},y_\ell^{(r)}$. Every basis element of the kernel belongs to this ideal, since it is a translate of one of these classes by a product of the dots $\rho$ and $\upsilon$.
\end{proof}

The zigzags visible on page $s$ define an additive section
\[
 \iota_{s,r}:R_s^+\hookrightarrow R_r^+,
 \qquad
 q_{r,s}\circ\iota_{s,r}=\operatorname{id}.
\]
For consecutive pages,
\begin{equation}
\label{eq:page-splitting}
 R_r^+
 =\iota_{r+1,r}(R_{r+1}^+)\oplus J_r,
 \qquad
 J_r=\ker q_{r,r+1},
\end{equation}
as abelian groups.  The summand $J_r$ is generated by the two orientations of the length-$2r$ even zigzags and their first-quadrant translates.

The kernels on the source form an increasing sequence of ideals
\[
 \mathcal K_r=\ker\mu_r,
 \qquad
 \mathcal K_1\subseteq\mathcal K_2\subseteq\cdots\subseteq\mathcal K_\infty.
\]
For $r\le s$,
\begin{equation}
\label{eq:source-page-kernels}
 \mathcal K_s
 =\mu_r^{-1}(\ker q_{r,s}),
 \qquad
 \mathcal K_s/\mathcal K_r
 \cong\operatorname{im}(\mu_r)\cap\ker q_{r,s}.
\end{equation}
The intersection in the second formula is important.  The kernel of
$q_{r,s}$ contains all formal sums of the zigzags lost between these
pages.  Only those sums that occur as $\mu_r(z)$ for some scissors
class $z$ contribute to $\mathcal K_s/\mathcal K_r$.

\subsection{Page-loss terms}

Fix the following indexing.  The first spectral sequence has
\[
 d_{1,r}^{p,q}:
 {}^{\bar\partial}E_r^{p,q}
 \longrightarrow
 {}^{\bar\partial}E_r^{p+r,q-r+1},
\]
and the second has
\[
 d_{2,r}^{p,q}:
 {}^{\partial}E_r^{p,q}
 \longrightarrow
 {}^{\partial}E_r^{p-r+1,q+r}.
\]
For $z\in R_{\mathrm{an}}$, define the virtual differential coefficient
\[
 \delta_{i,r}^{p,q}(z)
 =b_{S_{i,r}^{p,q}}(z).
\]
When $z=[M]$ for a smooth compact manifold, this integer is
\[
 \dim_{\mathbb C}\operatorname{im}d_{i,r}^{p,q}(M).
\]
For a virtual source class it may be negative.

Collect the coefficients of page $r$ into
\begin{equation}
\label{eq:page-loss-term}
 \Delta_r(z)
 =\sum_{i,p,q}\delta_{i,r}^{p,q}(z)[S_{i,r}^{p,q}]
 \in J_r.
\end{equation}
The splitting~\eqref{eq:page-splitting} gives
\begin{equation}
\label{eq:page-reconstruction}
 \boxed{
 \mu_r(z)
 =\iota_{r+1,r}(\mu_{r+1}(z))+\Delta_r(z).
 }
\end{equation}
Iteration yields
\begin{equation}
\label{eq:full-page-reconstruction}
 \mu_r(z)
 =\iota_{\infty,r}(\mu_\infty(z))
 +\sum_{\ell\ge r}\iota_{\ell,r}(\Delta_\ell(z)),
\end{equation}
where the sum is finite for each $z$.  The map $\Delta_r$ is additive and
$\Delta_r(1)=0$, so it is not a unital ring map to $R_r^+$.

For $i\in\{1,2\}$, the page character
\[
 \mathcal E_{i,r}:R_r^+\longrightarrow\mathbb Z[u,v],
 \qquad
 \mathcal E_{i,r}([A])
 =\sum_{p,q}\dim_{\mathbb C}{}^iE_r^{p,q}(A)u^pv^q,
\]
is a unital ring homomorphism.  Its motivic form is
\[
 E_{i,r}^{\mathrm{mot}}
 =\mathcal E_{i,r}\circ\mu_r.
\]
Conjugation gives
\begin{equation}
\label{eq:page-conjugation}
 E_{2,r}^{\mathrm{mot}}(z;u,v)
 =E_{1,r}^{\mathrm{mot}}(z;v,u).
\end{equation}
Writing
\[
 E_{i,r}^{\mathrm{mot}}(z;u,v)
 =\sum_{p,q}e_{i,r}^{p,q}(z)u^pv^q,
\]
one obtains the coefficient recurrences
\begin{align}
 e_{1,r+1}^{p,q}
 &=e_{1,r}^{p,q}
 -\delta_{1,r}^{p,q}
 -\delta_{1,r}^{p-r,q+r-1},
 \label{eq:first-page-recurrence}\\
 e_{2,r+1}^{p,q}
 &=e_{2,r}^{p,q}
 -\delta_{2,r}^{p,q}
 -\delta_{2,r}^{p+r-1,q-r}.
 \label{eq:second-page-recurrence}
\end{align}
Undefined coefficients are read as zero.  Each formula subtracts
the outgoing and incoming ranks of the page differential.

These formulas also explain why a nonzero $\Delta_r$ cannot satisfy
the Leibniz rule for the action of $R_{\mathrm{an}}$ on $J_r$ through
$\mu_r$.  Choose a smooth compact generator $M$ with
$\Delta_r([M])\ne0$ and a sequence $i$ with nonzero $d_{i,r}$.
Write $a$ and $b$ for its total dimensions on pages $r$ and $r+1$,
so $a>b$.  Evaluating $\mathcal E_{i,r}$ at $u=v=1$ sends
$\Delta_r([M])$ to $a-b$.  For $M\times M$ the loss is $a^2-b^2$
by K\"unneth.  The Leibniz rule would give $2a(a-b)$ instead, a
discrepancy of $(a-b)^2$.

\subsection{The bifiltered limit}

Every even zigzag vanishes at the limit.  If
\[
 \mu_\infty(z)=\sum_{d,p,q}c_d^{p,q}(z)[S_d^{p,q}],
\]
then
\[
 c_d^{p,q}([M])
 =\dim_{\mathbb C}
 \operatorname{gr}_{F_1}^p\operatorname{gr}_{F_2}^q
 H_{\mathrm{dR}}^d(M)
\]
for smooth compact $M$.  The generating series
\begin{equation}
\label{eq:bifiltered-limit-polynomial}
 \mathcal B_\infty(z;u,v,t)
 =\sum_{d,p,q}c_d^{p,q}(z)u^pv^qt^d
\end{equation}
is a unital ring homomorphism, since tensoring two odd zigzags adds
their indices $(d,p,q)$ after squares are discarded
\cite[Proposition~16]{Stelzig2019}.  In degree $d$ the first limiting
page remembers the jump $p$ and the second remembers $q$.  Summing
over the other jump in each case gives the two marginals
\[
 \begin{aligned}
 E_{1,\infty}^{\mathrm{mot}}(z;u,v)
 &=\sum_{d,p,q}c_d^{p,q}(z)u^pv^{d-p},\\
 E_{2,\infty}^{\mathrm{mot}}(z;u,v)
 &=\sum_{d,p,q}c_d^{p,q}(z)u^{d-q}v^q.
 \end{aligned}
\]
For the two threefolds $X_+$ and $X_-$ of the introduction, $F_1^2H^2$ and $F_2^2H^2$ are lines. The two limiting page polynomials give their dimensions separately. Do the lines coincide? Since $F_1^3H^2=F_2^3H^2=0$, the coefficient of $u^2v^2t^2$ in $\mathcal B_\infty$ is
\[
 \dim_{\mathbb C}\bigl(F_1^2H^2\cap F_2^2H^2\bigr).
\]
It is one on $X_+$ and zero on $X_-$
(Theorem~\ref{thm:equal-shadows-distinct-classes}).

The odd zigzags describe the limit.  The longest even zigzag tells us
when we reach it.  For a bounded first-quadrant bicomplex $A$, write
$\ell_{\max}(A)$ for half the length of its longest even zigzag, or
zero if there is none.

\begin{theorem}[Degeneration page]
\label{thm:degeneration-page}
The first page on which both Fr\"olicher spectral sequences of $A$ have stabilized is
\[
 \boxed{
 r_{\deg}(A)=\ell_{\max}(A)+1.
 }
\]
For finite $r$, stabilization by page $r$ is equivalent to the absence
of even zigzags of length $2s$ with $s\ge r$.  For the forms on a
smooth compact manifold $M$ the criterion reads
\[
 \Delta_s([M])=0\qquad\text{for every }s\ge r.
\]
\end{theorem}

\begin{proof}
Each even zigzag of length $2s$ supports one nonzero differential on page $s$ of one of the two sequences. Squares and odd zigzags contribute no differential from the first page onward. Thus the last nonzero differential occurs on page $\ell_{\max}(A)$ if an even zigzag occurs at all. For $\mathcal A_M$, formula~\eqref{eq:page-loss-term} counts the even zigzags of length $2s$ in the free basis of $J_s$. Their multiplicities are nonnegative, so $\Delta_s([M])=0$ exactly when none occurs.
\end{proof}

Even when both sequences degenerate on the first page, odd zigzags of length greater than one can remain. On a compact complex manifold the $\partial\bar\partial$-lemma excludes these as well.

\begin{theorem}[The $\partial\bar\partial$ locus]
\label{thm:ddbar-dot-locus}
A smooth compact complex manifold $M$ satisfies the $\partial\bar\partial$-lemma exactly when
\[
 \boxed{
 \mu_1([M])\in\mathbb Z[\rho,\upsilon].
 }
\]
The subring of the target generated by all abstract dots is
\[
 R_{\partial\bar\partial}^+
 =\mathbb Z[\rho,\upsilon]
 \subsetneq R_\infty^+.
\]
\end{theorem}

\begin{proof}
The $\partial\bar\partial$-lemma is equivalent to a decomposition into dots and squares.  Squares vanish in $R_1^+$, leaving the dot subring.  Conversely, a compact forms bicomplex with dot-only $E_1$-class has no non-dot zigzag summand, which gives the lemma.  The strict inclusion follows from odd zigzags of length greater than one: they survive at $E_\infty$ and lie outside the dot subring.
\end{proof}

The bundle identities of Section~\ref{sec:motivic-barcode} pass to
every page under $q_{1,r}$.  Thus $\mu_r$ kills the defects of
frontier-compactly extendable bundles.  It descends to either full
bundle quotient exactly when it kills the corresponding full defect
ideal.
Over a separated base, forgetting the map to the base and then applying
$\mu_r$ gives an additive invariant.

\section{The Tate boundary}
\label{sec:tate-boundary}

Multiplication by $\tau_r$ moves a zigzag one step to the right and one step up.  Thus an additive basis of $R_r^+/(\tau_r)$ consists of the visible zigzags that meet a coordinate axis.  Since $\mu_r(\mathbb L)=\tau_r$, the barcode induces a map to this quotient from $R_{\mathrm{an}}/(\mathbb L)$.  Write
\[
 \overline R_{\mathrm{an}}=R_{\mathrm{an}}/(\mathbb L),
 \qquad
 \partial R_r^+=R_r^+/(\tau_r).
\]

\begin{theorem}[Tate-boundary realization]
\label{thm:tate-boundary-realization}
For every $r\in\mathbb Z_{\ge1}\cup\{\infty\}$ there is a unique unital ring homomorphism
\[
 \boxed{
 \overline\mu_r:
 \overline R_{\mathrm{an}}\longrightarrow\partial R_r^+
 }
\]
satisfying
\[
 \overline\mu_r(z\bmod\mathbb L)
 =\mu_r(z)\bmod\tau_r.
\]
The page maps induce homomorphisms
\[
 \partial q_{r,s}:\partial R_r^+\longrightarrow\partial R_s^+,
\]
and
\[
 \overline\mu_s
 =\partial q_{r,s}\circ\overline\mu_r.
\]
\end{theorem}

\begin{proof}
The identity $\mu_r(\mathbb L)=\tau_r$ gives
\[
 \mu_r((\mathbb L))\subseteq(\tau_r).
\]
Thus $\mu_r$ induces a unique map on the quotients.  Its compatibility with the page maps follows from $\mu_s=q_{r,s}\mu_r$.
\end{proof}

Let
\[
 \mathfrak Z_{r,\partial}^+
 =\left\{
 S\in\mathfrak Z_r^+:
 \operatorname{supp}(S)\cap
 (\{p=0\}\cup\{q=0\})\ne\varnothing
 \right\}.
\]

\begin{proposition}[Boundary-zigzag formula]
\label{prop:tate-boundary-zigzags}
There is an additive isomorphism
\[
 \boxed{
 \partial R_r^+
 \cong
 \bigoplus_{S\in\mathfrak Z_{r,\partial}^+}\mathbb Z[S].
 }
\]
If
\[
 \mu_r(z)=\sum_{S\in\mathfrak Z_r^+}b_{S,r}(z)[S],
\]
then
\[
 \boxed{
 \overline\mu_r(z\bmod\mathbb L)
 =\sum_{S\in\mathfrak Z_{r,\partial}^+}b_{S,r}(z)[S].
 }
\]
\end{proposition}

\begin{proof}
A zigzag supported in $p,q\ge1$ has a first-quadrant translate by $(-1,-1)$ of the same length and orientation.  Multiplication by $\tau_r$ carries this translate back to the original zigzag.  Hence $(\tau_r)$ is spanned by precisely the interior members of the free zigzag basis.
\end{proof}

To multiply two boundary classes, take their tensor product in $R_r^+$ and discard the summands supported wholly in the interior.

\subsection{Compact bimeromorphic invariance}

For a smooth compact complex manifold $X$ the residue can be read directly from its forms.  Set
\[
 \operatorname{Res}_r(X)
 =[\mathcal A_X]_r\bmod\tau_r
 \in\partial R_r^+.
\]
This definition is independent of the o-minimal structure $\mathcal R$.
Its coefficients are among Stelzig's bimeromorphic invariants
\cite[Corollary~27]{Stelzig2019}.

\begin{theorem}[Bimeromorphic and stable-bimeromorphic invariance]
\label{thm:tate-bimeromorphic-invariance}
Let $X$ and $Y$ be smooth compact complex manifolds.  A bimeromorphism $X\dashrightarrow Y$ gives
\[
 \operatorname{Res}_r(X)=\operatorname{Res}_r(Y).
\]
For every holomorphic vector bundle $E\to X$ of positive rank,
\[
 \operatorname{Res}_r(\mathbf P(E))=\operatorname{Res}_r(X).
\]
Consequently
\[
 \operatorname{Res}_r(X\times\mathbf P^m)=\operatorname{Res}_r(X),
\]
and stably bimeromorphic smooth compact manifolds have equal residues.
\end{theorem}

\begin{proof}
For a blow-up of $X$ along a smooth centre $Z$ of codimension $c\geq1$, Theorem~\ref{thm:compact-double-complex-blowup} gives
\[
 [\mathcal A_{\Bl_ZX}]_r-[\mathcal A_X]_r
 =(\tau_r+\cdots+\tau_r^{c-1})[\mathcal A_Z]_r,
\]
which vanishes modulo $\tau_r$.  Analytic weak factorization carries the equality of residues from a single blow-up to any bimeromorphic pair.  For a projective bundle the compact formula reads
\[
 [\mathcal A_{\mathbf P(E)}]_r
 =(1+\tau_r+\cdots+\tau_r^{e-1})[\mathcal A_X]_r,
\]
so its residue equals that of $X$.  Taking $E$ trivial gives invariance under projective stabilization and hence under stable bimeromorphism.
\end{proof}

We can also ask which ideal these differences generate in the target.  Let $J_{\mathrm{bim},r}$ be the ideal of $R_r^+$ generated by differences
\[
 [\mathcal A_X]_r-[\mathcal A_Y]_r
\]
with $X$ and $Y$ bimeromorphic smooth compact manifolds, and define $J_{\mathrm{sbim},r}$ using stable bimeromorphism.

\begin{theorem}[The principal target ideal]
\label{thm:principal-tate-ideal}
For every $r$,
\[
 \boxed{
 J_{\mathrm{bim},r}
 =J_{\mathrm{sbim},r}
 =(\tau_r).
 }
\]
A ring homomorphism $\varphi:R_r^+\to A$ is constant on compact bimeromorphism classes exactly when $\varphi(\tau_r)=0$, and then it factors uniquely through $\partial R_r^+$.
\end{theorem}

\begin{proof}
The preceding theorem gives
\[
 J_{\mathrm{bim},r}\subseteq J_{\mathrm{sbim},r}\subseteq(\tau_r).
\]
Blowing up a point in $\mathbf P^2$ gives
\[
 [\mathcal A_{\Bl_p\mathbf P^2}]_r
 -[\mathcal A_{\mathbf P^2}]_r
 =\tau_r,
\]
so $\tau_r\in J_{\mathrm{bim},r}$.  The characterization of $\varphi$ follows from the equality of ideals and the universal property of the quotient.
\end{proof}

\subsection{Examples and the source kernel}

At the first page one has
\[
 \operatorname{Res}_1(\mathrm{pt})=1,
 \qquad
 \operatorname{Res}_1(\mathbf P^n)=1,
\]
\[
 \overline\mu_1([\mathbb C^n])=0
 \quad(n\ge1),
 \qquad
 \overline\mu_1([\mathbb C^*])=-1,
\]
and hence
\[
 \overline\mu_1([({\mathbb C}^*)^n])=(-1)^n.
\]
For a compact connected curve $C_g$ of genus $g$,
\[
 \operatorname{Res}_1(C_g)
 =1+g\rho+g\upsilon.
\]
The relation $\rho\upsilon=\tau=0$ in the quotient gives
\[
 \operatorname{Res}_1(C_g\times C_h)
 =1+(g+h)(\rho+\upsilon)+gh(\rho^2+\upsilon^2).
\]
If a connected compact $n$-fold $X$ satisfies the $\partial\bar\partial$-lemma, then
\begin{equation}
\label{eq:ddbar-boundary-residue}
 \operatorname{Res}_1(X)
 =1
 +\sum_{p=1}^n h^{p,0}(X)\upsilon^p
 +\sum_{q=1}^n h^{0,q}(X)\rho^q.
\end{equation}
Thus the Tate boundary retains the two axes of the Hodge diamond in the dot-only case.  An irreducible complete rational curve with one node and no other singularities has barcode $\tau$ and residue zero, so nonempty effective objects can vanish after passage to the Tate quotient.

On the algebraic comparison image, the residue is the reduction of the compact-support Hodge--Deligne polynomial modulo $uv$, followed by
\[
 u\longmapsto-\upsilon,
 \qquad
 v\longmapsto-\rho.
\]
For these algebraic classes only the two coordinate axes remain.  On a non-K\"ahler compact manifold a longer zigzag can meet an axis as well.

The kernel of the first-page source map is
\begin{equation}
\label{eq:tate-source-kernel}
 \boxed{
 \ker\overline\mu_1
 =\frac{\mu_{\mathrm{bar}}^{-1}((\tau))}{(\mathbb L)}.
 }
\end{equation}
Consequently $\overline\mu_1$ is injective exactly when
\[
 \mu_{\mathrm{bar}}^{-1}((\tau))=(\mathbb L),
\]
and it is surjective exactly when
\[
 R_1^+=\mu_{\mathrm{bar}}(R_{\mathrm{an}})+(\tau).
\]
Corollary~\ref{cor:theta-analytic-survival} and Theorem~\ref{thm:analytic-larsen-lunts} show that the difference $\Theta_{\mathrm{an}}$ of the analytic classes of the two Ito--Miura--Okawa--Ueda threefolds survives modulo $(\mathbb L)$.  Yet $\mathbb L\Theta_{\mathrm{an}}=0$, so $\tau\mu_{\mathrm{bar}}(\Theta_{\mathrm{an}})=0$.  As $\tau$ is a non-zero-divisor, the barcode of $\Theta_{\mathrm{an}}$ vanishes.  Thus $\overline\mu_1$ has a nonzero kernel.

Nor is $\overline\mu_1$ surjective onto $R_1^+/(\tau)$.  Conjugation
fixes $\tau$ and every class in the image of $\mu_1$
(Theorem~\ref{thm:motivic-frolicher-tower}), so it fixes the image
of $\overline\mu_1$ pointwise.  But it interchanges the two axis
dots $\rho$ and $\upsilon$, which remain distinct basis elements in
the quotient by Proposition~\ref{prop:tate-boundary-zigzags}.

Over a separated base, forgetting the map to the base gives the corresponding additive residue.  For bundle relations the question is one of descent.  The residue kills the defects of frontier-compactly extendable bundles.  For a full bundle-defect ideal $J$ it descends precisely when $\mu_r(J)\subseteq(\tau_r)$.

\section{Vector- and projective-bundle defects}
\label{sec:bundle-defects}

An algebraic vector bundle is trivial on a finite Zariski stratification of its base.  Its total space and projectivization therefore have the expected classes in the algebraic Grothendieck ring.  A holomorphic bundle carries local trivializations in the Euclidean topology, and these open sets need not belong to the analytic scissor calculus used here.  The discrepancy is measured by two classes, one attached to the total space and one to the projectivization.

Throughout this section
\[
 R_{\mathrm{an}}
 =K_0^{\mathrm{sc}}(\mathsf{AC}_{\mathcal R}),
 \qquad
 \mathbb L=[\mathbb C],
\]
and projectivization parametrizes lines.  Put
\[
 P_m(t)=1+t+\cdots+t^m.
\]
A scissor relation in \(\mathsf{AC}_{\mathcal R}\) can involve only spaces belonging to that category.  For a vector bundle the relevant space is its total space, and for a projective bundle it is the projectivization.

\begin{definition}[Admissible bundle classes]
\label{def:bundle-admissibility}
Let \(E\to X\) be a definable holomorphic vector bundle of constant rank \(r\geq1\).

The bundle is \emph{total-space admissible} if
\[
 X,\ \Tot(E)\in\mathsf{AC}_{\mathcal R}.
\]
It is \emph{projectively admissible} if
\[
 X,\ \mathbf P(E)\in\mathsf{AC}_{\mathcal R}.
\]
For bundles satisfying the respective conditions, define
\[
 \nu(E)=[\Tot(E)]-\mathbb L^r[X]
\]
and
\[
 \delta(E)
 =[\mathbf P(E)]-P_{r-1}(\mathbb L)[X].
\]
\end{definition}

The definition of total-space admissibility makes no assumption on
\(\mathbf P(E)\).  Projective admissibility makes none on the total
space of the tautological line over \(\mathbf P(E)\).  We shall state
each identity on the domain where all its terms are defined.

Let
\[
 \begin{aligned}
 I_{\mathrm{vb}}
 &=\langle\nu(E):E\text{ total-space admissible}\rangle,\\
 I_{\mathrm{pb}}
 &=\langle\delta(E):E\text{ projectively admissible}\rangle.
 \end{aligned}
\]
Cutting the base along a closed analytic subspace restricts the bundle and its total space or projectivization to the two pieces.  Pulling the bundle back to a product multiplies its defect by the class of the second factor.  Write
\[
 \begin{aligned}
 K_0^{\mathrm{vb}}(\mathsf{AC}_{\mathcal R})
 &=R_{\mathrm{an}}/I_{\mathrm{vb}},\\
 K_0^{\mathrm{pb}}(\mathsf{AC}_{\mathcal R})
 &=R_{\mathrm{an}}/I_{\mathrm{pb}}.
 \end{aligned}
\]

Two descriptions of the total space relate the defects.  The complement of the hyperplane \(\mathbf P(E)\) in \(\mathbf P(E\oplus\mathbf1)\) is \(\Tot(E)\).  Away from the zero section, a vector determines its own line, identifying the punctured total space of \(E\) with that of the tautological line on \(\mathbf P(E)\).

\begin{proposition}[The two bundle identities]
\label{prop:bundle-defect-identities}
Suppose that \(E\to X\) has rank \(r\), and that
\[
 \Tot(E),\quad \mathbf P(E),\quad \mathbf P(E\oplus\mathbf1)
\]
belong to \(\mathsf{AC}_{\mathcal R}\).  Then
\begin{equation}
\label{eq:completion-defect}
 \nu(E)=\delta(E\oplus\mathbf1)-\delta(E).
\end{equation}
If the total space of \(\mathcal O_{\mathbf P(E)}(-1)\) also belongs to the category, then
\begin{equation}
\label{eq:tautological-defect}
 (\mathbb L-1)\delta(E)
 =\nu(E)-\nu\!\left(\mathcal O_{\mathbf P(E)}(-1)\right).
\end{equation}
\end{proposition}

\begin{proof}
The scissor decomposition
\[
 \mathbf P(E\oplus\mathbf1)
 =\mathbf P(E)\sqcup\Tot(E)
\]
gives
\[
 [\mathbf P(E\oplus\mathbf1)]-[\mathbf P(E)]
 =[\Tot(E)].
\]
Since \(P_r(\mathbb L)-P_{r-1}(\mathbb L)=\mathbb L^r\), subtraction of the expected terms gives \eqref{eq:completion-defect}.

Removing the zero sections gives a definable biholomorphism
\[
 \Tot(E)^\times
 \longrightarrow
 \Tot\!\left(\mathcal O_{\mathbf P(E)}(-1)\right)^\times,
 \qquad
 v\longmapsto(\mathbb Cv,v).
\]
Consequently
\[
 [\Tot(E)]-[X]
 =\left[\Tot\!\left(\mathcal O_{\mathbf P(E)}(-1)\right)\right]
 -[\mathbf P(E)].
\]
Using the rank-one definition of \(\nu\) on the right gives
\[
 \nu(E)-\nu\!\left(\mathcal O_{\mathbf P(E)}(-1)\right)
 =(\mathbb L-1)[\mathbf P(E)]-(\mathbb L^r-1)[X].
\]
The identity
\[
 \mathbb L^r-1=(\mathbb L-1)P_{r-1}(\mathbb L)
\]
then gives \eqref{eq:tautological-defect}.
\end{proof}

We shall use \eqref{eq:tautological-defect} with its factor \(\mathbb L-1\) intact.  Both vector-bundle defects on its right are defined whenever the indicated total spaces belong to the category.

\subsection{Bittner coordinates}

The Bittner isomorphism of Theorem~\ref{thm:analytic-bittner} transports both ideals to compact generators.  Let
\[
 \kappa_{\mathcal B}:R_{\mathrm{an}}\xrightarrow{\sim}\mathcal B_{\mathrm{an}}
\]
be the intrinsic inverse and put
\[
 \lambda=\kappa_{\mathcal B}(\mathbb L)
 =[\mathbf P^1]-[\mathrm{pt}].
\]
Define
\[
 J_{\mathrm{vb}}^{\mathrm{tr}}
 =\kappa_{\mathcal B}(I_{\mathrm{vb}}),
 \qquad
 J_{\mathrm{pb}}^{\mathrm{tr}}
 =\kappa_{\mathcal B}(I_{\mathrm{pb}}).
\]
On the smooth and good-pair groups, the superscripts \(\mathrm{vb}\) and \(\mathrm{pb}\) denote quotients by the ideals corresponding under the comparison isomorphisms.

\begin{theorem}[Bundle-quotient presentations]
\label{thm:bundle-quotient-presentations}
There are canonical isomorphisms of rings
\[
 \begin{aligned}
 K_0^{\mathrm{vb}}
 &\cong K_0^{\mathrm{sm,vb}}
 \cong K_0^{\mathrm{gp,vb}}
 \cong \mathcal B_{\mathrm{an}}/J_{\mathrm{vb}}^{\mathrm{tr}},\\
 K_0^{\mathrm{pb}}
 &\cong K_0^{\mathrm{sm,pb}}
 \cong K_0^{\mathrm{gp,pb}}
 \cong \mathcal B_{\mathrm{an}}/J_{\mathrm{pb}}^{\mathrm{tr}}.
 \end{aligned}
\]
The same statements hold internally in Fujiki class \(\mathcal C\).  Over a separated base they hold in the relative smooth-scissors presentation.  When the base is compact they also hold in the relative compact presentation with its transported product.
\end{theorem}

\begin{proof}
The isomorphisms of Sections~\ref{sec:analytic-bittner} and~\ref{sec:fujiki-relative} carry each ideal from the scissors ring to the smooth, good-pair, and compact presentations.  Quotienting by corresponding ideals preserves those isomorphisms.  In class \(\mathcal C\) one uses the internal Bittner theorem, and over a base one uses the relative comparisons with their transported multiplication.
\end{proof}

On a smooth compact base \(M\), a rank-\(r\) bundle \(F\to M\) has compact defect classes
\begin{equation}
\label{eq:compact-vector-defect}
 \nu_{\mathcal B}(F)
 =[\mathbf P(F\oplus\mathbf1)]-[\mathbf P(F)]-\lambda^r[M]
\end{equation}
and
\begin{equation}
\label{eq:compact-projective-defect}
 \delta_{\mathcal B}(F)
 =[\mathbf P(F)]-P_{r-1}(\lambda)[M].
\end{equation}
The first formula involves only compact manifolds because \(\Tot(F)\) is the complement of \(\mathbf P(F)\) in \(\mathbf P(F\oplus\mathbf1)\).

On a noncompact base the same calculation works stratum by stratum if the restricted bundle extends over each chosen compactification.

\begin{definition}[Frontier-compact extendability]
\label{def:frontier-compact-extendability}
An admissible bundle \(E\to X\) is \emph{frontier-compactly extendable} if there is a finite smooth-basic frontier stratification
\[
 X=\coprod_{a\in A}U_a,
 \qquad
 U_a=M_a\setminus D_a,
\]
and vector bundles \(\overline E_a\to M_a\) whose restrictions to \(U_a\) are isomorphic to \(E|_{U_a}\).  The boundary \(D_a\) is reduced SNC and
\[
 D_{a,I}=\bigcap_{i\in I}D_{a,i},
 \qquad D_{a,\varnothing}=M_a.
\]
\end{definition}

\begin{proposition}[Compact generators for the extendable ideals]
\label{prop:compact-avatars-extendable}
For a frontier-compactly extendable bundle,
\begin{equation}
\label{eq:vector-avatar-snc}
 \kappa_{\mathcal B}(\nu(E))
 =\sum_{a\in A}\sum_{I\subseteq[r_a]}
 (-1)^{|I|}
 \nu_{\mathcal B}(\overline E_a|_{D_{a,I}}),
\end{equation}
and
\begin{equation}
\label{eq:projective-avatar-snc}
 \kappa_{\mathcal B}(\delta(E))
 =\sum_{a\in A}\sum_{I\subseteq[r_a]}
 (-1)^{|I|}
 \delta_{\mathcal B}(\overline E_a|_{D_{a,I}}).
\end{equation}
Consequently the transported ideals generated by frontier-compactly extendable bundles are exactly the ideals generated by the compact classes \eqref{eq:compact-vector-defect} and \eqref{eq:compact-projective-defect}.
\end{proposition}

\begin{proof}
Apply the intrinsic alternating formula of Theorem~\ref{thm:analytic-bittner} to the base, the relevant total spaces, and the projective completions.  Restriction of \(\overline E_a\) to every boundary stratum gives the indicated compact bundle.  Inclusion--exclusion commutes with the polynomial in \(\lambda\), which gives the two identities.  A compact bundle is itself frontier-compactly extendable using the one-stratum compactification \((M,\varnothing)\), so every compact generator occurs in the image.
\end{proof}

Write
\[
 I_{\mathrm{vb}}^{\mathrm{ce}}
 \subseteq I_{\mathrm{vb}},
 \qquad
 I_{\mathrm{pb}}^{\mathrm{ce}}
 \subseteq I_{\mathrm{pb}}
\]
for the two extendable ideals.  Proposition~\ref{prop:compact-avatars-extendable} gives their compact generators.  Passing to all
bundles requires care.  For instance, puncture monodromy gives
definable line bundles on $\mathbb C^*$ having no nonzero definable
global section and no extension to a good compactification
\cite{Dembner2026}.  Failure of extension alone gives no strict
inclusion of ideals, since the relevant total space must itself
belong to $\mathsf{AC}_{\mathcal R}$.

When a bundle extends on each stratum, so do its sum with a trivial line and the tautological line on its projectivization.  We can therefore apply the two bundle identities to compare the extendable ideals modulo \(\mathbb L\).

\begin{proposition}[The extendable ideal comparison]
\label{prop:extendable-ideal-comparison}
One has
\[
 (\mathbb L-1)I_{\mathrm{pb}}^{\mathrm{ce}}
 \subseteq I_{\mathrm{vb}}^{\mathrm{ce}}
 \subseteq I_{\mathrm{pb}}^{\mathrm{ce}}.
\]
Consequently
\begin{equation}
\label{eq:extendable-mod-L-equality}
 I_{\mathrm{vb}}^{\mathrm{ce}}+(\mathbb L)
 =I_{\mathrm{pb}}^{\mathrm{ce}}+(\mathbb L).
\end{equation}
\end{proposition}

\begin{proof}
Equations~\eqref{eq:completion-defect} and~\eqref{eq:tautological-defect} give the two inclusions.  For \(x\in I_{\mathrm{pb}}^{\mathrm{ce}}\), write
\[
 x=\mathbb Lx-(\mathbb L-1)x.
\]
The first summand lies in \((\mathbb L)\), and the second lies in \(I_{\mathrm{vb}}^{\mathrm{ce}}\).  This proves \eqref{eq:extendable-mod-L-equality}.
\end{proof}

For the full defect ideals the two tests are different.  To form \(\nu(E)\) we need \(\Tot(E)\) to belong to the category, and to form \(\delta(E)\) we need \(\mathbf P(E)\).  We compare the two quotients modulo \(\mathbb L\) by mapping each to the quotient that imposes both relations.  Put
\[
 Q_{\mathrm{vb}}^{\max}
 =R_{\mathrm{an}}/(I_{\mathrm{vb}}+(\mathbb L)),
 \qquad
 Q_{\mathrm{pb}}^{\max}
 =R_{\mathrm{an}}/(I_{\mathrm{pb}}+(\mathbb L)),
\]
and
\[
 Q_{\vee}^{\max}
 =R_{\mathrm{an}}/(I_{\mathrm{vb}}+I_{\mathrm{pb}}+(\mathbb L)).
\]
Define
\[
 \mathfrak O_{\mathrm{vb}\to\mathrm{pb}}^{\mathbb L}
 =\frac{I_{\mathrm{vb}}+I_{\mathrm{pb}}+(\mathbb L)}
 {I_{\mathrm{pb}}+(\mathbb L)},
\]
\[
 \mathfrak O_{\mathrm{pb}\to\mathrm{vb}}^{\mathbb L}
 =\frac{I_{\mathrm{vb}}+I_{\mathrm{pb}}+(\mathbb L)}
 {I_{\mathrm{vb}}+(\mathbb L)}.
\]

\begin{proposition}[Maximal comparison]
\label{prop:maximal-bundle-comparison}
There are exact sequences
\[
 0\longrightarrow
 \mathfrak O_{\mathrm{vb}\to\mathrm{pb}}^{\mathbb L}
 \longrightarrow Q_{\mathrm{pb}}^{\max}
 \longrightarrow Q_{\vee}^{\max}
 \longrightarrow0,
\]
\[
 0\longrightarrow
 \mathfrak O_{\mathrm{pb}\to\mathrm{vb}}^{\mathbb L}
 \longrightarrow Q_{\mathrm{vb}}^{\max}
 \longrightarrow Q_{\vee}^{\max}
 \longrightarrow0.
\]
The identity of \(R_{\mathrm{an}}\) induces a map
\[
 Q_{\mathrm{vb}}^{\max}\longrightarrow Q_{\mathrm{pb}}^{\max}
\]
exactly when \(\mathfrak O_{\mathrm{vb}\to\mathrm{pb}}^{\mathbb L}=0\).  The reverse map exists exactly when \(\mathfrak O_{\mathrm{pb}\to\mathrm{vb}}^{\mathbb L}=0\).  The two maximal quotients are isomorphic as \(R_{\mathrm{an}}\)-algebras exactly when both residual ideals vanish.
\end{proposition}

\begin{proof}
Each sequence identifies the kernel of the quotient map to \(Q_{\vee}^{\max}\).  The identity induces a map between the two separate quotients precisely when the defining ideal of the first is contained in that of the second.  The corresponding residual ideal measures that inclusion.
\end{proof}

For bundles that extend on each stratum, \eqref{eq:extendable-mod-L-equality} already identifies the two quotients modulo \(\mathbb L\).  Compact blow-up centres supply bundles of this kind.
\section{Blow-ups and normal bundles}
\label{sec:blowup-defects}

Blowing up a smooth centre replaces it by the projectivization of its normal bundle.  The projective-bundle defect is therefore the term to examine if we want a compact manifold and its blow-up to have the same class modulo \(\mathbb L\).

Throughout this section, a blow-up centre has positive codimension on each
of its components.  For a closed definable complex submanifold \(Z\) of a
smooth \(X\), write
\[
 \widetilde X=\Bl_ZX,
 \qquad
 E_Z=\mathbf P(N_{Z/X}).
\]
Whenever the blow-up diagram lies in \(\mathsf{AC}_{\mathcal R}\), the
isomorphism \(\widetilde X\setminus E_Z\simeq X\setminus Z\) gives the scissor relation
\begin{equation}
\label{eq:primary-blowup-repeat}
 [\widetilde X]-[E_Z]=[X]-[Z].
\end{equation}

\begin{theorem}[The normal-bundle defect formula]
\label{thm:normal-bundle-defect}
Let \(X\) be a smooth basic object and \(Z\subset X\) a closed definable
complex submanifold of constant codimension \(c\geq1\).  Then in
\(R_{\mathrm{an}}\),
\begin{equation}
\label{eq:raw-blowup-defect}
 \boxed{
 [\widetilde X]-[X]
 =(\mathbb L+\mathbb L^2+\cdots+\mathbb L^{c-1})[Z]
 +\delta(N_{Z/X}).
 }
\end{equation}
Equivalently,
\begin{equation}
\label{eq:weighted-blowup-remainder}
 \boxed{
 [\widetilde X]-\mathbb L[E_Z]
 =[X]-\mathbb L^c[Z]
 +(1-\mathbb L)\delta(N_{Z/X}).
 }
\end{equation}
In the projective-bundle quotient,
\begin{equation}
\label{eq:weighted-blowup-pb}
 [\widetilde X]-\mathbb L[E_Z]
 =[X]-\mathbb L^c[Z].
\end{equation}
\end{theorem}

\begin{proof}
By Theorem~\ref{thm:simultaneous-compactification}, choose a good
compactification \(X=M\setminus D\) in which the closure \(\overline Z\)
is smooth.  The compact blow-up \(\pi:\operatorname{Bl}_{\overline Z}M\to M\)
is definable by Proposition~\ref{prop:app-compact-diagrams}.  Restricting
to \(X\) gives
\[
 \widetilde X=\operatorname{Bl}_{\overline Z}M\setminus\pi^{-1}(D).
\]
Thus \(\widetilde X\) is basic.  The closed analytic cuts \(Z\subset X\)
and \(E_Z=\pi^{-1}(Z)\subset\widetilde X\) are basic by
Proposition~\ref{prop:basic-cuts}, so \(N_{Z/X}\) is projectively admissible.

By \eqref{eq:primary-blowup-repeat},
\[
 [\widetilde X]-[X]=[E_Z]-[Z].
\]
Substitute the defining expression for the exceptional divisor,
\[
 [E_Z]
 =P_{c-1}(\mathbb L)[Z]+\delta(N_{Z/X}),
\]
and subtract \([Z]\) to obtain \eqref{eq:raw-blowup-defect}.  For the weighted identity, multiply the same expression for \([E_Z]\) by \(\mathbb L\).  Since
\[
 \mathbb LP_{c-1}(\mathbb L)
 =\mathbb L+\cdots+\mathbb L^c
\]
subtraction leaves \(-\mathbb L^c[Z]\) and \((1-\mathbb L)\delta(N_{Z/X})\), as in \eqref{eq:weighted-blowup-remainder}.  In the projective-bundle quotient the defect vanishes, leaving \eqref{eq:weighted-blowup-pb}.
\end{proof}

More generally the same identities hold for a smooth
\(X\in\mathsf{AC}_{\mathcal R}\) and a centre as above whenever the
definable blow-up belongs to \(\mathsf{AC}_{\mathcal R}\).
Indeed, \(Z\) and \(E_Z\) then belong to the category by closed-cut
stability (Proposition~\ref{prop:AC-closure}), and
\eqref{eq:primary-blowup-repeat} applies.

The exponent in \eqref{eq:weighted-blowup-pb} is the codimension.  For a Cartier divisor the blow-up is the identity and the formula reduces to \(0=0\).  For a point on a surface,
\[
 [\Bl_pX]-[X]=\mathbb L,
\]
since the normal bundle is a two-dimensional vector space and its projectivization is \(\mathbf P^1\).  If the smooth centre is a disjoint union \(Z=\coprod_\alpha Z_\alpha\) with componentwise codimensions \(c_\alpha\), formula~\eqref{eq:raw-blowup-defect} becomes
\[
 [\Bl_ZX]-[X]
 =\sum_\alpha
 \left(
 (\mathbb L+\cdots+\mathbb L^{c_\alpha-1})[Z_\alpha]
 +\delta(N_{Z_\alpha/X})
 \right).
\]

Every positive power of \(\mathbb L\) drops out modulo the Lefschetz class, leaving
\begin{equation}
\label{eq:blowup-mod-L-normal}
 \boxed{
 [\Bl_ZX]-[X]
 \equiv\delta(N_{Z/X})
 \pmod{(\mathbb L)}.
 }
\end{equation}
Thus in a quotient where \(\mathbb L=0\), a compact blow-up has the same class as the original manifold exactly when the projective defect of the normal bundle of its centre vanishes.

\subsection{Blow-up and bimeromorphic ideals}

Let \(I_{\mathrm{nor}}^{\mathrm{cpt}}\) be the ideal generated by
\[
 \delta(N_{Z/X})
\]
for smooth compact centres in smooth compact manifolds.  Let \(I_{\mathrm{bl}}^{\mathrm{cpt}}\) be generated by compact blow-up differences
\[
 [\Bl_ZX]-[X].
\]
Equation~\eqref{eq:raw-blowup-defect} gives
\begin{equation}
\label{eq:blowup-normal-ideal}
 I_{\mathrm{bl}}^{\mathrm{cpt}}+(\mathbb L)
 =I_{\mathrm{nor}}^{\mathrm{cpt}}+(\mathbb L).
\end{equation}

Let \(I_{\mathrm{bim}}^{\mathrm{cpt}}\) be generated by differences of bimeromorphic smooth compact manifolds, and let \(I_{\mathrm{sbim}}^{\mathrm{cpt}}\) be generated by differences of ordinarily stably bimeromorphic smooth compact manifolds.  Weak factorization expresses a compact bimeromorphic map through smooth compact blow-ups and blow-downs.  Projective stabilization contributes only multiples of \(\mathbb L\), since
\[
 [X\times\mathbf P^m]-[X]
 =(\mathbb L+\cdots+\mathbb L^m)[X].
\]

\begin{proposition}[Compact birational ideals]
\label{prop:compact-birational-ideals}
One has
\begin{equation}
\label{eq:compact-birational-ideal-equality}
 \boxed{
 I_{\mathrm{bim}}^{\mathrm{cpt}}+(\mathbb L)
 =I_{\mathrm{sbim}}^{\mathrm{cpt}}+(\mathbb L)
 =I_{\mathrm{nor}}^{\mathrm{cpt}}+(\mathbb L).
 }
\end{equation}
\end{proposition}

\begin{proof}
Weak factorization and \eqref{eq:blowup-normal-ideal} give the equality of the first and third ideals after adjoining \((\mathbb L)\).  Every bimeromorphic pair is stably bimeromorphic, so the bimeromorphic ideal is contained in the stable one.  The projective stabilization formula shows that stable bimeromorphism adds no further generators after \(\mathbb L\) is killed.
\end{proof}

The quotient
\begin{equation}
\label{eq:universal-bim-quotient}
 Q_{\mathrm{bim}}
 =R_{\mathrm{an}}/
 \bigl(I_{\mathrm{nor}}^{\mathrm{cpt}}+(\mathbb L)\bigr)
\end{equation}
is universal among ring quotients in which \(\mathbb L\) vanishes and bimeromorphic smooth compact manifolds have equal classes.  To identify its additive basis, we must determine which compact bundles can occur as normal bundles.

\subsection{The normal section}

Every holomorphic vector bundle on a smooth compact manifold occurs as the normal bundle of a section.  This observation lets us recognize the ideal in \eqref{eq:universal-bim-quotient} without choosing blow-up centres.

\begin{lemma}[The normal bundle of the distinguished section]
\label{lem:normal-section}
Let \(E\to X\) be a holomorphic vector bundle on a smooth compact complex manifold, and put
\[
 W=\mathbf P(E\oplus\mathbf1_X).
\]
The trivial summand determines a section \(s:X\hookrightarrow W\), and
\[
 \boxed{N_{s(X)/W}\cong E.}
\]
\end{lemma}

\begin{proof}
At a line \(\ell\subset V\), the relative tangent space of \(\mathbf P(V)\) is
\[
 \Hom(\ell,V/\ell).
\]
Along the distinguished section one has \(\ell=\mathbf1_X\) and
\[
 (E\oplus\mathbf1_X)/\mathbf1_X\cong E.
\]
The tangent map of the section splits the tangent sequence of the projection.  Its normal bundle is therefore the relative tangent bundle along the section, which we have identified with \(E\).
\end{proof}

Let \(I_{\mathrm{pb}}^{\mathrm{cpt}}\) denote the ideal generated by compact projective defects \(\delta_{\mathcal B}(E)\), transported to the scissors ring.  Every normal bundle of a compact centre is a compact bundle, so
\[
 I_{\mathrm{nor}}^{\mathrm{cpt}}
 \subseteq I_{\mathrm{pb}}^{\mathrm{cpt}}.
\]
Lemma~\ref{lem:normal-section} gives the reverse inclusion.

\begin{theorem}[Normal and projective defects]
\label{thm:normal-projective-ideals}
One has
\begin{equation}
\label{eq:normal-projective-ideal-equality}
 \boxed{
 I_{\mathrm{nor}}^{\mathrm{cpt}}
 =I_{\mathrm{pb}}^{\mathrm{cpt}}
 =I_{\mathrm{pb}}^{\mathrm{ce}}.
 }
\end{equation}
Consequently
\begin{equation}
\label{eq:corrected-common-ideal}
 \boxed{
 I_{\mathrm{nor}}^{\mathrm{cpt}}+(\mathbb L)
 =I_{\mathrm{pb}}^{\mathrm{ce}}+(\mathbb L)
 =I_{\mathrm{vb}}^{\mathrm{ce}}+(\mathbb L).
 }
\end{equation}
\end{theorem}

\begin{proof}
Conversely, given a compact bundle \(E\to X\), Lemma~\ref{lem:normal-section} realizes \(E\) as the normal bundle of the section in \(\mathbf P(E\oplus\mathbf1_X)\).  Hence every compact projective defect lies in the normal ideal.  Proposition~\ref{prop:compact-avatars-extendable} identifies the compact projective ideal with the frontier-compactly extendable projective ideal, and \eqref{eq:extendable-mod-L-equality} identifies the latter with the frontier-compactly extendable vector-bundle ideal after adjoining \((\mathbb L)\) on both sides.
\end{proof}

In the quotient \eqref{eq:universal-bim-quotient}, the compact projective-bundle formula reduces to \([\mathbf P(E)]=[X]\) for a positive-rank bundle on \(X\).  Thus we can replace a compact projective bundle by its base.  In the algebraic Larsen--Lunts theorem this replacement follows from triviality over a dense Zariski open set \cite{LarsenLunts2003}.
\section{Projective-bundle-stable bimeromorphism}
\label{sec:pbsb}

Let \(\mathsf M_{\mathcal R}^{\mathrm{cpt}}\) be the commutative monoid of isomorphism classes of connected smooth compact definable complex manifolds under Cartesian product.  Bimeromorphisms and projective-bundle replacements identify elements of this monoid.

\begin{definition}[Projective-bundle-stable bimeromorphism]
\label{def:pbsb}
The relation \(\sim_{\mathrm{PBSB}}\) is the smallest product-compatible equivalence relation on \(\mathsf M_{\mathcal R}^{\mathrm{cpt}}\) satisfying
\[
 X\dashrightarrow Y
 \quad\Longrightarrow\quad
 X\sim_{\mathrm{PBSB}}Y
\]
for every bimeromorphism of smooth compact manifolds, and
\[
 \mathbf P(E)\sim_{\mathrm{PBSB}}X
\]
for every positive-rank holomorphic vector bundle \(E\to X\).  Denote the quotient monoid by
\[
 \PBSB_{\mathcal R}^{\mathrm{cpt}}.
\]
\end{definition}

Stabilizing by a projective space is already allowed, since \(X\times\mathbf P^m\) is a trivial projective bundle.  Thus an ordinary stable bimeromorphism class determines a class in \(\PBSB_{\mathcal R}^{\mathrm{cpt}}\).  Holomorphic projective bundles can give further identifications when their twisting persists over every dense analytic-Zariski open set.

\begin{theorem}[Analytic Larsen--Lunts theorem]
\label{thm:analytic-larsen-lunts}
There are canonical isomorphisms
\begin{equation}
\label{eq:corrected-LL-chain}
 \boxed{
 \begin{aligned}
 R_{\mathrm{an}}/
 \bigl(I_{\mathrm{nor}}^{\mathrm{cpt}}+(\mathbb L)\bigr)
 &\cong
 R_{\mathrm{an}}/
 \bigl(I_{\mathrm{pb}}^{\mathrm{ce}}+(\mathbb L)\bigr)\\
 &\cong
 R_{\mathrm{an}}/
 \bigl(I_{\mathrm{vb}}^{\mathrm{ce}}+(\mathbb L)\bigr)\\
 &\cong
 \mathbb Z[\PBSB_{\mathcal R}^{\mathrm{cpt}}].
 \end{aligned}
 }
\end{equation}
The same theorem holds internally in Fujiki class \(\mathcal C\).
\end{theorem}

\begin{proof}
The first three quotients agree by Theorem~\ref{thm:normal-projective-ideals}.  To identify their common ring with the monoid ring, associate to each connected smooth compact manifold its projective-bundle-stable class.

For a smooth compact manifold \(M\), set
\[
 \Phi(M)=\sum_{C\in\pi_0(M)}\langle C\rangle_{\mathrm{PBSB}}.
\]
This assignment is multiplicative and additive under disjoint union.  If \(\widetilde M=\Bl_ZM\) and \(E_Z=\mathbf P(N_{Z/M})\), then
\[
 \widetilde M\sim_{\mathrm{PBSB}}M,
 \qquad
 E_{Z,\alpha}\sim_{\mathrm{PBSB}}Z_\alpha
\]
on every connected component of the centre.  Hence
\[
 \Phi(\widetilde M)-\Phi(E_Z)
 =\Phi(M)-\Phi(Z).
\]
The compact Bittner presentation gives a ring homomorphism
\[
 \Phi:\mathcal B_{\mathrm{an}}
 \longrightarrow
 \mathbb Z[\PBSB_{\mathcal R}^{\mathrm{cpt}}].
\]
It kills \(\lambda=[\mathbf P^1]-[\mathrm{pt}]\) and every compact projective-bundle defect, so it descends through the first quotient in \eqref{eq:corrected-LL-chain}.

In the opposite direction, send a PBSB class to the corresponding motivic class in
\[
 R_{\mathrm{an}}/
 \bigl(I_{\mathrm{nor}}^{\mathrm{cpt}}+(\mathbb L)\bigr).
\]
Weak factorization makes this assignment constant on bimeromorphism classes.  Lemma~\ref{lem:normal-section} and Theorem~\ref{thm:normal-projective-ideals} make it constant under projective-bundle replacement.  The two maps are inverse on connected smooth compact manifolds, which generate the ring by Theorem~\ref{thm:analytic-bittner}.

The class-\(\mathcal C\) Bittner theorem gives the same conclusion internally, since projective bundles, distinguished sections, smooth blow-ups, exceptional divisors, and the manifolds in the factorization all remain in Fujiki class \(\mathcal C\).
\end{proof}

We can now specify a homomorphism out of this ring by giving its values on compact manifolds.

\begin{corollary}[Universal property]
\label{cor:pbsb-universal-property}
Let \(A\) be a commutative ring.  Ring homomorphisms
\[
 \mathbb Z[\PBSB_{\mathcal R}^{\mathrm{cpt}}]\longrightarrow A
\]
are equivalent to multiplicative assignments on connected smooth compact definable complex manifolds that send the point to the unit and are constant under bimeromorphism and under projective-bundle replacement.

Equivalently, a ring homomorphism from \(R_{\mathrm{an}}\) which kills \(\mathbb L\) and is constant on smooth compact bimeromorphism classes also kills every compact projective-bundle defect.
\end{corollary}

\begin{proof}
The first statement is the universal property of a monoid ring.  For the second, blow up \(\mathbf P(E\oplus\mathbf1)\) along its distinguished section.  Bimeromorphic invariance identifies the blow-up with \(\mathbf P(E\oplus\mathbf1)\), and the primary Bittner relation identifies the exceptional divisor with the centre.  Since the exceptional divisor is \(\mathbf P(E)\) and \(\mathbb L=0\), the resulting equality is the projective-bundle relation.
\end{proof}

A chain of replacements starting from a Moishezon manifold stays among Moishezon manifolds.  On these manifolds we can recover ordinary stable bimeromorphism, which will distinguish the two \(G_2\) threefolds after analytification.

\begin{theorem}[The Moishezon retraction]
\label{thm:pbsb-moishezon}
For connected smooth compact Moishezon manifolds \(X\) and \(Y\),
\[
 X\sim_{\mathrm{PBSB}}Y
 \quad\Longleftrightarrow\quad
 X\sim_{\mathrm{sbim}}Y.
\]
For smooth projective varieties this is ordinary stable birational equivalence.
\end{theorem}

\begin{proof}
A compact projective bundle \(\mathbf P_B(E)\) is Moishezon exactly when its base \(B\) is Moishezon.  One implication follows because a proper holomorphic image of a Moishezon space is Moishezon.  For the other, choose a projective modification \(\widehat B\to B\).  The pullback of \(E\) to \(\widehat B\) is algebraic by GAGA, so its projectivization is projective and gives a modification of \(\mathbf P_B(E)\).  Products are Moishezon exactly when their factors are Moishezon.  Thus each step in a chain defining \(\sim_{\mathrm{PBSB}}\), in either direction and after taking products, preserves the Moishezon property.

On a Moishezon base, a holomorphic vector bundle is meromorphically trivial.  Indeed, after the preceding projective modification its algebraic generic fibre has a basis over the function field.  Consequently, for \(r=\operatorname{rank}E\),
\[
 \mathbf P_B(E)\dashrightarrow B\times\mathbf P^{r-1}
\]
is bimeromorphic.  Every projective-bundle replacement in a PBSB chain is therefore an ordinary stable-bimeromorphic step.  The converse follows because stabilization by a projective space is replacement by a trivial projective bundle.  On projective manifolds bimeromorphic maps and their stabilizations are algebraic, which gives the last assertion.
\end{proof}

Let
\[
 \operatorname{an}:K_0(\operatorname{Var}_{\mathbb C})
 \longrightarrow R_{\mathrm{an}}
\]
be the analytification homomorphism determined by the fixed definable structure.

\begin{corollary}[Analytic survival of the \(G_2\) class]
\label{cor:theta-analytic-survival}
Let \(X_{G_2}\) and \(Y_{G_2}\) be the Ito--Miura--Okawa--Ueda Calabi--Yau threefolds and put
\[
 \Theta_{\mathrm{an}}
 =\operatorname{an}([X_{G_2}]-[Y_{G_2}]).
\]
Then
\[
 \boxed{
 \mathbb L\Theta_{\mathrm{an}}=0,
 \qquad
 \Theta_{\mathrm{an}}\ne0
 \quad\text{in }R_{\mathrm{an}}.
 }
\]
In particular, \(\mathbb L\) is a nonzero zero divisor in \(R_{\mathrm{an}}\).
\end{corollary}

\begin{proof}
The equality \(\mathbb L([X_{G_2}]-[Y_{G_2}])=0\) of Ito--Miura--Okawa--Ueda \cite[Theorem~1.1]{ItoMiuraOkawaUeda} passes to the analytic ring under \(\operatorname{an}\).  The projective-bundle-stable measure of Theorem~\ref{thm:analytic-larsen-lunts} sends the second factor to
\[
 \langle X_{G_2}\rangle_{\mathrm{PBSB}}
 -\langle Y_{G_2}\rangle_{\mathrm{PBSB}}.
\]
The same threefolds satisfy \([X_{G_2}]-[Y_{G_2}]\notin(\mathbb L)\) in the algebraic Grothendieck ring \cite[Theorem~1.3]{ItoMiuraOkawaUeda}.  The Larsen--Lunts isomorphism sends the class of each smooth projective threefold modulo \((\mathbb L)\) to its stable birational class, so the two stable birational classes are distinct \cite[\S1.7 and Proposition~2.7]{LarsenLunts2003}.  Theorem~\ref{thm:pbsb-moishezon} therefore makes the two displayed symbols distinct basis elements of the monoid ring.  Hence \(\Theta_{\mathrm{an}}\ne0\).  Finally,
\[
 \mu_{\mathrm{bar}}(\mathbb L)=\tau\ne0,
\]
so \(\mathbb L\ne0\).
\end{proof}

\subsection{Ordinary stable bimeromorphism}

On a compact K\"ahler torus of algebraic dimension zero a projective bundle can have the same algebraic dimension as its base.  In the following example this prevents the bundle from being stably bimeromorphic to its base.

Choose a compact complex torus \(T\) of dimension at least two with
\[
 \operatorname{NS}(T)=0,
 \qquad
 a(T)=0,
\]
and choose a non-torsion line bundle \(L\in\operatorname{Pic}^0(T)\).  Such tori exist in every dimension at least two \cite{BandmanZarhin2023}.  Put
\[
 P=\mathbf P_T(\mathcal O_T\oplus L).
\]
The two summands determine disjoint sections \(S_0,S_\infty\subset P\).

\begin{lemma}[Meromorphic functions on the twisted projective bundle]
\label{lem:twisted-projective-no-functions}
For the manifold \(P\) above,
\[
 a(P)=0.
\]
\end{lemma}

\begin{proof}
The torus $T$ has no nonzero effective divisor.  Its class would
vanish by $\operatorname{NS}(T)=0$, whereas its integral against the
appropriate power of a K\"ahler form would be positive.  For \(n\ne0\), a nonzero meromorphic section of \(L^n\) would therefore have zero divisor and would trivialize \(L^n\), contrary to the choice of \(L\).

The projective-bundle Picard decomposition is
\[
 \operatorname{Pic}(P)
 \cong
 \pi^*\operatorname{Pic}(T)\oplus\mathbb Z[\mathcal O_P(1)],
\]
and, for $d\geq0$ and $B\in\operatorname{Pic}(T)$,
\[
 H^0(P,\mathcal O_P(d)\otimes\pi^*B)
 =\bigoplus_{i=0}^d H^0(T,B\otimes L^{-i}).
\]
A nonzero section on $T$ trivializes its line bundle.  Since $L$ is
non-torsion, at most one summand is nonzero.  Thus a defining section
of an effective divisor, necessarily of nonnegative fibre degree, is
a single monomial in the two fibre coordinates.  Its zero set is
supported on $S_0\cup S_\infty$.  The divisor of a meromorphic function has the form
\[
 m(S_0-S_\infty).
\]
Since
\[
 \mathcal O_P(S_0-S_\infty)
 \cong\pi^*L^{\pm1},
\]
principality forces \(L^m\) to be trivial and hence \(m=0\).  Every meromorphic function is constant.
\end{proof}

\begin{lemma}[Projective stabilization and algebraic dimension]
\label{lem:projective-stabilization-algebraic-dimension}
If \(X\) is a compact connected complex manifold with \(a(X)=0\), then
\[
 a(X\times\mathbf P^k)=k
 \qquad(k\ge0).
\]
\end{lemma}

\begin{proof}
Let $f$ be a meromorphic function on $X\times\mathbf P^k$ and choose
a nonempty product neighbourhood $U\times V$ on which $f$ is holomorphic.
For $t\in V$ the slice $X\times\{t\}$ meets this neighbourhood, so
restriction defines a meromorphic function on $X$.  It is constant
since $a(X)=0$.  Fix $x_0\in U$.  The same restriction argument gives
a meromorphic function $g=f(x_0,\cdot)$ on $\mathbf P^k$.  Now
$f=\operatorname{pr}_2^*g$ on $U\times V$, hence everywhere by the
identity theorem.  Thus pullback identifies the meromorphic function
field of the product with $\mathbb C(\mathbf P^k)$, of transcendence
degree $k$.
\end{proof}

Applying the lemma to \(T\) and \(P\) gives
\[
 a(P\times\mathbf P^k)=k,
 \qquad
 a(T\times\mathbf P^{k+1})=k+1.
\]
The two spaces have the same dimension and different algebraic dimensions, so they are not bimeromorphic.

\begin{theorem}[Ordinary stable bimeromorphism is too fine]
\label{thm:ordinary-sbim-too-fine}
With \(T,L,P\) as above,
\[
 \boxed{
 P\sim_{\mathrm{PBSB}}T,
 \qquad
 P\not\sim_{\mathrm{sbim}}T.
 }
\]
Moreover, \(P\) occurs as the exceptional divisor of a smooth compact blow-up whose centre is \(T\).  Consequently the generator assignment from the compact analytic Bittner presentation to the ordinary stable-bimeromorphism monoid ring does not respect the primary blow-up relation.
\end{theorem}

\begin{proof}
The first relation is part of Definition~\ref{def:pbsb}.  Suppose that \(P\times\mathbf P^k\) and \(T\times\mathbf P^\ell\) were bimeromorphic.  Equality of dimensions gives \(\ell=k+1\), and bimeromorphic invariance of algebraic dimension would give \(k=k+1\), a contradiction.

Let \(E=\mathcal O_T\oplus L\) and
\[
 M=\mathbf P_T(E\oplus\mathbf1_T).
\]
By Lemma~\ref{lem:normal-section} the section defined by \(\mathbf1_T\) has normal bundle \(E\).  Blowing up this section gives the exceptional divisor \(\mathbf P(E)=P\) and the relation
\[
 [\Bl_TM]-[P]=[M]-[T].
\]
Ordinary stable bimeromorphism identifies \(\Bl_TM\) with \(M\), and the first part of the proof keeps \(P\) and \(T\) distinct.  The relation therefore has a nonzero image in the free abelian group on ordinary stable-bimeromorphism classes.
\end{proof}

The algebraic theorem is recovered because an algebraic vector bundle is trivial over a dense Zariski open subset, so \(\mathbf P(E)\) is stably birational to its base.  The analytic relation retains bundles whose twisting persists over every analytic-Zariski dense open set.

\subsection{Maximal residual quotients}

Theorem~\ref{thm:analytic-larsen-lunts} identifies the quotient by the compactly generated ideals.  The full defect ideals allow every admissible bundle, including bundles on noncompact bases for which no compact extension is known.  Their images in the monoid ring measure precisely which further relations the full quotients impose.

Put
\[
 J_{\mathrm{corr}}
 =I_{\mathrm{nor}}^{\mathrm{cpt}}+(\mathbb L)
 =I_{\mathrm{pb}}^{\mathrm{ce}}+(\mathbb L)
 =I_{\mathrm{vb}}^{\mathrm{ce}}+(\mathbb L).
\]
Under the isomorphism
\[
 R_{\mathrm{an}}/J_{\mathrm{corr}}
 \cong
 \mathbb Z[\PBSB_{\mathcal R}^{\mathrm{cpt}}],
\]
define
\[
 \mathfrak R_{\mathrm{pb}}^{\max/\mathrm{cpt}}
 =\frac{I_{\mathrm{pb}}+(\mathbb L)}{J_{\mathrm{corr}}},
 \qquad
 \mathfrak R_{\mathrm{vb}}^{\max/\mathrm{cpt}}
 =\frac{I_{\mathrm{vb}}+(\mathbb L)}{J_{\mathrm{corr}}},
\]
and
\[
 \mathfrak R_{\vee}^{\max/\mathrm{cpt}}
 =\frac{I_{\mathrm{vb}}+I_{\mathrm{pb}}+(\mathbb L)}{J_{\mathrm{corr}}}.
\]

\begin{proposition}[Residual presentations]
\label{prop:maximal-residual-presentations}
There are exact sequences
\[
 0\longrightarrow
 \mathfrak R_{\mathrm{pb}}^{\max/\mathrm{cpt}}
 \longrightarrow
 \mathbb Z[\PBSB_{\mathcal R}^{\mathrm{cpt}}]
 \longrightarrow Q_{\mathrm{pb}}^{\max}
 \longrightarrow0,
\]
\[
 0\longrightarrow
 \mathfrak R_{\mathrm{vb}}^{\max/\mathrm{cpt}}
 \longrightarrow
 \mathbb Z[\PBSB_{\mathcal R}^{\mathrm{cpt}}]
 \longrightarrow Q_{\mathrm{vb}}^{\max}
 \longrightarrow0,
\]
and
\[
 0\longrightarrow
 \mathfrak R_{\vee}^{\max/\mathrm{cpt}}
 \longrightarrow
 \mathbb Z[\PBSB_{\mathcal R}^{\mathrm{cpt}}]
 \longrightarrow Q_{\vee}^{\max}
 \longrightarrow0.
\]
For each of the three full quotients, the map from the monoid ring is an isomorphism exactly when its kernel vanishes.
\end{proposition}

\begin{proof}
These are the quotient exact sequences for
\[
 J_{\mathrm{corr}}
 \subseteq I_{\mathrm{pb}}+(\mathbb L),
 \quad
 J_{\mathrm{corr}}
 \subseteq I_{\mathrm{vb}}+(\mathbb L),
\]
and their sum, followed by Theorem~\ref{thm:analytic-larsen-lunts}.
\end{proof}

We do not determine the residual ideals here.  The Tate-boundary realization of Section~\ref{sec:tate-boundary} factors through
\[
 \mathbb Z[\PBSB_{\mathcal R}^{\mathrm{cpt}}]
 \longrightarrow R_1^+/(\tau).
\]
In this monoid ring the two \(G_2\) threefolds determine distinct basis elements by
Corollary~\ref{cor:theta-analytic-survival}.  Their difference \(\Theta_{\mathrm{an}}\)
has zero barcode, as we saw in Section~\ref{sec:tate-boundary}.  Thus it gives a nonzero element of the kernel of the displayed map.

\part{Non-K\"ahler and LVM applications}

\section{Hopf surfaces and nilmanifolds}
\label{sec:hopf-nilmanifolds}

Two compact nilmanifolds can have identical Betti, Dolbeault, Bott--Chern and Aeppli numbers and identical dimensions on every Fr\"olicher page, yet represent different classes in $R_{\mathrm{an}}$.  Odd zigzags distinguish the pair in Theorem~\ref{thm:equal-shadows-distinct-classes}.  We begin with a scalar Hopf surface, whose two odd zigzags already place its class outside the image of Fujiki class $\mathcal C$.

Put
\[
 \mathcal D^+=\mathbb Z[\rho,\upsilon]\subset R_1^+,
 \qquad
 \rho=[D_{0,1}],\quad
 \upsilon=[D_{1,0}].
\]
This is the subring generated by dots.

\begin{theorem}[Fujiki class $\mathcal C$ and the dot subring]
\label{thm:class-c-dot-image}
For the comparison homomorphism
\[
 \iota_{\mathcal C}:R_{\mathcal C}\longrightarrow R_{\mathrm{an}},
\]
one has
\[
 \boxed{
 \mu_{\mathrm{bar}}\bigl(\operatorname{im}\iota_{\mathcal C}\bigr)
 \subseteq\mathcal D^+.
 }
\]
Thus a class whose barcode has a nonzero coefficient at any zigzag
of length greater than one lies outside $\operatorname{im}\iota_{\mathcal C}$.
\end{theorem}

\begin{proof}
A smooth compact class-$\mathcal C$ manifold satisfies the $\partial\bar\partial$-lemma.  Its double complex is $E_1$-equivalent to a direct sum of dots and squares, and the squares vanish in $R_1^+$.  The internal Bittner presentation of Section~\ref{sec:fujiki-relative} expresses every element of $R_{\mathcal C}$ as a finite combination of such compact generators.  Their barcodes all lie in $\mathcal D^+$, as does every integral
linear combination of them.
\end{proof}

The argument does not require injectivity of $\iota_{\mathcal C}$.
It gives no converse for classes whose barcodes consist only of dots.

\subsection{The scalar Hopf zigzags}

Let
\[
 H_\alpha
 =
 (\mathbb C^2\setminus\{0\})/\alpha^{\mathbb Z},
 \qquad 0<|\alpha|<1,
\]
be the scalar primary Hopf surface.  Write
\[
 L^-:
 (0,1)\longrightarrow(1,1)\longleftarrow(1,0)
\]
and
\[
 L^+:
 (2,1)\longleftarrow(1,1)\longrightarrow(1,2)
\]
for the two primitive length-three odd zigzags.

\begin{theorem}[Barcode of a scalar Hopf surface]
\label{thm:scalar-hopf-barcode}
The scalar Hopf surface has barcode
\[
 \boxed{
 \mu_{\mathrm{bar}}([H_\alpha])
 =
 [D_{0,0}]+[L^-]+[L^+]+[D_{2,2}].
 }
\]
Its unsigned Dolbeault polynomial is
\[
 \operatorname{Dol}_{H_\alpha}(u,v)
 =(1+v)(1+u^2v).
\]
\end{theorem}

\begin{proof}
The finite Vaisman bicomplex is $E_1$-equivalent to the forms on $H_\alpha$
\cite[Proposition~5.2 and Theorem~5.3]{StelzigWilsonVaisman}.
Its arrows give the two endpoint dots and $L^-,L^+$ by
Proposition~\ref{prop:oriented-hopf-zigzags}.  Vertical cohomology of these
four summands gives the stated polynomial.
\end{proof}

\begin{corollary}[Hopf separation]
\label{cor:hopf-separation}
The class of $H_\alpha$ lies outside the class-$\mathcal C$ comparison image:
\[
 \boxed{
 [H_\alpha]\notin\operatorname{im}\iota_{\mathcal C}.
 }
\]
Moreover, the images of
\[
 \mathbb L^m[H_\alpha],\qquad m\ge0,
\]
in
\[
 R_{\mathrm{an}}/\operatorname{im}\iota_{\mathcal C}
\]
are linearly independent.
\end{corollary}

\begin{proof}
The two zigzags in Theorem~\ref{thm:scalar-hopf-barcode} are non-dot zigzags, so Theorem~\ref{thm:class-c-dot-image} gives the first assertion.  Multiplication by $\mathbb L^m$ becomes multiplication by $\tau^m$ and shifts every zigzag by $(m,m)$.  The coefficient of the shifted zigzag $\tau^mL^-$ is one in $\mu_{\mathrm{bar}}(\mathbb L^m[H_\alpha])$.  These shifted zigzags are pairwise distinct and occur in no dot-only class.  A finite integral relation modulo the comparison image therefore has all coefficients zero.
\end{proof}

\subsection{The Iwasawa threefold}

The Iwasawa manifold displays the even zigzags which record a nonzero first Fr\"olicher differential.  For $p,q\ge0$, let
\[
 \mathsf H_{p,q}:(p,q)\longrightarrow(p+1,q),
 \qquad
 \mathsf V_{p,q}:(p,q)\longrightarrow(p,q+1)
\]
denote the horizontal and vertical length-two zigzags.  Put
\[
 (h_0,h_1,h_2,h_3)=(1,2,2,1).
\]

\begin{theorem}[The Iwasawa barcode]
\label{thm:iwasawa-barcode}
For the Iwasawa threefold $I$,
\[
 \boxed{
 \mu_{\mathrm{bar}}([I])
 =
 \sum_{p,q=0}^{3}h_ph_q[D_{p,q}]
 +\sum_{q=0}^{3}h_q[\mathsf H_{1,q}]
 +\sum_{p=0}^{3}h_p[\mathsf V_{p,1}].
 }
\]
There are thirty-six dots and twelve length-two zigzags.  With rows indexed by $q$ and columns by $p$, the Dolbeault and Bott--Chern matrices are
\[
 \left(h_{\bar\partial}^{p,q}(I)\right)
 =
 \begin{pmatrix}
 1&3&3&1\\
 2&6&6&2\\
 2&6&6&2\\
 1&3&3&1
 \end{pmatrix},
\]
\[
 \left(h_{BC}^{p,q}(I)\right)
 =
 \begin{pmatrix}
 1&2&3&1\\
 2&4&6&2\\
 3&6&8&3\\
 1&2&3&1
 \end{pmatrix}.
\]
The Betti numbers are
\[
 (1,4,8,10,8,4,1),
\]
and the Fr\"olicher spectral sequence degenerates at $E_2$.
\end{theorem}

\begin{proof}
The invariant forms give the Dolbeault double complex up to
$E_1$-equivalence \cite{FlaviIwasawa}. It is the tensor product of the
holomorphic exterior algebra on $\alpha,\beta,\gamma$ and its conjugate,
where $\partial\alpha=\partial\beta=0$ and, after a choice of sign,
$\partial\gamma=\alpha\beta$. In the monomial basis the only nonzero
arrow of the holomorphic factor is $\gamma\mapsto\alpha\beta$.
The remaining basis elements give $h_p$ dots in degree $p$.
Tensoring the two factors gives $h_ph_q$ dots in bidegree $(p,q)$,
$h_q$ horizontal arrows and $h_p$ vertical arrows in the positions shown.
The two arrows tensored together give one square, which vanishes in $R_1^+$.
The tables follow by counting the vertical cohomology and the sinks.
Only the dots contribute to total cohomology, and all nonzero
Fr\"olicher differentials occur on the first page
(Theorem~\ref{thm:zigzag-coefficients}).
\end{proof}

The six horizontal arrows pair the twelve Dolbeault classes lost on passage to $E_2$.  The six vertical arrows give the differentials of the conjugate spectral sequence.  Among small deformations of the Iwasawa manifold, the odd zigzags can distinguish examples whose Fr\"olicher sequences degenerate at $E_1$.  Examples in the classes traditionally denoted $(\mathrm{iii.a})$ and $(\mathrm{iii.b})$ have distinct bifiltered odd barcodes \cite{FlaviIwasawa}.

\subsection{Equal classical shadows}

Both Fr\"olicher sequences degenerate at $E_1$ for each of Chen's two nilmanifolds.  The page dimensions agree, but the two filtrations on degree-two de Rham cohomology meet differently \cite[Example~4.8 and Theorem~4.9]{ChenNilmanifolds}.  On the real nilpotent Lie algebra $\mathfrak h_5$, consider the two nilpotent complex structures with $(1,0)$-coframes satisfying
\[
 d\omega^1=d\omega^2=0,
 \qquad
 d\omega^3
 =\omega^{12}+\omega^{1\bar1}+D\omega^{2\bar2},
\]
with
\[
 D_+=1,
 \qquad
 D_-=\frac12+\frac i2.
\]
The first parameter belongs to Chen's real chamber and the second to the chamber
$D=\frac12+iy$, $0<y<\sqrt3/2$.  In the real and imaginary parts of the displayed coframes, both structure equations have rational coefficients and both complex structures preserve the resulting rational forms.  Mal'cev's criterion therefore supplies lattices $\Gamma_\pm$ in the corresponding simply connected groups $G_\pm$; both real Lie algebras are isomorphic to $\mathfrak h_5$.  The left-invariant complex structures descend to compact nilmanifolds
\[
 X_+=(\Gamma_+\backslash G_+,J_+),
 \qquad
 X_-=(\Gamma_-\backslash G_-,J_-).
\]
The structure equations give the degree-two distinction in the introduction.
The form $\omega^{12}$ and its conjugate are closed.  For $D=1$,
\[
 d(\omega^3+\bar\omega^3)=\omega^{12}+\overline{\omega^{12}} .
\]
Thus their classes agree up to sign.  Neither form is exact.  Indeed,
the only invariant one-forms with nonzero differential are generated,
modulo closed forms, by $\omega^3$ and $\bar\omega^3$.  For
$d(a\omega^3+b\bar\omega^3)$ to have no component of type $(1,1)$, its
$\omega^{1\bar1}$ coefficient forces $a=b$, and its $\omega^{2\bar2}$
coefficient then gives $a(D-\bar D)=0$.  At $D=1$ this leaves only
multiples of the displayed sum.  At $D=(1+i)/2$ it forces $a=b=0$,
so the two classes are independent.  The invariant-form comparison in
the proof of Theorem~\ref{thm:equal-shadows-distinct-classes} identifies
these classes with classes on the compact manifolds.

We use Chen's two configurations $T_+$ and $T_-$, displayed in \cite{ChenNilmanifolds}
immediately before Example~4.8.  They give the difference
of the barcodes after common zigzags are cancelled.  Write
\[
 \mathsf Z_{\mathrm{SW}}^5:
 (0,2)\longleftarrow(0,1)\longrightarrow(1,1)
 \longleftarrow(1,0)\longrightarrow(2,0)
\]
and
\[
 \mathsf Z_{\mathrm{NE}}^5:
 (1,3)\longrightarrow(2,3)\longleftarrow(2,2)
 \longrightarrow(3,2)\longleftarrow(3,1).
\]
Put
\[
 T_+
 =
 [\mathsf Z_{\mathrm{SW}}^5]
 +[\mathsf Z_{\mathrm{NE}}^5]
 +[D_{1,1}]+[D_{1,2}]+[D_{2,1}]+[D_{2,2}],
\]
and let $T_-$ be the sum of the six length-three zigzags
\[
 \begin{gathered}
 (0,2)\leftarrow(0,1)\rightarrow(1,1),
 \qquad
 (1,1)\leftarrow(1,0)\rightarrow(2,0),\\
 (1,3)\rightarrow(2,3)\leftarrow(2,2),
 \qquad
 (2,2)\rightarrow(3,2)\leftarrow(3,1),\\
 (1,2)\leftarrow(1,1)\rightarrow(2,1),
 \qquad
 (1,2)\rightarrow(2,2)\leftarrow(2,1).
 \end{gathered}
\]

\begin{proposition}[Coincidence of the classical shadows]
\label{prop:equal-classical-shadows}
The zigzag sums $T_+$ and $T_-$ have identical Betti, Dolbeault, conjugate-Dolbeault, Bott--Chern, and Aeppli dimensions.  Their page-dimension tables agree on every Fr\"olicher page.  Their common Betti polynomial is
\[
 2t^2+2t^3+2t^4.
\]
\end{proposition}

\begin{proof}
Vertical and horizontal cohomology give the two Dolbeault tables, total cohomology gives the Betti numbers, and the sink and source corners give Bott--Chern and Aeppli cohomology.  Applying these rules to the displayed sums gives the same multiplicities.  The sums contain only dots and odd zigzags, so their page dimensions are constant from $E_1$ onward.
\end{proof}

\begin{theorem}[Equal shadows, distinct scissors classes]
\label{thm:equal-shadows-distinct-classes}
There are compact definable nilmanifolds $X_+$ and $X_-$ for which the classical invariants in Proposition~\ref{prop:equal-classical-shadows} agree and
\[
 \boxed{
 \mu_{\mathrm{bar}}([X_+]-[X_-])
 =T_+-T_-\ne0.
 }
\]
Consequently,
\[
 \boxed{
 [X_+]\ne[X_-]
 \quad\text{in }R_{\mathrm{an}}.
 }
\]
\end{theorem}

\begin{proof}
Chen gives the two decompositions of the invariant forms in
\cite[Example~4.8]{ChenNilmanifolds}. Cancelling their common zigzags
leaves $T_+$ and $T_-$. Appendix~\ref{app:invariant-form-checks}
also derives the difference from the two filtrations by
Theorem~\ref{thm:zigzag-coefficients}. For the rational structures
chosen here the inclusion of invariant forms induces an isomorphism
on Dolbeault cohomology \cite[Theorem~B]{ConsoleFino2001}.
Conjugation gives the isomorphism on the other first page, as in
\cite[Section~4.1]{ChenNilmanifolds}.  The finite minimal reductions
of the two manifolds therefore satisfy
\[
 [\mathcal A_{X_+}]_1-[\mathcal A_{X_-}]_1=T_+-T_-.
\]
In degree two, $\omega^{12}$ spans the closed invariant $(2,0)$-forms.
Thus $F_1^2H^2$ and $F_2^2H^2$ are the lines spanned by its class and
the conjugate class, respectively. Each class also has a $(1,1)$-representative
by the structure equations. On $X_+$ the lines coincide, giving the jump
$(2,2)$ of $\mathsf Z_{\mathrm{SW}}^5$. On $X_-$ their intersection is
zero, giving the jumps $(2,1)$ and $(1,2)$ of two length-three zigzags
by Theorem~\ref{thm:zigzag-coefficients}. The dot $D_{1,1}$ in $T_+$
accounts for the second remaining degree-two class.

The coefficient of $\mathsf Z_{\mathrm{SW}}^5$ in
$\mu_{\mathrm{bar}}([X_+]-[X_-])$ is one.  Hence $[X_+]\ne[X_-]$ in $R_{\mathrm{an}}$.
\end{proof}

\section{The LVM rank wall}
\label{sec:lvm-rank-wall}

For the two nilmanifolds even the full table of Dolbeault numbers missed the distinction.  We now ask how much of that table the visible polytope determines.  For minimally stable polytopal LVM manifolds of positive visible
dimension, the visible Gale data give a smooth model by real quadrics
and a homeomorphism with a moment-angle complex times a torus
\cite[Theorem~4.4]{KatzarkovLeeLupercioMeerssemanDolbeaultHochster}.  The visible polytope gives the Dolbeault numbers by the pure
Dolbeault--Hochster formula precisely when the indispensable weight differences have full complex rank.  For the square, changing this rank already changes $h^{1,0}$.

\subsection{Configurations and visible Gale data}

Let
\[
 \Lambda=(\Lambda_1,\ldots,\Lambda_n),
 \qquad
 \Lambda_i\in\mathbb C^m\simeq\mathbb R^{2m},
\]
where every convex hull in what follows is taken over $\mathbb R$.

\begin{importdefinition}[Admissible LVM configuration]
The configuration $\Lambda$ is \emph{admissible} when
\[
 0\in\operatorname{conv}(\Lambda_1,\ldots,\Lambda_n)
\]
and
\[
 0\notin\operatorname{conv}\{\Lambda_i:i\in I\}
 \qquad
 \text{for every }I\subseteq[n]\text{ with }1\leq |I|\leq 2m.
\]
The second condition is weak hyperbolicity.  Together the two
conditions imply $n\geq 2m+1$.  The associated admissible
set and holomorphic action are
\[
 V_\Lambda
 =
 \left\{
 [z]\in\mathbb P^{n-1}:
 0\in\operatorname{conv}\{\Lambda_i:z_i\ne0\}
 \right\},
\]
\[
 T\cdot[z_1:\cdots:z_n]
 =
 [e^{\langle\Lambda_1,T\rangle}z_1:\cdots:
  e^{\langle\Lambda_n,T\rangle}z_n],
 \qquad T\in\mathbb C^m,
\]
and $X_\Lambda=V_\Lambda/\mathbb C^m$.
\end{importdefinition}

A label $a$ is \emph{indispensable} when deletion of its weight destroys
the first admissibility condition:
\[
 0\notin\operatorname{conv}\{\Lambda_i:i\ne a\}.
\]
Write $D$ for the indispensable labels and $V=[n]\setminus D$ for the
visible labels.  The visible Gale complex is
\[
 K
 =
 \left\{
 J\subseteq V:
 0\in\operatorname{conv}\{\Lambda_i:i\notin J\}
 \right\}.
\]
Thus the indispensable labels are precisely the ghost labels of $K$.
The configuration is \emph{polytopal} when $K$ is the boundary of a
$d$-dimensional simplicial convex polytope.  It is \emph{minimally
stable} when $|D|=m+1$.  These are the conventions of
\cite[Definitions~2.1, 2.8, and~2.13 and Proposition~2.10]{KatzarkovLeeLupercioMeerssemanDolbeaultHochster}.

The quotient construction goes back to L\'opez de Medrano--Verjovsky and
Meersseman \cite{LopezVerjovsky,Meersseman}.  Bosio gave the necessary and
sufficient combinatorial and convex conditions for a diagonal exponential
quotient of a projective coordinate-arrangement complement to be a compact
complex manifold.  These quotients are the LVMB manifolds
\cite{Bosio,Battisti}.  Bosio and Meersseman described their smooth
models by intersections of real quadrics and related them to convex
polytopes \cite{BosioMeersseman}.

The indispensable labels explain the relation with moment-angle manifolds.
A complex moment-angle manifold is an LVMB manifold with at least one
indispensable point.  In the absence of an indispensable point, the
projectivization in the LVMB construction takes a quotient of the
corresponding moment-angle manifold by the diagonal circle
\cite{BosioMeersseman,Tambour}.  Panov--Ustinovskiy and Tambour
independently constructed complex structures from starshaped simplicial
spheres.  Panov--Ustinovskiy treated even-dimensional moment-angle
manifolds and used the Borel spectral sequence to compute Dolbeault
cohomology in the torus-bundle case.  Tambour characterized the spheres
arising from LVMB manifolds as the rationally starshaped spheres and
obtained LVMB structures on the corresponding moment-angle complexes up
to circle factors \cite{PanovUstinovskiy,Tambour}.

Let $X_\Lambda$ be an admissible minimally stable polytopal LVM manifold
of positive visible dimension.  Choose
\[
 D=\{a_0,a_1,\ldots,a_m\}
\]
and identify the visible labels with $[N]$.  In the affine chart
$z_{a_0}\ne0$, put
\[
 w_j=\frac{z_j}{z_{a_0}},
 \qquad
 t_\mu=\frac{z_{a_\mu}}{z_{a_0}},
\]
and define
\[
 A_j(T)=\langle\Lambda_j-\Lambda_{a_0},T\rangle,
 \qquad
 B_\mu(T)=\langle\Lambda_{a_\mu}-\Lambda_{a_0},T\rangle.
\]
The connected action in these coordinates is
\[
 T\cdot(w,t)=\bigl(e^{A(T)}w,e^{B(T)}t\bigr).
\]
The indispensable differences therefore define the square map
\[
 B:\mathbb C^m\longrightarrow\mathbb C^m.
\]

\begin{importlemma}[Chart invariance of the indispensable rank]
Changing the distinguished label $a_0$ replaces $B$ by $B'=LB$ for an
integral unimodular matrix $L\in\operatorname{GL}_m(\mathbb Z)$.  Hence
$\operatorname{rank}_{\mathbb C}B$ is independent of the indispensable
chart and of the ordering of $D$.  When $B$ is invertible, the subgroup
\[
 \Gamma_\Lambda
 =
 \left\{
 T\in\mathbb C^m:
 \langle\Lambda_a-\Lambda_b,T\rangle\in2\pi i\mathbb Z
 \text{ for all }a,b\in D
 \right\}
\]
is intrinsic to the labeled datum.
\end{importlemma}

\begin{proof}
The vectors $e_a-e_{a_0}$, with $a\in D\setminus\{a_0\}$, form an
integral basis of the augmentation kernel
$\ker(\mathbb Z^D\to\mathbb Z)$.  Replacing $a_0$ changes this basis by
an element of $\operatorname{GL}_m(\mathbb Z)$, which gives $B'=LB$.
The displayed description of $\Gamma_\Lambda$ is equivalent in every
chart to $B(T)\in2\pi i\mathbb Z^m$.  This is the chart-invariance
statement of
\cite[Proposition~3.6]{KatzarkovLeeLupercioMeerssemanDolbeaultHochster}.
\end{proof}

Put
\[
 \delta(\Lambda)
 =m-\operatorname{rank}_{\mathbb C}B.
\]
Write $K$ for the visible simplicial sphere on the vertex set $[N]$, and put
\[
 d=\dim K+1.
\]
Minimal stability gives
\[
 m=N-d.
\]
For $I\subseteq[N]$, the symbol $K_I$ denotes the induced full subcomplex,
and $\widetilde b_j(K_I)$ denotes the dimension of its reduced cohomology
over $\mathbb C$.  We use the augmented convention
\[
 K_\varnothing=\{\varnothing\},
 \qquad
 \widetilde H^{-1}(K_\varnothing;\mathbb C)=\mathbb C.
\]

\subsection{Connected quotient and the all-rank finite model}

Adjoin $m$ ghost labels to $K$ to obtain $\widehat K$. In the indispensable chart,
$U_{\widehat K}=U_K\times(\mathbb C^*)^m$ and the action subspace is
$\mathfrak h_\Lambda=\operatorname{im}\Psi_\Lambda$, where $\Psi_\Lambda=(A,B)$.
At every realizable rank $X_\Lambda=U_{\widehat K}/\exp(\mathfrak h_\Lambda)$.
When $B$ is invertible, the slice $t=1$ gives the regular covering
$U_K\to X_\Lambda$ with deck lattice $\Gamma_\Lambda=B^{-1}(2\pi i\mathbb Z^m)$.
For singular $B$ the slice misses some orbits
\cite[Theorems~3.13--3.14 and Proposition~3.15]{KatzarkovLeeLupercioMeerssemanDolbeaultHochster}.

Loeb--Nicolau established the transverse K\"ahler structure of the canonical
foliation in the one-dimensional case \cite{LoebNicolau1999}. Meersseman
proved the general LVM result in his thesis \cite{MeerssemanThesis} and
in Theorem~7 of \cite{Meersseman}. On the projectivized quadric
the form is the restriction of the Fubini--Study form \cite{MeerssemanVerjovsky}.
For complex moment-angle manifolds, Panov--Ustinovskiy--Verbitsky constructed
transverse K\"ahler metrics under a combinatorial hypothesis \cite{PanovUstinovskiyVerbitsky}.

Cupit-Foutou--Zaffran described the rational LVMB foliation as a Seifert fibration
over a complete simplicial toric variety. If the base is nonprojective,
the foliation cannot be transversely K\"ahler \cite{CupitFoutouZaffran}. Battisti gave
the first marked-fan description of LVMB manifolds and characterized the LVM case by polytopality
of the projected fan \cite{Battisti}. Ishida placed these manifolds in the classification
of maximal torus actions and studied their invariant transverse foliations
\cite{Ishida,IshidaTransverse}. An effective action of a compact torus $G$
on $M$ is maximal if $\dim G+\dim G_x=\dim M$ at some $x\in M$, in real
dimensions. The models of Ishida--Kasuya \cite{IshidaKasuya},
the basic cohomology calculation of Ishida--Krutowski--Panov, who introduced
transverse equivalence \cite{IshidaKrutowskiPanov},
and the Dolbeault model of Krutowski--Panov \cite{KrutowskiPanov} give the following description.

Write $S=\mathbb C[v_1,\ldots,v_N]$ and $\mathbb C[K]=S/I_K$, where $I_K$
is generated by the squarefree monomials of nonfaces. The images $a_j$ of
the visible coordinate vectors in
$\mathfrak t_\Lambda=\mathbb R^{N+m}/\operatorname{Re}\mathfrak h_\Lambda$
generate the rays of the projected complete simplicial fan
\cite[Proposition~6.1]{KatzarkovLeeLupercioMeerssemanDolbeaultHochster}.
Put $J_\Lambda=(\sum_j q(a_j)v_j:q\in(\mathfrak t_\Lambda)_{\mathbb C}^\vee)$ and
$R_\Lambda=\mathbb C[K]/J_\Lambda$, an Artinian ring with $\dim R_\Lambda^1=m$.
Set $\mathcal L_\Lambda=\operatorname{Ann}(\mathfrak h_\Lambda+\overline{\mathfrak h_\Lambda})$.

\begin{importproposition}[All-rank applicability and finite model]
At every realizable rank the connected quotient is compact, $\dim_{\mathbb C}\mathfrak h_\Lambda=m$,
and $\operatorname{Re}|_{\mathfrak h_\Lambda}$ is injective. The effective coordinate torus action
is maximal. Its canonical central foliation is locally free and transversely K\"ahler,
with diagonal basic Dolbeault ring $R_\Lambda$. The two spaces
\[
 W_\Lambda^{1,0}=\operatorname{Ann}(\mathfrak h_\Lambda)/\mathcal L_\Lambda,
 \qquad
 W_\Lambda^{0,1}=\operatorname{Ann}(\overline{\mathfrak h_\Lambda})/\mathcal L_\Lambda
\]
both have dimension $m$. The finite model and its differential are
\[
 \begin{aligned}
 \mathcal D_\Lambda
   &= R_\Lambda\otimes\Lambda(W_\Lambda^{1,0}\oplus W_\Lambda^{0,1}),\\
 \bar d|_{W_\Lambda^{1,0}}&=c_\Lambda:W_\Lambda^{1,0}\longrightarrow R_\Lambda^{1,1},
 &\bar d R_\Lambda&=\bar d W_\Lambda^{0,1}=0 .
 \end{aligned}
\]
Here $R_\Lambda^1$ has bidegree $(1,1)$, and each $W_\Lambda^{i,j}$
has bidegree $(i,j)$. A zigzag of quasi-isomorphisms of differential
bigraded algebras connects this model to $(\Omega^{*,*}(X_\Lambda),\bar\partial)$.

\end{importproposition}

\begin{proof}
Admissibility gives injectivity of $\Psi_\Lambda$ and of real part on its image.
The projected normal fan and the full action subspace verify the geometric hypotheses
at every rank \cite[Proposition~5.1]{KatzarkovLeeLupercioMeerssemanDolbeaultHochster}.
The finite model then follows from \cite[Theorems~1.2 and~4.13]{IshidaKasuya} and
\cite[Theorem~6.1]{KrutowskiPanov}, as in \cite[Theorems~7.2 and~9.6]{KatzarkovLeeLupercioMeerssemanDolbeaultHochster}.
\end{proof}

\subsection{Curvature and the exact rank threshold}

\begin{theorem}[Curvature rank and Dolbeault cohomology]
\label{thm:lvm-curvature-rank}
The indispensable block has the exact realizable rank range
\[
 \left\lceil\frac m2\right\rceil
 \le
 \operatorname{rank}_{\mathbb C}B
 \le m,
\]
and every integer in this interval occurs with the visible complex fixed.  The curvature map fits into the canonical exact sequence
\[
 \boxed{
 0\longrightarrow(\operatorname{coker}B)^\vee
 \longrightarrow W_\Lambda^{1,0}
 \xrightarrow{c_\Lambda}R_\Lambda^{1,1}
 \longrightarrow(\ker B)^\vee
 \longrightarrow0.
 }
\]
Consequently,
\[
 h^{1,0}(X_\Lambda)=\delta(\Lambda),
 \qquad
 h^{0,1}(X_\Lambda)=b_1(X_\Lambda)=m.
\]
The following conditions are equivalent:
\begin{enumerate}
\item $B$ is invertible;
\item $c_\Lambda$ is an isomorphism;
\item $H^0(X_\Lambda,\Omega^1_{X_\Lambda})=0$;
\item the pure Dolbeault--Hochster formula holds;
\item the Fr\"olicher spectral sequence degenerates at $E_1$.
\end{enumerate}
\end{theorem}

\begin{proof}
The $m$ indispensable differences are real-linearly independent, so their
complex rank $r$ satisfies $m\le 2r$.  Conversely, the real change of
coordinates in \cite[Theorems~3.7--3.8]{KatzarkovLeeLupercioMeerssemanDolbeaultHochster}
realizes every rank in this range while preserving the visible Gale data.

A visible covector $u$ lifts to $\operatorname{Ann}(\mathfrak h_\Lambda)$ exactly when
$(A^\vee u)|_{\ker B}=0$. This obstruction surjects onto $(\ker B)^\vee$ since
$A|_{\ker B}$ is injective. The kernel of visible projection is $(\operatorname{coker}B)^\vee$.
On $\mathcal L_\Lambda=(\mathfrak t_\Lambda)_{\mathbb C}^\vee$ the projection
$q\mapsto(q(a_j))_j$ has image $(J_\Lambda)_1$ by definition and is injective
since the $a_j$ span $\mathfrak t_\Lambda$
\cite[Lemma~10.2]{KatzarkovLeeLupercioMeerssemanDolbeaultHochster}.
Modulo this common subspace,
visible projection induces the curvature transgression and gives the displayed sequence
\cite[Theorem~10.3 and Proposition~10.4]{KatzarkovLeeLupercioMeerssemanDolbeaultHochster}.
The model gives $H^0(X_\Lambda,\Omega^p_{X_\Lambda})\cong\Lambda^p((\operatorname{coker}B)^\vee)$
and $h^{0,1}=m$. The smooth model gives $b_1=m$. Thus positive defect yields
$h^{1,0}+h^{0,1}=m+\delta>b_1$ \cite[Theorem~4.4, Lemma~11.12 and Theorem~11.13]{KatzarkovLeeLupercioMeerssemanDolbeaultHochster}.
The remaining equivalences follow from Theorem~\ref{thm:lvm-full-rank-hochster}.
\end{proof}

Splitting off the closed exterior generators gives
$\operatorname{Dol}_{X_\Lambda}(u,v)=(1+u)^\delta(1+v)^m\operatorname{Curv}_{\Lambda,\mathrm{red}}(u,v)$.
The last factor is the Koszul-homology polynomial of the actual curvature image
$\operatorname{im}c_\Lambda\subset R_\Lambda^1$. For a visible cycle, $K$ and $\delta$
determine the polynomial. In higher dimension even $h^{2,1}$ can vary at fixed $K,\delta$
\cite[Proposition~11.6, Theorem~12.4 and Proposition~22.7]{KatzarkovLeeLupercioMeerssemanDolbeaultHochster}.

\subsection{The full-rank Hochster comparison}

Let $\mathcal K_\Lambda=(R_\Lambda\otimes\Lambda W_\Lambda^{1,0},\bar d)$
be the holomorphic curvature complex.

\begin{theorem}[Full-rank Dolbeault--Hochster theorem]
\label{thm:lvm-full-rank-hochster}
Assume that $B$ is invertible.  Then
\[
 H^{p,a}(\mathcal K_\Lambda)
 \cong
 \bigoplus_{\substack{I\subseteq[N]\\ |I|=p}}
 \widetilde H^{a-1}(K_I;\mathbb C),
\]
and
\[
 \boxed{
 H^q(X_\Lambda,\Omega^p_{X_\Lambda})
 \cong
 \bigoplus_{\substack{I\subseteq[N],\ |I|=p\\
                       0\leq a\leq d,\ 0\leq s\leq m\\
                       a+s=q}}
 \widetilde H^{a-1}(K_I;\mathbb C)
 \otimes
 \Lambda^s\operatorname{Hom}_{\mathbb Z}
       (\Gamma_\Lambda,\mathbb C).
 }
\]
Consequently,
\[
 h^{p,q}(X_\Lambda)
 =
 \sum_{|I|=p}\sum_{a=0}^{d}
 \widetilde b_{a-1}(K_I)\binom{m}{q-a},
\]
and the Fr\"olicher spectral sequence degenerates at $E_1$.
Conversely, the displayed pure formula, or $E_1$-degeneration, forces
$B$ to be invertible.
\end{theorem}

\begin{proof}
At full rank $c_\Lambda$ identifies $W_\Lambda^{1,0}$ with $R_\Lambda^1$.
Since $K$ is a simplicial sphere, $\mathbb C[K]$ is Cohen--Macaulay.
The $d$ linear parameters defining the Artinian quotient $R_\Lambda$
are therefore regular. Together with lifts of a basis of $R_\Lambda^1$
they form a basis of $S_1$ since $d+m=N$. Taking Koszul homology first in the parameters
leaves only $R_\Lambda$ in degree zero. The remaining complex is
$\mathcal K_\Lambda$, so its homology is
$\operatorname{Tor}^S(\mathbb C[K],\mathbb C)$
\cite[Proposition~4.5.6 and Lemma~A.3.5]{BuchstaberPanov2015}.

Hochster's formula \cite{Hochster1977} identifies its $(i,j)$ term with
$\bigoplus_{|I|=j}\widetilde H^{j-i-1}(K_I;\mathbb C)$. In bidegree $(p,a)$
one has $i=p-a$, $j=p$. Tensoring with the closed exterior algebra on
$W_\Lambda^{0,1}\cong\operatorname{Hom}_{\mathbb Z}(\Gamma_\Lambda,\mathbb C)$ gives
the asserted decomposition \cite[Proposition~8.3 and Theorems~13.2--13.3, 13.10--13.11]{KatzarkovLeeLupercioMeerssemanDolbeaultHochster}.
For the Cox--\v{C}ech proof see \cite[Theorem~17.11 and Corollary~17.13]{KatzarkovLeeLupercioMeerssemanDolbeaultHochster}.

Setting $u=v=t$ gives the Poincar\'e polynomial of the moment-angle factor multiplied by $(1+t)^m$, the Poincar\'e polynomial of the torus.  The product is the Poincar\'e polynomial of the smooth model, so $E_1$ already has the de Rham dimension in each total degree. Conversely, the pure formula gives
$h^{1,0}=0$ since each one-vertex subcomplex is a point, and $E_1$-degeneration gives
$h^{1,0}+h^{0,1}=b_1$. Each condition forces $\delta=0$ by the degree-one calculation
\cite[Theorem~13.13]{KatzarkovLeeLupercioMeerssemanDolbeaultHochster}.
\end{proof}

\subsection{The square}

For the rank-one realization of the square, take the following seven weights in $\mathbb C^2$.
\[
\begin{aligned}
 \Lambda_1&=(1,1),
 &\Lambda_2&=(i,1),
 &\Lambda_3&=(-1-i,1),\\
 \Lambda_4&=\left(\tfrac12,-1+i\right),
 &\Lambda_5&=\left(-\tfrac12,-1+i\right),\\
 \Lambda_6&=\left(\tfrac i2,-2-i\right),
 &\Lambda_7&=\left(-\tfrac i2,-2-i\right).
\end{aligned}
\]
Its indispensable and visible blocks are
\[
 D=\{1,2,3\},
 \qquad
 E=\{4,5\},
 \qquad
 F=\{6,7\}.
\]
For any convex relation representing the origin, let $S,E_0,F_0$ be
the sums of the coefficients on these three blocks.  The second complex
coordinate and the normalization force
\[
 S=\frac35,
 \qquad
 E_0=F_0=\frac15.
\]
After normalization on $D$, its first-coordinate contribution is a point
$x+iy$ with $|x|,|y|\le1/6$.  Its barycentric coordinates in the triangle
with vertices $1,i,-1-i$ are
\[
 \frac{1+2x-y}{3},
 \qquad
 \frac{1-x+2y}{3},
 \qquad
 \frac{1-x-y}{3},
\]
which are strictly positive on this closed square.  Every relation
therefore uses all three labels in $D$ and at least one label from each of
$E$ and $F$, so weak hyperbolicity follows from the lower bound of five
on its support.

Conversely, each choice of one label $e\in E$ and one label $f\in F$
supports a strictly positive relation.  The coefficients on
$(\Lambda_1,\Lambda_2,\Lambda_3,\Lambda_e,\Lambda_f)$ are
\[
\begin{array}{c|c}
 (e,f)&\text{coefficients}\\ \hline
 (4,6)&(1/6,1/6,4/15,1/5,1/5)\\
 (4,7)&(1/10,3/10,1/5,1/5,1/5)\\
 (5,6)&(3/10,1/10,1/5,1/5,1/5)\\
 (5,7)&(7/30,7/30,2/15,1/5,1/5).
\end{array}
\]
It follows that $D$ is exactly the indispensable set and that
\[
 K=\partial\Delta^1*\partial\Delta^1,
\]
the boundary of a square.  With label $1$ as denominator, the two
indispensable differences are
\[
 \Lambda_2-\Lambda_1=(-1+i,0),
 \qquad
 \Lambda_3-\Lambda_1=(-2-i,0),
\]
so $\operatorname{rank}_{\mathbb C}B=1$.

For this realization the basic Artinian ring and the image of curvature are
\[
 R_\Lambda
 \cong
 \frac{\mathbb C[x,y]}{(x^2,y^2)},
 \qquad
 U_\Lambda
 =\mathbb C\bigl((3+i)x+(-2+i)y\bigr).
\]
The one-generator reduced Koszul complex has one-dimensional homology in bidegrees
\[
 (0,0),\quad(1,1),\quad(2,1),\quad(3,2).
\]

The full-rank realization is obtained without changing any convex-support
test.  For $z_1=x+iy$ and $z_2=a+ib$, define the invertible real-linear
map
\[
 F(z_1,z_2)
 =
 \left(
 \frac{-x+2y}{3}+ia,
 -\frac{x+y}{3}+ib
 \right)
\]
and put $\Lambda_j^{\mathrm{fr}}=F(\Lambda_j)$.  Since $F$ fixes the
origin, the transformed configuration has the same admissibility,
indispensable labels, and visible square.  It sends the two indispensable
differences above to $(1,0)$ and $(0,1)$, so its block has complex rank
$2=m$.

\begin{theorem}[The two square realizations]
\label{thm:lvm-square-wall}
There are two minimally stable polytopal LVM manifolds with the same visible square and the same moment-angle--torus smooth model.  Their indispensable blocks $B$ have ranks one and two, respectively.  Writing $\mathrm{sing}$ for the realization with singular $B$ and $\mathrm{fr}$ for the one with invertible $B$, we have
\[
 \boxed{
 \operatorname{Dol}_{\mathrm{sing}}(u,v)
 =(1+u)(1+v)^2
 (1+uv+u^2v+u^3v^2)
 }
\]
and
\[
 \boxed{
 \operatorname{Dol}_{\mathrm{fr}}(u,v)
 =(1+v)^2(1+2u^2v+u^4v^2).
 }
\]
In particular,
\[
 h^{1,0}_{\mathrm{sing}}=1,
 \qquad
 h^{1,0}_{\mathrm{fr}}=0,
\]
and the Fr\"olicher sequence degenerates at $E_1$ for the full-rank realization and fails to do so for the rank-one realization.
\end{theorem}

\begin{proof}
The polynomial for the rank-one realization follows from the preceding curvature complex,
together with the closed curvature-kernel generator and the two closed
antiholomorphic generators.  The seven weights and the
rank-one multiplication calculation appear in
\cite[Example~3.10 and Proposition~12.1]{KatzarkovLeeLupercioMeerssemanDolbeaultHochster}.
The real-linear transformation displayed above is the full-rank companion
of \cite[Proposition~12.2]{KatzarkovLeeLupercioMeerssemanDolbeaultHochster}.
It preserves all convex-support tests and sends the two indispensable
difference vectors to a complex basis.  The resulting manifold has the
same visible square and full rank.  The
Dolbeault--Hochster formula gives the second polynomial.
Theorem~\ref{thm:lvm-curvature-rank} gives the assertions in bidegree $(1,0)$
and the Fr\"olicher conclusion.
\end{proof}

Their numerical difference factors as
\[
 \operatorname{Dol}_{\mathrm{sing}}
 -\operatorname{Dol}_{\mathrm{fr}}
 =u(1+v)^3(1+u^2v).
\]
The factorization takes place in $\mathbb Z[u,v]$.  Since the difference is nonzero, the two manifolds have distinct classes in $R_{\mathrm{an}}$.

\subsection{The polygonal formula and its domain}

Let $C_\ell$ be the cycle on $\ell\ge3$ vertices.  For $2\le p\le\ell-2$, set
\[
 a_{\ell,p}
 =\ell\binom{\ell-2}{p-1}-\binom{\ell}{p}.
\]
The number $a_{\ell,p}$ is the sum of the reduced zeroth Betti numbers of the $p$-vertex induced subgraphs of the cycle.

\begin{theorem}[Full-rank polygonal formula]
\label{thm:full-rank-polygonal}
For a full-rank minimally stable $\ell$-gon,
\[
 \boxed{
 \operatorname{Dol}^{\mathrm{fr}}_{\ell,\ell-2}(u,v)
 =
 (1+v)^{\ell-2}
 \left[
 1+v\sum_{p=2}^{\ell-2}a_{\ell,p}u^p
 +u^\ell v^2
 \right].
 }
\]
The sum is empty for $\ell=3$.
\end{theorem}

\begin{proof}
A polygon has
\[
 K=C_\ell,
 \qquad N=\ell,
 \qquad d=2,
 \qquad m=\ell-2.
\]
Apply Theorem~\ref{thm:lvm-full-rank-hochster}.  The empty support contributes
$1$.  Every proper nonempty induced subgraph of $C_\ell$ is a disjoint union
of paths, so its reduced cohomology is concentrated in degree zero.  If
$r(I)$ denotes the number of cyclic runs of a $p$-element subset $I$, then
\[
 \widetilde b_0((C_\ell)_I)=r(I)-1.
\]
A fixed vertex begins a run precisely when it is selected and its predecessor
is absent.  We may then choose the other $p-1$ selected vertices among the
remaining $\ell-2$ vertices.  Hence
\[
 \sum_{|I|=p}r(I)
 =\ell\binom{\ell-2}{p-1},
\]
and subtracting the number $\binom\ell p$ of subsets gives $a_{\ell,p}$.
The full support contributes
$\widetilde H^1(C_\ell;\mathbb C)=\mathbb C$.  Finally the closed
antiholomorphic exterior algebra contributes $(1+v)^{\ell-2}$.  These are
exactly the three terms in the displayed formula.
\end{proof}

\begin{proposition}[Polygonal recursion]
\label{prop:polygonal-recursion}
Fix the visible cycle $C_\ell$.  The full-rank minimally stable polygonal
locus has $m=\ell-2$, so increasing $m$ alone leaves this locus.  The simultaneous shift
\[
 (\ell,m)\longmapsto(\ell+1,m+1)
\]
indexes the next full-rank polygonal family and changes the visible cycle.

For $\nu\geq0$, put
\[
 P_\nu(u)
 =\sum_{k=0}^{\nu}a_{\nu+4,k+2}u^k.
\]
Then
\[
 \operatorname{Dol}^{\mathrm{fr}}_{\nu+4,\nu+2}(u,v)
 =(1+v)^{\nu+2}
 \left[1+u^2vP_\nu(u)+u^{\nu+4}v^2\right],
\]
and the genuine polygon-shift recursion is
\[
 \boxed{
 \begin{aligned}
 P_{\nu+4}={}&3(1+u)P_{\nu+3}
 -(3u^2+7u+3)P_{\nu+2}\\
 &+(u^3+5u^2+5u+1)P_{\nu+1}
 -u(1+u)^2P_\nu.
 \end{aligned}}
\]
It starts from
\[
 \begin{aligned}
 P_0&=2,\\
 P_1&=5(1+u),\\
 P_2&=9+16u+9u^2,\\
 P_3&=14+35u+35u^2+14u^3.
 \end{aligned}
\]
\end{proposition}

\begin{proof}
The identity $m=N-d=\ell-2$ proves the rank-locus assertion.  The cyclic-run
formula gives
\[
 a_{\ell,p}
 =\frac{\ell(\ell-2)(\ell-3)}{p(\ell-p)}
  \binom{\ell-4}{p-2}.
\]
Summing these coefficients in the polygonal parameter gives
\[
 \sum_{\nu\geq0}P_\nu(u)q^\nu
 =
 \frac{2-(1+u)q}
 {(1-q)(1-uq)(1-(1+u)q)^2}.
\]
The denominator has characteristic polynomial
\[
 (z-1)(z-u)(z-(1+u))^2.
\]
Replacing $z$ by the forward shift and expanding proves the recurrence.  The
four initial polynomials follow directly from the cyclic-run formula.  A
coefficientwise derivation of the generating function and its recurrence is given in
\cite[Theorem~A.7 and Corollary~A.8]{KatzarkovLeeLupercioMeerssemanDolbeaultHochster}.
\end{proof}

For a minimally stable configuration with visible cycle $C_\ell$, one has
$m=N-d=\ell-2$ at every realizable rank $\rho=\operatorname{rank}_{\mathbb C}B$.
By polygonal rigidity
\cite[Theorem~12.4]{KatzarkovLeeLupercioMeerssemanDolbeaultHochster},
\[
 \operatorname{Dol}_{X_\Lambda}(u,v)
 =(1+u)^{m-\rho}(1+v)^m
 \left[1+v\sum_{p=1}^{\rho+1}b_{m,\rho,p}u^p+u^{\rho+2}v^2\right],
\]
where
\[
 b_{m,\rho,p}
 =m\binom{\rho}{p-1}-\binom{\rho}{p}-\binom{\rho}{p-2},
\]
with binomial coefficients outside the usual range taken to be zero.
At $\rho=m$ this gives Theorem~\ref{thm:full-rank-polygonal}.
Formula~(9) of \cite{KatzarkovLeeLupercioMeerssemanPNAS} uses the
discrete diagonal quotient model.  It cannot extend on numerical
grounds alone to both squares of Theorem~\ref{thm:lvm-square-wall},
which have $(\ell,m)=(4,2)$ and different $h^{1,0}$.  Indeed, on a
compact quotient of $(\mathbb C^2\setminus\{0\})^2$ by a free properly
discontinuous diagonal action, every holomorphic one-form vanishes.
Its contractions with the descended fields $z_j\partial/\partial z_j$
are constant, and each is zero along the image of $z_j=0$.  The fields
span on the dense torus.  This excludes the rank-deficient square
from that quotient model.
The range $m>\ell-2$ lies outside the minimal-stability hypothesis of
Theorem~\ref{thm:lvm-curvature-rank}.

\section{Absolute LVM zero divisors}
\label{sec:absolute-lvm-zero-divisors}

The two LVM manifolds associated with the square in Section~\ref{sec:lvm-rank-wall} have different Dolbeault polynomials.  Taking their products with the same nonempty compact definable complex manifold $Z$ cannot make their scissors classes equal.  Indeed, $\operatorname{Dol}_Z$ is nonzero by Theorem~\ref{thm:barcode-top-corner}, and $\mathbb Z[u,v]$ is an integral domain.  Their Dolbeault polynomials therefore remain distinct after multiplication by $\operatorname{Dol}_Z$.

To obtain a pair for which cancellation fails, we adapt Poonen's Albanese argument \cite[\S\S4--5]{Poonen2002}.  Shioda's elliptic curves supply the product isomorphism, and taking their products with a scalar Hopf surface gives compact non-K\"ahler LVM representatives.

For $\tau$ in the upper half-plane, put
\[
 C(\tau)=\mathbb C/(\mathbb Z+\tau\mathbb Z).
\]
Consider the elliptic curves
\[
 E_1=C(3i),
 \qquad
 E_2=C\!\left(\frac{-1+3i}{2}\right),
 \qquad
 E_3=C(i).
\]
These curves form Shioda's cancellation triple \cite[Example~III, p.~19]{Shioda1977}.  They satisfy
\[
 E_1\not\cong E_2,
 \qquad
 E_1\times E_3\cong E_2\times E_3.
\]
All elliptic curves have the same barcode.  To distinguish $E_1$ and $E_2$ in the scissors ring we shall use the fact that an elliptic curve is its own Albanese torus.

We first check that $E_1$ and $E_2$ are nonisomorphic.  If $E_1\cong E_2$, then for
some
\[
 \begin{pmatrix}r&s\\ t&w\end{pmatrix}\in\operatorname{SL}_2(\mathbb Z)
\]
one would have
\[
 \frac{-1+3i}{2}=\frac{3ri+s}{3ti+w}.
\]
Taking imaginary parts gives
\[
 \frac32=\frac3{9t^2+w^2},
 \qquad\text{hence}\qquad
 9t^2+w^2=2,
\]
which has no integral solution.  In the proof of
Theorem~\ref{thm:shioda-lvm-product} we exhibit the product isomorphism
by identifying the period lattices.
Choose the finite models and the coefficients of this isomorphism among the parameters of the fixed structure $\mathcal R$.

Fix a scalar primary Hopf surface
\[
 H_\zeta=(\mathbb C^2\setminus\{0\})/\zeta^{\mathbb Z},
 \qquad 0<|\zeta|<1,
\]
and set
\[
 X_i=E_i\times H_\zeta,
 \qquad i=1,2,3.
\]
Each $X_i$ contains a Hopf surface as a closed complex submanifold,
so it cannot be K\"ahler.  To see that it is an LVM threefold, choose
a multiplicative uniformization $E_i\cong\mathbb C^*/\langle p_i\rangle$.  Then
\[
 X_i
 \cong
 \frac{(\mathbb C^2\setminus\{0\})\times\mathbb C^*}{\mathbb Z^2},
\]
with generators
\[
 (z,u)\longmapsto(\zeta z,u),
 \qquad
 (z,u)\longmapsto(z,p_i u).
\]
The six-weight configuration of Appendix~\ref{app:six-weight-lvm} realizes this quotient with visible complex $S^0$, dual to a segment.  Its first Betti number is three.

Define
\[
 a_{\mathrm{Sh}}=[X_3],
 \qquad
 b_{\mathrm{Sh}}=[X_1]-[X_2]
 \quad\text{in }R_{\mathrm{an}}.
\]

\begin{theorem}[The Shioda--LVM product]
\label{thm:shioda-lvm-product}
There is a definable biholomorphism
\[
 X_1\times X_3\xrightarrow{\sim}X_2\times X_3.
\]
Consequently,
\[
 \boxed{
 a_{\mathrm{Sh}}b_{\mathrm{Sh}}=0
 \quad\text{in }R_{\mathrm{an}}.
 }
\]
\end{theorem}

\begin{proof}
Put $\tau_2=(-1+3i)/2$, and let $e_1,e_2$ be the standard basis of
$\mathbb C^2$.  The source and target period lattices have ordered bases
\[
 \mathcal B_{\mathrm s}=(e_1,3ie_1,e_2,ie_2),
 \qquad
 \mathcal B_{\mathrm t}=(e_1,\tau_2e_1,e_2,ie_2).
\]
Consider the complex-linear map with matrix
\[
 A=
 \begin{pmatrix}
  1&\tau_2-1\\
  -1&1-i
 \end{pmatrix}.
\]
Its determinant is
\[
 \det_{\mathbb C}A=\tau_2-i=\frac{-1+i}{2}\ne0.
\]
Moreover,
\[
 \bigl(Ae_1,A(3ie_1),Ae_2,A(ie_2)\bigr)
 =
 \bigl(e_1,\tau_2e_1,e_2,ie_2\bigr)
 \begin{pmatrix}
  1&1&-1&-2\\
  0&2&1&-1\\
  -1&0&1&1\\
  0&-3&-1&1
 \end{pmatrix}.
\]
The integral matrix on the right has determinant one.  Thus $A$ carries the
source period lattice bijectively onto the target period lattice and induces
a biholomorphism
\[
 \sigma:E_1\times E_3\xrightarrow{\sim}E_2\times E_3.
\]
Its coefficients belong to the fixed definable structure by the preceding
choice.  After permuting Cartesian factors,
\[
 \sigma\times\operatorname{id}_{H_\zeta\times H_\zeta}
 :
 (E_1\times H_\zeta)\times(E_3\times H_\zeta)
 \xrightarrow{\sim}
 (E_2\times H_\zeta)\times(E_3\times H_\zeta)
\]
is therefore a definable biholomorphism.  Multiplication in
$R_{\mathrm{an}}$ is Cartesian product, so this isomorphism gives the stated
relation.
\end{proof}

It remains to show that both factors are nonzero.  For this we use the analytic Bittner presentation to extend the compact Albanese torus to the scissors ring.

\subsection{The compact Albanese realization}

Let $\mathsf{CT}$ be the commutative monoid of isomorphism classes of compact complex tori under Cartesian product, and write
\[
 \mathbb Z[\mathsf{CT}]
 =\bigoplus_{[A]\in\mathsf{CT}}\mathbb Z\,\mathbf a_A
\]
for its monoid ring.  For a pointed connected compact complex manifold $(M,m_0)$, let $\Alb_{\mathrm c}(M)$ denote Blanchard's universal compact Albanese torus \cite[\S I.2, pp.~161--163, especially p.~163]{Blanchard1956}.  It is characterized by a based holomorphic map
\[
 \alpha_M:(M,m_0)\longrightarrow(\Alb_{\mathrm c}(M),0)
\]
such that composition with $\alpha_M$ gives a bijection
\[
 \Hom_{\mathrm{gp}}(\Alb_{\mathrm c}(M),T)
 \xrightarrow{\ \sim\ }
 \{f:M\to T\text{ holomorphic}:f(m_0)=0\}
\]
for every compact complex torus $T$.  A change of base point translates the universal map and leaves the torus unchanged up to a unique isomorphism.  For a non-K\"ahler manifold this universal property defines the compact Albanese torus without requiring the original period group to be discrete or a full lattice.

For a possibly disconnected smooth compact manifold, set
\[
 \Alb_{\mathrm c,\Sigma}(M)
 =\sum_{C\in\pi_0(M)}\mathbf a_{\Alb_{\mathrm c}(C)}.
\]

\begin{theorem}[Compact Albanese realization]
\label{thm:albanese-realization}
There is a unique unital ring homomorphism
\[
 \boxed{
 \chi_{\mathrm{Alb}}:
 R_{\mathrm{an}}\longrightarrow\mathbb Z[\mathsf{CT}]
 }
\]
such that
\[
 \chi_{\mathrm{Alb}}([M])=\Alb_{\mathrm c,\Sigma}(M)
\]
for every smooth compact complex manifold $M$.
\end{theorem}

\begin{proof}
Split additivity holds by definition, and the zero-dimensional torus
represents the unit.  To check products we may therefore assume that
$M$ and $N$ are connected.  Choose base points $m_0,n_0$.  From a
based holomorphic map $f:M\times N\to T$ to a compact complex torus
subtract the two maps $(m,n)\mapsto f(m,n_0)$ and
$(m,n)\mapsto f(m_0,n)$.  The resulting map $g$ vanishes on both slices.  Every invariant holomorphic one-form $\eta$ on $T$ has
\[
 g^*\eta=\operatorname{pr}_M^*\eta_M+
          \operatorname{pr}_N^*\eta_N,
\]
because the holomorphic one-forms on a product split in this way.  Restriction to the two slices gives $\eta_M=\eta_N=0$.  Invariant one-forms span the cotangent space of $T$ at every point, so $dg=0$.  The product $M\times N$ is connected and $g$ vanishes on each slice, so $g=0$.  Thus every based map $M\times N\to T$ is the sum of its two restrictions, and Blanchard's universal property gives
\[
 \Alb_{\mathrm c}(M\times N)
 \cong
 \Alb_{\mathrm c}(M)\times\Alb_{\mathrm c}(N).
\]
Thus the assignment is multiplicative.

Let $Y\subset M$ be a smooth centre, let $\widetilde M=\Bl_YM$, and let $E_Y=\mathbf P(N_{Y/M})$.  Every holomorphic map from a projective space to a compact complex torus is constant, since invariant one-forms span the cotangent bundle of the torus and their pullbacks vanish.  Every map $\widetilde M\to A$ to a compact torus is therefore constant on the fibres of the blow-down and descends uniquely to $M$.  Likewise, every map $E_Y\to A$ descends uniquely to $Y$.  Hence
\[
 \Alb_{\mathrm c}(\widetilde M)\cong\Alb_{\mathrm c}(M),
 \qquad
 \Alb_{\mathrm c}(E_Y)\cong\Alb_{\mathrm c}(Y)
\]
componentwise.  Analytic Stein factorization gives descent along the blow-down because $M$ is normal and the fibres are connected.  For $E_Y\to Y$ one can check descent in a local trivialization of the projective bundle.  The compact invariant satisfies the primary blow-up relation, so Theorem~\ref{thm:universal-realization} extends it uniquely to $R_{\mathrm{an}}$.
\end{proof}

\begin{lemma}[The Hopf factor has trivial Albanese]
\label{lem:hopf-trivial-albanese}
For the scalar Hopf surface,
\[
 \Alb_{\mathrm c}(H_\zeta)=0.
\]
\end{lemma}

\begin{proof}
A holomorphic one-form on $H_\zeta$ lifts to
\[
 \omega=f_1(z)\,dz_1+f_2(z)\,dz_2
\]
on $\mathbb C^2\setminus\{0\}$.  Hartogs extension makes the functions $f_j$ entire.  Invariance under $z\mapsto\zeta z$ gives
\[
 \zeta f_j(\zeta z)=f_j(z).
\]
A homogeneous coefficient of degree $k$ would satisfy $\zeta^{k+1}=1$, which is impossible for $0<|\zeta|<1$.  Thus $H^0(H_\zeta,\Omega^1)=0$.  Invariant one-forms span the cotangent bundle of every compact complex torus.  A holomorphic map from $H_\zeta$ to such a torus therefore has zero differential and is constant.  The universal compact Albanese torus is zero.
\end{proof}

\begin{theorem}[Absolute non-K\"ahler LVM zero divisor]
\label{thm:absolute-lvm-zero-divisor}
The two factors in Theorem~\ref{thm:shioda-lvm-product} are nonzero:
\[
 \boxed{
 a_{\mathrm{Sh}}\ne0,
 \qquad
 b_{\mathrm{Sh}}\ne0,
 \qquad
 a_{\mathrm{Sh}}b_{\mathrm{Sh}}=0.
 }
\]
In particular, $R_{\mathrm{an}}$ is not an integral domain.
\end{theorem}

\begin{proof}
Lemma~\ref{lem:hopf-trivial-albanese} and the product property give
\[
 \Alb_{\mathrm c}(X_i)\cong E_i.
\]
Therefore
\[
 \chi_{\mathrm{Alb}}(a_{\mathrm{Sh}})
 =\mathbf a_{E_3}\ne0,
\]
and
\[
 \chi_{\mathrm{Alb}}(b_{\mathrm{Sh}})
 =\mathbf a_{E_1}-\mathbf a_{E_2}\ne0.
\]
The symbols $\mathbf a_{E_1}$ and $\mathbf a_{E_2}$ are distinct additive basis elements of the monoid ring.  Theorem~\ref{thm:shioda-lvm-product} supplies the vanishing product.
\end{proof}

Shioda's cancellation remains visible in the target as
\[
 \mathbf a_{E_1}\mathbf a_{E_3}
 =\mathbf a_{E_2}\mathbf a_{E_3}.
\]
Thus the monoid of compact complex tori fails cancellation, while the additive group of its monoid ring is free on their isomorphism classes.

\begin{corollary}[Compactly extendable bundle quotients]
\label{cor:shioda-bundle-quotients}
The images of $a_{\mathrm{Sh}}$ and $b_{\mathrm{Sh}}$ remain nonzero zero-divisor factors in the frontier-compactly extendable vector- and projective-bundle quotients.
\end{corollary}

\begin{proof}
The Albanese realization sends $\mathbb L$ to zero and sends a compact projective bundle to the Albanese class of its base.  It therefore kills both compact defect classes
\eqref{eq:compact-vector-defect} and~\eqref{eq:compact-projective-defect}
of Section~\ref{sec:bundle-defects}.  By
Proposition~\ref{prop:compact-avatars-extendable} it descends to both
quotients, where it still distinguishes the two factors from zero.
Their product remains zero in any quotient.
\end{proof}

The product equality descends modulo either full bundle-defect ideal
$I$.  Proposition~\ref{prop:maximal-residual-presentations} tests survival
modulo $I+(\mathbb L)$.  Survival there suffices for nonvanishing
modulo $I$ alone.

The common barcode of the elliptic curves gives
\[
 \mu_{\mathrm{bar}}(b_{\mathrm{Sh}})=0.
\]

\section{The scalar Hopf bicomplex}
\label{sec:scalar-hopf-bicomplex}

We now fix the elliptic fibre $E_\alpha=\mathbb C^*/\alpha^{\mathbb Z}$.
The Hopf fibration and the product $E_\alpha\times\mathbf P^1$ have this
same fibre over every point of $\mathbf P^1$.  We compare their total spaces
by computing the two barcodes.

The standard metric on $H_\alpha$ is Vaisman
\cite[Example~5.1]{StelzigWilsonVaisman}.  Write $a=\theta^{1,0}$ and
$b=\theta^{0,1}$ for the components of its Lee form.  For the transverse
K\"ahler form $\omega_0=d^c\theta$ put $c=\tfrac i2\omega_0$.  Then
\[
 \partial a=\bar\partial b=0,\qquad
 \partial b=c=-\bar\partial a,\qquad
 \partial c=\bar\partial c=0.
\]
The transverse complex dimension is one, so $c^2=0$.  Conjugation
interchanges $a,b$ and sends $c$ to $-c$.

\begin{theorem}[Finite Hopf bicomplex]
\label{thm:finite-hopf-bicomplex}
The inclusion $\mathcal K_H=\mathbb C[c]/(c^2)\otimes\Lambda(a,b)
\hookrightarrow\mathcal A^{\bullet,\bullet}(H_\alpha)$ is an
$E_1$-equivalence for both Fr\"olicher sequences.
\end{theorem}
\begin{proof}
The canonical foliation has quotient $\mathbf P^1$, so the basic
harmonic forms are spanned by $1$ and $\omega_0$.  The Vaisman
comparison gives the Dolbeault isomorphism
\cite[Proposition~5.2 and Theorem~5.3]{StelzigWilsonVaisman}.
Conjugation preserves $\mathcal K_H$ and gives the horizontal isomorphism.
\end{proof}

\begin{proposition}[Oriented Hopf zigzags]
\label{prop:oriented-hopf-zigzags}
The identities above and the Leibniz rule give the four nonzero arrows
\[
 L^-:\quad b\xrightarrow{\partial}c\xleftarrow{\bar\partial}-a,
 \qquad
 L^+:\quad ac\xleftarrow{\partial}-ab\xrightarrow{\bar\partial}bc.
\]
The sink $c$ and the source $-ab$ both have bidegree $(1,1)$.  The
remaining basis elements $1,abc$ span $D_{0,0},D_{2,2}$.
\end{proposition}

\begin{corollary}[Cohomological readout]
\label{cor:hopf-cohomological-readout}
Vertical cohomology has one class in each of $(0,0),(0,1),(2,1),(2,2)$,
so $\operatorname{Dol}_{H_\alpha}=(1+v)(1+u^2v)$.  The four summands
give Betti numbers $(1,1,0,1,1)$ and total Bott--Chern dimension five.
Both Fr\"olicher sequences degenerate at $E_1$ since no even zigzag occurs.
\end{corollary}

\subsection{The trivial elliptic bundle}

Write $T_\alpha=E_\alpha\times\mathbf P^1$.  On $E_\alpha$ take a nonzero
invariant $(1,0)$-form $x$ and its conjugate $y=\bar x$, and on
$\mathbf P^1$ take a Fubini--Study form $q$.

\begin{theorem}[Finite product bicomplex]
\label{thm:finite-trivial-bundle-bicomplex}
By Dolbeault K\"unneth and conjugation, the external wedge map from
$\Lambda(x,y)\otimes\mathbb C[q]/(q^2)$ with zero differentials is an
$E_1$-equivalence to the forms on $T_\alpha$.  Its eight basis elements
give dots, with both $xy$ and $q$ in bidegree $(1,1)$.  Hence
$\operatorname{Dol}_{T_\alpha}=(1+u)(1+v)(1+uv)$.
\end{theorem}

\begin{proposition}[The Hopf difference class]
\label{prop:hopf-difference-class}
Subtracting the four Hopf summands gives
\[
 \begin{aligned}
 \Xi_\alpha
  &=[\mathcal A_{T_\alpha}]_1-[\mathcal A_{H_\alpha}]_1\\
  &=[D_{1,0}]+[D_{0,1}]+2[D_{1,1}]+[D_{2,1}]+[D_{1,2}]-[L^-]-[L^+].
 \end{aligned}
\]
Both odd coefficients are $-1$, so $\Xi_\alpha$ is nonzero and has no
effective representative.  The unsigned Dolbeault polynomials satisfy
$\operatorname{Dol}_{T_\alpha}-\operatorname{Dol}_{H_\alpha}=u(1+v)^2$.
\end{proposition}

Thus the Dolbeault polynomial alone detects $\Xi_\alpha\ne0$.  In
Proposition~\ref{prop:primitive-hopf-certificate} we will also use
the coefficient of $L^-$ in $\Xi_\alpha$.
In the Hopf model, representatives of a Bott--Chern basis are
$1,c,ac,bc,abc$, and representatives of an Aeppli basis are
$1,a,b,ab,abc$.

\section{The relative Hopf zero divisor}
\label{sec:relative-hopf-zero-divisor}

The barcode difference $\Xi_\alpha$ of Proposition~\ref{prop:hopf-difference-class} distinguishes the two total spaces.  We now retain their maps to $\mathbf P^1$, over which the Hopf surface is a torsor under the trivial elliptic bundle.

Put
\[
 B=\mathbf P^1,
 \qquad
 R(B)=K_0^{\mathrm{sc}}(\mathsf{AC}_{\mathcal R}/B).
\]
Projectivization gives
\[
 \pi_\alpha:H_\alpha\longrightarrow B,
 \qquad
 [(z_0,z_1)]\longmapsto[z_0:z_1].
\]
Each fibre is $E_\alpha$, and fibrewise multiplication makes $H_\alpha$ a principal torsor under the constant group object
\[
 J_\alpha=E_\alpha\times B\longrightarrow B.
\]
Write
\[
 h_\alpha=[H_\alpha\xrightarrow{\pi_\alpha}B],
 \qquad
 \vartheta_\alpha=[J_\alpha\to B],
 \qquad
 \Delta_\alpha=\vartheta_\alpha-h_\alpha.
\]
Pull the torsor back to its own total space $H_\alpha$.  The diagonal is a section of the pullback, so the torsor is trivial there.  Its trivialization identifies
\[
 H_\alpha\times_BJ_\alpha
 \quad\text{and}\quad
 H_\alpha\times_BH_\alpha.
\]
For points in the same fibre, let $d(x,y)\in E_\alpha$ be the unique element satisfying $y=x\cdot d(x,y)$.

\begin{theorem}[The scalar torsor square]
\label{thm:scalar-torsor-square}
The map
\[
 \Theta_\alpha:
 H_\alpha\times_BJ_\alpha
 \longrightarrow
 H_\alpha\times_BH_\alpha,
 \qquad
 (x,e)\longmapsto(x,x\cdot e),
\]
is a definable biholomorphism over $B$, with inverse
\[
 (x,y)\longmapsto(x,d(x,y)).
\]
Consequently,
\[
 h_\alpha^2=\vartheta_\alpha h_\alpha
\]
and
\[
 \boxed{
 h_\alpha\Delta_\alpha=0
 \quad\text{in }R(B).
 }
\]
\end{theorem}

\begin{proof}
On every torsor trivialization the map is
\[
 (s,g,e)\longmapsto(s,g,ge),
\]
with inverse $(s,g_1,g_2)\mapsto(s,g_1,g_1^{-1}g_2)$.  These local formulas are invariant under a change of equivariant trivialization, so they glue to definable holomorphic maps.  Their composites are the identity.  Multiplication in $R(B)$ is reduced fibre product over $B$, and the displayed biholomorphism gives the two class identities.
\end{proof}

We have proved $h_\alpha\Delta_\alpha=0$ over $B$.  To show that neither factor is zero, we use the additive map
\[
 \mathfrak b_B
 =
 \mu_{\mathrm{bar}}\circ\operatorname{For}_B:
 (R(B),+)\longrightarrow(R_1^+,+),
\]
which forgets the map to $B$ and takes the barcode of the total space.

\begin{theorem}[Relative Hopf zero divisor]
\label{thm:relative-hopf-zero-divisor}
In $R(B)$,
\[
 \boxed{
 h_\alpha\ne0,
 \qquad
 \Delta_\alpha\ne0,
 \qquad
 h_\alpha\Delta_\alpha=0.
 }
\]
Their images under $\mathfrak b_B$ are
\[
 \mathfrak b_B(h_\alpha)
 =D_{0,0}+L^-+L^++D_{2,2},
\]
and
\[
 \boxed{
 \begin{aligned}
 \mathfrak b_B(\Delta_\alpha)
 ={}&D_{1,0}+D_{0,1}+2D_{1,1}+D_{2,1}+D_{1,2}\\
 &-L^--L^+.
 \end{aligned}
 }
\]
\end{theorem}

\begin{proof}
Additive forgetting sends $h_\alpha$ to $[H_\alpha]$ and $\Delta_\alpha$ to $[T_\alpha]-[H_\alpha]$.  Proposition~\ref{prop:oriented-hopf-zigzags} and Proposition~\ref{prop:hopf-difference-class} give the two displayed barcode values.  Each value has a nonzero zigzag coefficient.  Theorem~\ref{thm:scalar-torsor-square} gives the vanishing product in the relative ring.
\end{proof}

Two coefficients suffice to recover the two factors in any integral
linear combination of them.  Let
\[
 \epsilon_{00},\epsilon_-:R_1^+\longrightarrow\mathbb Z
\]
extract the coefficients of $D_{0,0}$ and $L^-$, and put
\[
 \Psi_B=(\epsilon_{00},\epsilon_-)\circ\mathfrak b_B.
\]

\begin{proposition}[A rank-two direct summand]
\label{prop:primitive-hopf-certificate}
One has
\[
 \Psi_B(h_\alpha)=(1,1),
 \qquad
 \Psi_B(\Delta_\alpha)=(0,-1).
\]
Hence
\[
 \mathbb Zh_\alpha\oplus\mathbb Z\Delta_\alpha
 \subseteq R(B)
\]
is a primitive rank-two direct summand of the underlying abelian group.
\end{proposition}

\begin{proof}
The determinant of the two column vectors is $-1$.  The homomorphism
\[
 s:\mathbb Z^2\longrightarrow R(B),
 \qquad
 s(r,s)=rh_\alpha+(r-s)\Delta_\alpha,
\]
satisfies $\Psi_B\circ s=\operatorname{id}_{\mathbb Z^2}$.
\end{proof}

The defect is invisible on every individual fibre.  For a definable point $i_s:\{s\}\to B$,
\[
 i_s^*h_\alpha=[E_\alpha],
 \qquad
 i_s^*\vartheta_\alpha=[E_\alpha],
\]
so
\[
 \boxed{i_s^*\Delta_\alpha=0.}
\]
The product remains zero in every quotient of $R(B)$.  To decide
whether either factor vanishes on imposing all vector- or
projective-bundle relations, one must also account for the additional
defects discussed in Section~\ref{sec:bundle-defects}.

Forgetting the maps to $B$ preserves addition.  To see what it does to multiplication, take the unsigned Dolbeault polynomial of the product of the two forgotten classes.  It is
\[
 \operatorname{Dol}_{H_\alpha}(u,v)
 \bigl(
 \operatorname{Dol}_{T_\alpha}(u,v)
 -\operatorname{Dol}_{H_\alpha}(u,v)
 \bigr)
 =u(1+v)^3(1+u^2v),
\]
which is nonzero.  Thus additive forgetting carries the two factors to nonzero absolute classes whose product does not vanish.

\section{Torsors and logarithmic transforms}
\label{sec:torsors-log-transforms}

The product identity for the Hopf torsor used only its division map.  For two torsors under the same commutative group object, subtracting the two identities gives the factorization in Theorem~\ref{thm:two-torsor-factorization}.

Let $S\in\mathsf{AC}_{\mathcal R}$ be separated and put
\[
 R(S)=K_0^{\mathrm{sc}}(\mathsf{AC}_{\mathcal R}/S).
\]
Let $J\to S$ be a definable holomorphic commutative group object, with multiplication, identity, and inverse defined in the reduced slice category.

\begin{definition}
\label{def:principal-definable-torsor}
A principal right $J$-torsor is a surjective object $\pi_X:X\to S$ with a definable holomorphic right action
\[
 X\times_SJ\longrightarrow X
\]
which is free and transitive on every fibre and admits a finite definable analytic cover $S=\bigcup_iU_i$ with equivariant definable biholomorphisms
\[
 X|_{U_i}\xrightarrow{\sim}J|_{U_i}.
\]
\end{definition}

For two points in one fibre, freeness and transitivity determine their quotient in the group.

\begin{lemma}[Division map]
\label{lem:torsor-division-map}
A principal $J$-torsor $X\to S$ carries a unique definable holomorphic map
\[
 d_X:X\times_SX\longrightarrow J
\]
satisfying
\[
 x_2=x_1\cdot d_X(x_1,x_2).
\]
\end{lemma}

\begin{proof}
On a trivializing domain write $x_1=(s,g_1)$ and $x_2=(s,g_2)$.  Then
\[
 d_X(x_1,x_2)=g_1^{-1}g_2.
\]
A change of equivariant trivialization multiplies $g_1$ and $g_2$ on the left by the same section of $J$, leaving $g_1^{-1}g_2$ unchanged even for a noncommutative group.  The local formulas thus glue to a definable holomorphic map on the finite torsor atlas.
\end{proof}

\begin{theorem}[The torsor square]
\label{thm:general-torsor-square}
For a principal $J$-torsor $X\to S$, the map
\[
 \Theta_X:X\times_SJ\longrightarrow X\times_SX,
 \qquad
 (x,g)\longmapsto(x,x\cdot g),
\]
is a definable biholomorphism over $S$.  If
\[
 x=[X\to S],
 \qquad
 j=[J\to S],
\]
then
\[
 \boxed{x^2=jx.}
\]
For the complementary torsor class
\[
 \Delta_X=j-x,
\]
one has
\[
 \boxed{
 x\Delta_X=0,
 \qquad
 \Delta_X^2=j\Delta_X.
 }
\]
\end{theorem}

\begin{proof}
Lemma~\ref{lem:torsor-division-map} gives the inverse
\[
 (x_1,x_2)\longmapsto(x_1,d_X(x_1,x_2)).
\]
The class identity follows from relative multiplication.  The identities for $\Delta_X$ follow by expansion using $x^2=jx$.
\end{proof}

The construction commutes with equivariant morphisms and with arbitrary definable base change.  If $f:T\to S$, then $f^*X\to T$ is a principal $f^*J$-torsor and
\[
 f^*(x^2-jx)=0
\]
in $R(T)$.

Two torsors under the same commutative group object give a symmetric factorization.

\begin{theorem}[Two-torsor factorization]
\label{thm:two-torsor-factorization}
Let $X,Y\to S$ be principal definable holomorphic torsors under one commutative group object $J\to S$.  Write
\[
 x=[X\to S],
 \qquad
 y=[Y\to S],
 \qquad
 j=[J\to S].
\]
Then
\[
 \boxed{
 (x-y)(x+y-j)=0
 \quad\text{in }R(S).
 }
\]
If $S$ has a definable point and $x-y\ne0$, both factors are nonzero.
\end{theorem}

\begin{proof}
Theorem~\ref{thm:general-torsor-square} gives
\[
 x^2=jx,
 \qquad
 y^2=jy.
\]
Therefore
\[
 (x-y)(x+y-j)
 =x^2-y^2-jx+jy
 =0.
\]
Let $s:\operatorname{pt}\to S$ be definable.  Every torsor fibre is isomorphic to $J_s$, so
\[
 s^*x=s^*y=s^*j=[J_s].
\]
It follows that
\[
 s^*(x+y-j)=[J_s].
\]
The identity section gives a point of $J_s$, so $[J_s]\ne0$ by Theorem~\ref{thm:barcode-top-corner}.  Hence $x+y-j\ne0$, and $x-y\ne0$ by hypothesis.
\end{proof}

For a single torsor, the same point argument gives $x\ne0$.  A nonzero class $\Delta_X=j-x$ therefore produces a genuine zero-divisor factorization
\[
 x\Delta_X=0.
\]
A definable holomorphic section identifies $X$ with $J$ over $S$ and hence gives $\Delta_X=0$.  Equality of the two scissors classes alone does not provide a section.

\subsection{Cocycles and principal logarithmic transforms}

Choose a common finite definable analytic cover $S=\bigcup_iU_i$ trivializing two $J$-torsors $X$ and $Y$.  Their transition functions are cocycles
\[
 g_{ij},h_{ij}:U_i\cap U_j\longrightarrow J.
\]
Commutativity of $J$ makes
\[
 \lambda_{ij}=h_{ij}g_{ij}^{-1}
\]
a $J$-valued one-cocycle.  Its cohomology class is the torsor-theoretic difference between $Y$ and $X$.

\begin{definition}
\label{def:principal-log-transform}
Let $X\to S$ be a principal definable holomorphic $J$-torsor.
A \emph{principal torsor-preserving logarithmic transform} with
Jacobian $J$ replaces $X$ by another such torsor $Y\to S$ with
transition functions
\[
 h_{ij}=\lambda_{ij}g_{ij}
\]
for a finite definable analytic $J$-valued cocycle $\lambda$.  Both torsors have the same base and group object.  As throughout
the relative construction, fibre products are taken with reduction.
\end{definition}

\begin{theorem}[Logarithmic-transform relation]
\label{thm:log-transform-relation}
For a principal torsor-preserving logarithmic transform $X\rightsquigarrow Y$,
\[
 \boxed{
 ([X]-[Y])([X]+[Y]-[J])=0
 }
\]
in $R(S)$.  If $S$ has a definable point and $[X]-[Y]\ne0$, this is a genuine zero-divisor factorization.
\end{theorem}

\begin{proof}
Both fibrations are principal torsors under the same commutative group object.  Apply Theorem~\ref{thm:two-torsor-factorization}.
\end{proof}

A coboundary gives an equivariant definable isomorphism $X\cong Y$ over $S$.  A nonzero cocycle class distinguishes $X$ and $Y$ as torsors.  To prove that the first factor in Theorem~\ref{thm:log-transform-relation} is nonzero, one must also distinguish their scissors classes.

For a smooth elliptic group fibration $J\to S$ these twists preserve
the Jacobian and the fibres have multiplicity one.  The theorem makes
no assertion about transforms creating multiple fibres, changing the
Jacobian or replacing the base by an orbifold \cite{NakayamaEllipticFibrations}.

\subsection{The scalar logarithmic class}

For the Hopf torsor the barcode already distinguishes its scissors class from that of the trivial bundle.  We can also determine its torsor cohomology class.  Choose $\ell_\alpha\in\mathbb C$ with $e^{\ell_\alpha}=\alpha$ and set
\[
 \Lambda_\alpha=2\pi i\mathbb Z+\ell_\alpha\mathbb Z,
 \qquad
 E_\alpha\cong\mathbb C/\Lambda_\alpha.
\]
The Hopf torsor admits the analytic description
\[
 \boxed{
 H_\alpha
 \cong
 \mathcal O_{\mathbf P^1}(-1)^\times/\alpha^{\mathbb Z}
 }
\]
over $\mathbf P^1$.  A finite collection of relatively compact affine discs and tautological frames gives a definable analytic torsor atlas.  The global quotient description is used to compute its analytic class.

Let $\mathcal E_\alpha$ be the sheaf of holomorphic maps to $E_\alpha$.  The uniformization sequence
\[
 0\longrightarrow\Lambda_\alpha
 \longrightarrow\mathcal O_{\mathbf P^1}
 \longrightarrow\mathcal E_\alpha
 \longrightarrow0
\]
and the vanishings
\[
 H^1(\mathbf P^1,\mathcal O)=0,
 \qquad
 H^2(\mathbf P^1,\mathcal O)=0
\]
give
\[
 H^1(\mathbf P^1,\mathcal E_\alpha)
 \cong
 H^2(\mathbf P^1,\Lambda_\alpha)
 \cong
 \Lambda_\alpha.
\]

\begin{proposition}[Primitive Hopf torsor class]
\label{prop:primitive-hopf-torsor-class}
Up to the orientation convention, the class of the Hopf torsor is
\[
 \boxed{
 c(H_\alpha)=\pm2\pi i\in\Lambda_\alpha.
 }
\]
It is primitive in the first lattice direction.  In particular, the torsor has no holomorphic section.
\end{proposition}

\begin{proof}
The torsor is induced from the principal $\mathbb C^*$-bundle $\mathcal O(-1)^\times$ through the homomorphism
\[
 \mathbb C^*\longrightarrow\mathbb C^*/\alpha^{\mathbb Z}.
\]
The generator of $\pi_1(\mathbb C^*)$ maps to $2\pi i\in\Lambda_\alpha$, and $c_1(\mathcal O(-1))$ is a generator up to sign.  A holomorphic section would trivialize the torsor and make this class zero.
\end{proof}

On the overlap of the standard affine charts, the analytic transition is represented by
\[
 z\longmapsto[z]\in\mathbb C^*/\alpha^{\mathbb Z}.
\]
On a simply connected sector a branch of the logarithm represents it as $[\log z]_{\Lambda_\alpha}$.  The difference between two branches lies in $2\pi i\mathbb Z$.  The finite atlas supplies definability, and the logarithmic expression computes the primitive analytic class.

The primitive lattice class rules out a holomorphic section.  The odd zigzags in Theorem~\ref{thm:relative-hopf-zero-divisor} give the stronger conclusion that the Hopf torsor and the trivial bundle have distinct relative scissors classes, although their restrictions to every point coincide.

\part{Extensions and open problems}

\section{The order-five class}
\label{sec:order-five-class}

The Hopf example depends on taking products over a base.  We return to
Cartesian products.  The two punctured line bundles below become
isomorphic on taking their products with $\mathbb C^*$.  Do they
already have the same scissors class?

Let $B$ be a very
general nonalgebraic complex two-torus with
$\operatorname{End}(B)=\mathbb Z$, and choose $M\in\operatorname{Pic}^0(B)$
of exact order five.  For $j\in\mathbb Z/5$, set
$P_j=(M^j)^\times$, the complement of the zero section in $M^j$, and let
$Q_j=\mathbf P_B(\mathcal O_B\oplus M^j)$ be its projective completion.

\begin{proposition}[The order-five class]
\label{prop:order-five-class}
In $R_{\mathrm{an}}$, the class $\beta=[P_1]-[P_2]=[Q_1]-[Q_2]$ satisfies
\[
 (\mathbb L-1)\beta=0,\qquad
 \beta\in I_{\mathrm{vb}}\cap I_{\mathrm{pb}},\qquad
 \mu_{\mathrm{bar}}(\beta)=0 .
\]
\end{proposition}

\begin{proof}
Removing the two distinguished sections gives $[Q_j]=[P_j]+2[B]$.
To compare $P_1$ with $P_2$, we would like to square the fibre
coordinate of $M$.  On a single copy of $\mathbb C^*$ the squaring
map has degree two.  With a second coordinate we can instead use
\[
 (z,w)\longmapsto(z^2w,z^5w^3).
\]
Its exponent matrix has determinant $6-5=1$, so this is an automorphism
of $(\mathbb C^*)^2$.  It carries the transition functions of
$(M,\mathcal O_B)$ to those of $(M^2,M^5)$.  A trivialization of $M^5$ therefore identifies
$P_1\times\mathbb C^*$ with $P_2\times\mathbb C^*$, which proves
the annihilation.  Removing the zero section in each line bundle gives
$\beta=\nu(M)-\nu(M^2)$, and the projective completions give
$\beta=\delta(\mathcal O_B\oplus M)-\delta(\mathcal O_B\oplus M^2)$.
The compact projective-bundle formula sends both $[Q_j]$ to
$(1+\tau)\mu_{\mathrm{bar}}([B])$.
\end{proof}

Whether $\beta\ne0$ in $R_{\mathrm{an}}$ remains open.

\section{Bott--Chern/Aeppli Frobenius forms}
\label{sec:bc-a-frobenius}

On a smooth compact manifold the barcode gives the dimensions of
Bott--Chern and Aeppli cohomology.
Can we retain their integration pairing as well?  We examine one
natural construction.
For a connected compact complex $n$-fold $X$, integration pairs
$H_{BC}^{p,q}(X)$ perfectly with $H_A^{n-p,n-q}(X)$
\cite{SchweitzerBottChernDuality}. Wedge product makes Aeppli cohomology a
module over Bott--Chern cohomology.  On the square-zero extension
$\mathfrak F_{BA}(X)=H_{BC}^{\bullet,\bullet}(X)\ltimes
\varepsilon H_A^{\bullet,\bullet}(X)$, with $\varepsilon$ of bidegree
$(0,0)$, take as trace the integral of the top Aeppli component.
The two summands are isotropic and their cross-pairing is perfect.
Thus the graded Frobenius pairing is hyperbolic.

At a point the algebra is $\mathbb C[\varepsilon]/(\varepsilon^2)$,
of dimension two, so the construction already fails to preserve the
tensor unit.  For a scalar Hopf surface $H_\alpha$,
Theorem~\ref{thm:scalar-hopf-barcode} gives two dots and the zigzags
$L^-=S_1^{0,0}$ and $L^+=S_3^{2,2}$.  Each sink contributes one
Bott--Chern class, giving $2+1+2=5$ in all.  In the square, products
of two dots contribute $4$ and products with exactly one dot contribute
$2\cdot2(1+2)=12$.  The tensor rule for odd zigzags adds the three
indices \cite[Proposition~16]{Stelzig2019}.  Thus the two squares
give $S_2^{0,0}$ and $S_6^{4,4}$, with two and three sinks respectively,
and each mixed product gives $D_{2,2}$.  The Bott--Chern dimension of
$H_\alpha\times H_\alpha$ is $4+12+2+3+1+1=23$.  Duality doubles
these dimensions, giving $46$ on the product against $10^2$ for the
tensor square.

No additive map from the compact blow-up group to the split Grothendieck
group of finite-dimensional complex Frobenius algebras under direct
product can send every smooth compact $X$ to $[\mathfrak F_{BA}(X)]$.
Indeed, forget the grading and trace and send
a finite-dimensional associative complex algebra $C$ to
$\sum_e z^{\dim_{\mathbb C}eC}$, where $e$ runs over its primitive
central idempotents.  Direct product joins the two lists of blocks,
so this polynomial is additive.  For $\operatorname{Bl}_p\mathbf P^2$,
$\{p\}$, $\mathbf P^2$ and $\mathbf P^1$ the projective space and
blow-up formulas give Frobenius algebras of dimensions $8,2,6,4$,
respectively.  Each is local since the kernel of projection onto
$H_{BC}^{0,0}=\mathbb C$ is nilpotent.  The compact blow-up relation
would therefore give $z^8+z^2=z^6+z^4$, a contradiction.
This obstruction uses the multiplication in the algebras and says
nothing about additivity of their underlying pairings.

\section{Zero divisors and the total quotient ring}
\label{sec:zero-divisor-ideality}

Is the sum of two zero divisors in $R=R_{\mathrm{an}}$ again a zero
divisor?  Here we include zero among the zero divisors.  Since every
multiple of a zero divisor is again one, the question is whether they
form an ideal.

Theorem~\ref{thm:absolute-lvm-zero-divisor} gives nonzero zero
divisors in $R$.  The torsor identities of
Sections~\ref{sec:relative-hopf-zero-divisor} and~\ref{sec:torsors-log-transforms}
belong to relative rings.  Forgetting the base preserves sums but
need not carry a fibre product to a Cartesian product.

\begin{theorem}[Zero divisors and locality]
\label{thm:zero-divisors-total-quotient}
For a nonzero commutative unital ring $A$, let $Z(A)$ be its zero divisors,
including zero, and $Q(A)=\operatorname{Reg}(A)^{-1}A$ its localization at
the regular elements.  Then $Z(A)$ is an ideal if and only if $Q(A)$ is
local.  Equivalently, the zero ideal of $A$ is primal.  In this case $Z(A)$
is prime.
\end{theorem}

\begin{proof}
The localization embeds $A$ in $Q(A)$.  A fraction with regular numerator
is invertible, while a nonzero annihilator of its numerator survives in the
localization.  Hence the nonunits of $Q(A)$ form
$\operatorname{Reg}(A)^{-1}Z(A)$, whose inverse image in $A$ is $Z(A)$.
A ring is local exactly when its nonunits form an ideal.  The complement
of $Z(A)$ is multiplicatively closed, which gives primality whenever
$Z(A)$ is an ideal.
\end{proof}

\begin{remark}[Open problem]
\label{rem:zero-divisors-open-problem}
For a fixed $\mathcal R\supseteq\mathbb R_{\mathrm{an}}$, is $Q(R)$ local?
\end{remark}

\begin{proposition}[Two tests for nonlocality]
\label{prop:beta-conditional-ideality}
If the order-five class $\beta$ of Proposition~\ref{prop:order-five-class}
is nonzero or $\mathbb L+\Theta_{\mathrm{an}}$ is regular, then $Z(R)$
fails to be an ideal.
\end{proposition}

\begin{proof}
Corollary~\ref{cor:theta-analytic-survival} gives
$\mathbb L\Theta_{\mathrm{an}}=0$ with both factors nonzero.  If
$\mathbb L+\Theta_{\mathrm{an}}$ is regular, it is a sum of zero divisors
outside $Z(R)$.  If $\beta\ne0$, the relation $(\mathbb L-1)\beta=0$
makes $1-\mathbb L$ a zero divisor, and
$\mathbb L+(1-\mathbb L)=1$.
\end{proof}

Both tests remain open.  In the second one we can describe exactly
what would make the sum a zero divisor.  Since
$\mathbb L\Theta_{\mathrm{an}}=0$, we have
\[
 \mathbb L+\Theta_{\mathrm{an}}\in Z(R)
 \quad\Longleftrightarrow\quad
 \operatorname{Ann}(\mathbb L)\cap
 \operatorname{Ann}(\Theta_{\mathrm{an}})\ne0.
\]
Indeed, if $0\ne r$ kills the sum, then
$\mathbb Lr=-\Theta_{\mathrm{an}}r$ is killed by both summands.
If this element is zero, $r$ itself is a common annihilator.  The
converse is immediate.

Applying the barcode to $\mathbb L\Theta_{\mathrm{an}}=0$ gives
$\tau\mu_{\mathrm{bar}}(\Theta_{\mathrm{an}})=0$.  Multiplication by
$\tau$ is injective, so $\mu_{\mathrm{bar}}(\Theta_{\mathrm{an}})=0$.
Thus the classes $\mathbb L$ and $\mathbb L+\Theta_{\mathrm{an}}$ have
the same barcode, $\tau$.  The first is a zero divisor.  Is the second
regular?

\appendix

\section{Definable analytic compactification}
\label{app:definable-analytic-compactification}

\subsection{Compact analytic data}

To compare compactifications of a fixed open object, we must place the
compact models and their modification maps in the given definable category.
For each comparison only finitely many spaces, subspaces and maps occur.

\begin{proposition}[Definability of finite compact analytic diagrams]
\label{prop:app-compact-diagrams}
Let $X_1,\ldots,X_m$ be compact complex analytic spaces.  Fix finitely many compact analytic subspaces of the $X_i$ and finitely many holomorphic maps among them.  The spaces admit finite $\mathbb R_{\mathrm{an}}$-definable analytic atlases for which every chosen subspace and map is definable.  Two such choices have a common finite definable refinement.  Consequently, every finite diagram produced from compact analytic spaces by resolution, principalization, blow-ups along smooth compact centres, and analytic weak factorization may be regarded as $\mathcal R$-definable for every $\mathcal R\supseteq\mathbb R_{\mathrm{an}}$.
\end{proposition}

\begin{proof}
Shrink finitely many local analytic embeddings to relatively compact charts
whose closures lie in larger charts. After rescaling, coordinate functions
of transition maps, the specified holomorphic maps and local defining
equations of the specified subspaces are restricted real-analytic.
Compactness gives a finite family of such restrictions. Include any fixed
atlas in the family before shrinking: its transitions to the refined charts
are definable by the same argument. Applying this simultaneously to two
choices gives a common refinement.
\end{proof}

\subsection{Closure and component pruning}

\begin{proposition}[Finite analytic closure]
\label{prop:app-finite-analytic-closure}
Let $D$ be a reduced closed definable analytic subspace of a reduced
definable analytic space $X$, and let $A_1,\ldots,A_m$ be reduced closed
definable analytic subspaces of $X\setminus D$. Their closures in $X$
carry canonical reduced closed definable analytic structures. Finite
unions, intersections, products and holomorphic definable inverse images
remain definable analytic after reduction.
\end{proposition}

\begin{proof}
In a local analytic embedding, apply the definable Remmert--Stein theorem
\cite[Theorem~4.4]{PeterzilStarchenko}. The topological closure is
definable, and uniqueness of the reduced structure on its support glues
the local extensions. The remaining operations are the usual analytic
operations followed by reduction.
\end{proof}

\begin{lemma}[Component pruning]
\label{lem:app-component-pruning}
If $Y$ is compact reduced definable analytic, $F\subseteq Y$ is reduced
closed analytic, and $Y^\circ$ is the union of the irreducible components of $Y$
not contained in $F$, then $Y\setminus F=Y^\circ\setminus(F\cap Y^\circ)$
is dense in each retained irreducible component.
\end{lemma}

\begin{proof}
A point outside $F$ lies on a component not contained in $F$.  On
each such component, $F$ cuts out a proper closed analytic subset,
whose complement is dense.
\end{proof}
Proposition~\ref{prop:basic-cuts} uses this observation to choose
compact witnesses for closed cuts.

\subsection{Smooth frontier decompositions}

\begin{proposition}[Compatible smooth refinement]
\label{prop:app-compatible-smooth-refinement}
Let $X\in\mathsf{AC}_{\mathcal R}$, and let $\mathcal F$ be a finite family of analytic-Zariski locally closed definable subspaces of $X$.  There is a finite smooth basic frontier stratification of $X$ compatible with every member of $\mathcal F$.  Two finite smooth basic frontier stratifications admit a common refinement of the same kind.
\end{proposition}

\begin{proof}
Fix a defining closed filtration $X_i$ with basic differences
$U_i=X_i\setminus X_{i-1}$. On each $U_i$, write every prescribed locally
closed analytic set as a closed analytic set minus a closed boundary.
Take their closures in $X_i$ across $X_{i-1}$ by
Theorem~\ref{thm:analytic-boundary-closure}. These closures and the
$X_i$ form a finite family of closed analytic sets in $X$.

Every closed definable analytic set in $X$ has finitely many
irreducible components, all definable.  Indeed, the local graph
criterion makes the regular locus definable in each chart
\cite[Fact~2.6(ii)--(iii)]{PeterzilStarchenko}.  The atlas is finite,
so o-minimality gives finitely many definable connected components of
the regular locus.  Their closures are the irreducible components.

Take the irreducible components of the closed sets above.  Adjoin the
irreducible components of their singular loci and of the intersections
of incomparable members, always with the reduced structure.  Repeat
until the family stabilizes.  Each new component has dimension strictly
smaller than each member used to produce it.  Descending induction on
dimension therefore gives a finite family $\mathcal Z$.  We include the
original closed sets and the indicated unions of components when
referring to this family.

For each irreducible $C\in\mathcal Z$, remove from its regular locus all
proper members of $\mathcal Z$ contained in $C$. The nonempty remainders
$S_C$ partition $X$: each point belongs to a minimal irreducible member
containing it, and two incomparable members intersect in a proper member
of the family. Each $S_C$ lies in one $U_i$ because the filtration belongs
to $\mathcal Z$. Inside $U_i$ we first take the closed cut $C\cap U_i$,
then remove a finite union of closed analytic subsets. Both cuts preserve
basicness by Proposition~\ref{prop:basic-cuts}.

Finally, $S_C$ is dense in $C$. If $S_E$ meets $C$, then $E\subseteq C$,
since otherwise $E\cap C$ was removed from $S_E$. This proves the
frontier condition and compatibility with the prescribed ambient sets and
boundaries. Taking the strata of several stratifications as the prescribed
family gives their common smooth basic frontier refinement.
\end{proof}

\begin{lemma}[Frontier peeling]
\label{lem:app-frontier-peeling}
Let $S$ be smooth and basic, and let
\[
S=\coprod_{i=1}^r T_i
\]
be a finite smooth basic frontier stratification.  Suppose $\gamma$ is an invariant of smooth basic objects satisfying additivity for smooth closed cuts.  Then
\[
\gamma(S)=\sum_{i=1}^r\gamma(T_i).
\]
\end{lemma}

\begin{proof}
A stratum with minimal closure is closed in $S$: a nonempty frontier
would contain a stratum with strictly smaller closure. Remove it by the
smooth-cut relation. The remaining open is smooth and basic, and induction
applies to its induced frontier stratification.
\end{proof}

\subsection{Graphs and finite common compactifications}

\begin{proposition}[Finite graph comparison]
\label{prop:app-finite-graph-comparison}
For finitely many compact witnesses $X_i$ of a fixed basic $U$, the
reduced closure of its multi-diagonal in $(\prod_i X_i)_{\mathrm{red}}$
is compact definable analytic. Each projection to $X_i$ is a proper
modification restricting to the identity over $U$.
\end{proposition}

\begin{lemma}[Extension from a dense open]
\label{lem:app-dense-open-extension}
Maps from a reduced analytic space to a separated analytic space that
agree on a componentwise-dense open agree everywhere.
\end{lemma}

\begin{proposition}[Local form of simultaneous compactification]
\label{prop:app-local-simultaneous-compactification}
Let $U$ be smooth and basic and let $Z\subset U$ be smooth, reduced, closed, analytic, and definable.  There is a good compactification $U=M\setminus D$ such that, near every point of $\overline Z$, holomorphic coordinates may be chosen with
\[
D=V(z_1\cdots z_s),
\qquad
\overline Z=V(z_{s+1},\ldots,z_{s+c}).
\]
The reduced total transform of $D\cup\overline Z$ under $\operatorname{Bl}_{\overline Z}M$ is an SNC divisor, and its complement is $U\setminus Z$.
\end{proposition}

Proposition~\ref{prop:app-finite-graph-comparison} is
Corollary~\ref{cor:finite-common-refinement}.  In
Lemma~\ref{lem:app-dense-open-extension} the equalizer is closed by
separatedness and contains a dense open, hence is the whole source
by reducedness.  For Proposition~\ref{prop:app-local-simultaneous-compactification},
split off components contained in $Z$ and use the coordinates obtained
by embedded resolution in Theorem~\ref{thm:simultaneous-compactification}.
In the blow-up chart indexed by $j$, $s<j\le s+c$, the exceptional
divisor is $z_j=0$ and the reduced boundary is $z_1\cdots z_s z_j=0$.
The blow-up is an isomorphism over $U\setminus Z$.

\subsection{Fixed-open factorization}
\label{app:fixed-open-factorization}

For each intermediate manifold $V$, let $p\colon V\to M$ be the projective
morphism to the corresponding endpoint in
\cite[Theorem~0.3.1(5)]{AKMW2002}, and put $D=M\setminus U$.  Since the
factorization is an isomorphism over $U$, the reduced complement of $U$
in $V$ is $(p^{-1}D)_{\mathrm{red}}$.  Clause~(6) gives normal crossings of
the centres with this inverse image.  Its simplicity follows from the
choice of models in the proof.

In the reduction to a projective morphism, the blow-ups from each endpoint
have centres meeting the boundary with normal crossings
\cite[\S5.4]{AKMW2002}.  Each boundary component has smooth strict transform, since its
intersection with the centre is locally a coordinate subspace.  In the
blow-up charts these transforms and the exceptional divisor meet as
coordinate hyperplanes.  In the factorization of the resulting
morphism, AKMW principalize the inverse image of the boundary on each
resolved model $W^{\mathrm{res}}_{\pm}$, making its reduced support SNC.
The sequences from these models to $W^{\mathrm{can}}_{\pm}$ again consist of
blow-ups with centres having normal crossings with the boundary
\cite[\S5.10]{AKMW2002}.  The same chart calculation applies on both
sides, including the sequence traversed in reverse.

For the toroidal map between $W^{\mathrm{can}}_{-}$ and
$W^{\mathrm{can}}_{+}$, AKMW include the inverse image of $D$ in the
toroidal divisor \cite[\S\S5.8--5.10]{AKMW2002}.  The preliminary blow-ups that make the analytic toroidal embeddings
strict start on the $W^{\mathrm{can}}_{\pm}$ sides, where the reduced
boundary is already SNC \cite[\S5.5]{AKMW2002}.  By clause~(6) their
centres have normal crossings with the successive inverse images of $D$,
so the same chart calculation applies.  The toroidal
factorization proceeds by nonsingular star subdivisions and their inverses
\cite[\S5.6]{AKMW2002}.  At each of these stages nonsingularity gives
coordinate hyperplanes and strictness ensures that distinct local branches
belong to distinct global components.  The Cartier divisor $p^*D$ is
supported on this toroidal boundary, so its reduced support is a union
of components and is SNC.  Bittner records this consequence of the construction
for algebraic varieties \cite[Theorem~2.1 and Remark~2.2]{Bittner2004}.

Here the two endpoints are compact.  A smooth space proper over a
noncompact base may itself be noncompact, so the argument need not
apply to it.  Appendix~\ref{app:rcf-condition} states the additional
hypotheses used in that case.

\section{\texorpdfstring{Relative constructions and Fujiki class $\mathcal C$}{Relative constructions and Fujiki class C}}
\label{app:relative-classC}

\subsection{\texorpdfstring{Class-$\mathcal C$ closure}{Class-C closure}}

Fujiki class $\mathcal C$ is closed under compact analytic subspaces,
finite products, compact modifications in either direction and surjective
meromorphic images; a space projective over a compact class-$\mathcal C$
space is again in class $\mathcal C$ \cite[\S1.1]{Fujiki1980}.

\begin{proposition}[Witness independence and compact detection]
\label{prop:app-classC-witness-detection}
If one compact witness of a fixed basic $U$ is in class $\mathcal C$,
every compact witness is. For compact reduced definable analytic $X$,
membership in $\mathsf{AC}^{\mathcal C}_{\mathcal R}$ is equivalent to
membership in $\mathcal C$.
\end{proposition}

\begin{proof}
The common graph modifies the class-$\mathcal C$ witness and surjects
onto the other witness. For compact $X$, the witness $X$ proves one
direction. In the other direction, the closures in $X$ of the basic
differences of a defining filtration are compact witnesses, hence in
class $\mathcal C$. They cover $X$, so each irreducible component lies
in one of them as a compact analytic subspace.
\end{proof}

\begin{proposition}[Internality of the compact operations]
\label{prop:app-classC-internality}
Let $U\in\mathsf{AZ}^{\mathcal C}_{\mathcal R}$ be smooth.  Every good compactification of $U$ has class-$\mathcal C$ ambient space.  Graph closures, common resolutions, simultaneous compactifications of smooth cuts, weak-factorization intermediates, smooth centres, exceptional divisors, strict transforms, total transforms, and all SNC intersections belong to class $\mathcal C$.
\end{proposition}

\begin{proof}
Use witness independence for the endpoints. Graph closures and
resolutions are compact modifications; blow-ups and weak-factorization
intermediates are projective over the appropriate compact spaces. Their
centres, transforms and SNC intersections are compact analytic subspaces.
\end{proof}

\subsection{Operations over a separated base}

\begin{proposition}[Base change and projection formula]
\label{prop:app-relative-formulas}
Postcomposition $f_!$ is additive and reduced base change $f^*$ is a
unital ring homomorphism. For a Cartesian base change of $f:S\to T$
along $g:T'\to T$ with projections $g':S'\to S$ and $f':S'\to T'$,
\[
  g^*f_!=f'_!g'^*,\qquad f_!(a\,f^*b)=f_!(a)\,b
  \quad(a\in R(S),\ b\in R(T)).
\]
\end{proposition}

\begin{proof}
Postcomposition preserves closed cuts.  Pullback preserves closed cuts,
the unit and fibre products.  On a generator $X\to S$ the first
formula identifies $(X\times_T T')_{\mathrm{red}}$ with
$(X\times_S S')_{\mathrm{red}}$ over $T'$.  For generators $X\to S$
and $Y\to T$, both sides of the second formula are represented by
$(X\times_T Y)_{\mathrm{red}}\to T$.
\end{proof}

\subsection{Completion of a map over a compact base}

Let $S$ be compact and separated, and let $u:U\to S$ be definable
holomorphic with $U$ smooth and basic. Take the graph closure in $(X\times S)_{\mathrm{red}}$ for a compact
witness $X$ of $U$. Resolve off $U$ and principalize the boundary.
Projection to $S$ gives a good compactification extending $u$.

\begin{proposition}[Comparison over the fixed base]
\label{prop:app-relative-comparison}
Two relative good compactifications $(M_i,D_i;p_i)$ of one fixed map
$u:U\to S$ admit a common smooth compact refinement over $S$. In the
fixed-open factorization of Theorem~\ref{thm:fixed-open-factorization}
each intermediate carries a unique map to $S$ extending $u$ and each
elementary arrow commutes with the maps to $S$.
\end{proposition}

\begin{proof}
Close the identity graph in $M_0\times M_1$. Its two maps to $S$ agree
on $U$, hence everywhere by Lemma~\ref{lem:app-dense-open-extension}.
Resolve without changing $U$. In the factorization constructed by
\cite[Theorem~0.3.1(5)]{AKMW2002}, early intermediates map projectively to
$M_0$ and late ones to $M_1$. Compose with $p_0$ or $p_1$.
Separatedness identifies the two composites wherever both are defined,
and gives commutativity on each elementary arrow by the same dense-open
argument. The centres are smooth as complex manifolds.
\end{proof}

\subsection{Transported compact multiplication}

For compact $S$, the multiplication on relative scissors is reduced
fibre product over $S$. Applying the inverse compact presentation of
Theorem~\ref{thm:relative-bittner} to this product gives the multiplication on
$\mathcal B_{\mathrm{an}}(S)$ even when that fibre product is singular.
The unit is $\kappa_{\mathcal B,S}(1_S)$, and pullback along a map
$g:T\to S$ of compact bases is $\kappa_{\mathcal B,T}\,g^*\,\beta_S$.

\subsection{The noncompact completion condition}
\label{app:rcf-condition}

For separated $S$, a proper pair over $S$ has smooth total space
proper over $S$ and finite reduced SNC boundary.  We work throughout
in $\mathsf{AC}_{\mathcal R}/S$, including all objects and arrows in
the following diagrams.  Condition $(\mathrm{RCF})_S$ has three parts.
\begin{enumerate}
\item Every map from a smooth basic source admits a completion by
a proper pair.
\item For every proper pair $(M,D)$, including $D=\varnothing$, a smooth
closed definable cut of $M\setminus D$ admits a simultaneous completion
over $S$ as in Theorem~\ref{thm:simultaneous-compactification}, including
the blow-up compactifying the complement.
\item Any two proper pairs completing the same map, even from a
nonbasic open, are joined over $S$ by finitely many blow-ups and
blow-downs fixing the common open, with SNC intermediate boundaries
and log-admissible centres.
\end{enumerate}

\begin{theorem}[Conditional proper-source presentation]
\label{thm:app-RCF}
Under $(\mathrm{RCF})_S$, the compact-base frontier and SNC formula gives
additive isomorphisms
\[
 R(S)\cong K_0^{\mathrm{sm}}(/S)\cong K_0^{\mathrm{gp,prop}}(/S)
        \cong\mathcal B_{\mathrm{an}}^{\mathrm{prop}}(S).
\]
The last two groups carry multiplication transported from $R(S)$.
\end{theorem}

\begin{proof}
The first isomorphism is Theorem~\ref{thm:relative-smooth-scissors}.
For the last two groups use respectively proper pairs over $S$ with
the pair-cut and boundary relations, and smooth sources proper over
$S$ with the relative primary blow-up relation.  In both groups impose
split additivity and use only relations whose diagrams lie in
$\mathsf{AC}_{\mathcal R}/S$.

The first hypothesis gives a completion of every smooth basic source.
The third makes the pair class independent of the completion by the
boundary relation.  The second gives simultaneous completions for
smooth closed cuts, so the pair-cut relation gives additivity.
In particular, even if the open of a proper pair is not basic, one
may successively remove closed strata of a smooth basic frontier
stratification as in Lemma~\ref{lem:app-frontier-peeling}.  At each
step the remaining open again has a proper pair.  Common refinement
(Proposition~\ref{prop:app-compatible-smooth-refinement}) thus makes
the sum of the pair classes of the strata independent of the
stratification and additive for closed cuts.

Taking open complements recovers each scissors class, and successive
cuts recover the original pair from its open.  Finally,
Lemmas~\ref{lem:pair-cut-identity} and~\ref{lem:boundary-invariance}
apply over $S$ since all boundary strata and blow-ups remain proper
over $S$.  Thus inclusion--exclusion on the boundary and the
empty-boundary assignment are inverse as in
Theorem~\ref{thm:good-pairs-presentation}.
\end{proof}

Compact bases satisfy $(\mathrm{RCF})_S$ by the preceding constructions.

\section{Mixed-Hodge descent}
\label{app:mixed-hodge-descent}

\subsection{The logarithmic complex}
Let $j:U=M\setminus D\hookrightarrow M$ be a class-$\mathcal C$ good pair.
Write $P$ for the pole-number filtration, denoted by $W$ on the complexes
in Theorem~\ref{thm:log-mhc}, and reserve $W$ for the weights on cohomology.
The rational filtration is $P_mRj_*\mathbb Q_U=\tau_{\le m}Rj_*\mathbb Q_U$;
$F$ on $\Omega_M^\bullet(\log D)$ is the degree filtration.  For
$D^{[m]}=\coprod_{|I|=m}D_I$, put $\varepsilon_m|_{D_I}=\det(\mathbb Q^I)$.
In a coordinate polydisc where $D$ has equation $z_1\cdots z_\ell=0$,
the complement retracts onto $(S^1)^\ell$. The cohomology class dual
to the positively oriented $i$th circle is represented by
$(2\pi i)^{-1}dz_i/z_i$.  Wedges of $m$ such generators index the
summands on the $m$-fold intersections.  Residue removes the logarithmic
factors in order and restricts their coefficient to $D_I$.  It sends
$F^a$ to $F^{a-m}$, with rational normalization $(2\pi i)^{-m}$.
Replacing $z_i$ by a unit times $z_i$ adds a regular differential,
which vanishes in the pole-graded piece, and permuting the factors acts
through $\varepsilon_m$.  This identifies the degree-$k$ cohomology of
that piece with $H^{k-m}(D^{[m]},\varepsilon_m)(-m)$.  This group is pure
of weight $k+m$ by Fujiki's theorem on the compact strata
\cite[pp.~249--250]{Fujiki}.  Hence $P_m$ induces $W_{k+m}$ on $H^k(U)$.
In the pole spectral sequence $E_1^{-m,q}=H^{q-2m}(D^{[m]},\varepsilon_m)(-m)$,
$d_1$ is the alternating Gysin map.  Each row has weight $q$, so all
$d_r$ for $r\ge2$ vanish.  The Hodge spectral sequence degenerates at $E_1$
\cite[\S8.1.9(iv)--(v)]{DeligneHodgeIII}.

\subsection{Compactification independence and morphisms}
\label{app:boundary-comparison}
Let $q:(T,E)\to(M,D)$ be a boundary modification inducing the identity
on $U$.  Write $K$ for a filtered derived global-sections model of the
logarithmic mixed-Hodge complex of either pair.  Pullback represents the
identity on $R\Gamma(U,\mathbb Q)$, so it induces an isomorphism of mixed
Hodge structures.  On the complex models, Hodge $E_1$-degeneration
identifies the cohomology of $\operatorname{Gr}_F^a K$ functorially with
$\operatorname{Gr}_F^a H^*(U,\mathbb C)$.  Thus $q^*$ is an $F$-filtered
quasi-isomorphism.  In total degree $n$ on either global model,
\[
 (\operatorname{Dec}P)_wK^n
 =P_{w-n}K^n\cap d^{-1}(P_{w-n-1}K^{n+1}).
\]
Deligne's page shift \cite[Proposition~1.3.4]{DeligneHodgeII} gives
\[
 H^n(\operatorname{Gr}^{\operatorname{Dec}P}_wK)
 \simeq E_2^{n-w,w}(K,P)\simeq\operatorname{Gr}^W_w H^n(U).
\]
Consequently $q^*$ is a $\operatorname{Dec}P$-filtered quasi-isomorphism
on both the rational and complex models and identifies the raw pole
spectral sequences from $E_2$ onward.

Why does the comparison start at $E_2$?  Blow up a point on the
boundary line $L\subset\mathbf P^2$.  The complement
remains $\mathbf A^2$, while $E_1^{0,2}$ has ranks one and two on the
successive models.  Downstairs the weight-two Gysin map sends $[L]$ to the line class.
Upstairs the strict transform and the exceptional curve map to $h-e$
and $e$, where $h$ is the pullback of the line class and $e$ is the
exceptional class.
Both maps are isomorphisms, giving $E_2^{0,2}=0$ in both cases.  Thus
boundary pullback can change the cohomology of $\operatorname{Gr}^P$.

For a map of smooth basic objects, take a resolved graph $(q,g)$ as in
Theorem~\ref{thm:smooth-basic-mhs}.  The map $(q^*)^{-1}g^*$ on mixed
Hodge structures is independent of the graph by common domination.

\subsection{Finite cubical comparison}
Under $(\mathrm{FMHD})$ in Section~\ref{sec:mixed-hodge-realizations},
form the simple of the commuting logarithmic cochains of a finite proper
cubical augmentation.  Use the zero complex on components contained in
the boundary.  In cubical degree $p$, the summand $K_p[-p]$ carries
$F^aK_p[-p]$ and $P_{m+p}K_p[-p]$ at levels $a$ and $m$.  Rational
descent computes $R\Gamma(X,\mathbb Q)$.  Finite iterated comparisons,
which may change cubical shape, give path-independent identifications
satisfying the cocycle identity after common good truncation.  Clause~(4)
imposes this comparison on diagrams of maps, products, cuts and covers.
For a finite filtration, additivity determines the Euler class from
the strata.  To construct a compact-support complex of the whole space
by successive extensions one also needs mixed-Hodge lifts of the
connecting maps $R\Gamma_c(Z,\mathbb Q)\to R\Gamma_c(U,\mathbb Q)[1]$
for the successive closed--open decompositions.

\subsection{Compact supports and smooth-basic duality}
\label{app:smooth-basic-duality}
Let $(M,D)$ be a compact witness for $U$, with $D$ closed analytic.
Write $j:U\hookrightarrow M$ and $i:D\hookrightarrow M$ for the
inclusions.  The exact sequence
\[
 0\longrightarrow j_!\mathbb Q_U\longrightarrow\mathbb Q_M
 \longrightarrow i_*\mathbb Q_D\longrightarrow0
\]
identifies $H_c^k(U,\mathbb Q)$ with $H^k(M,D;\mathbb Q)$.
When $M$ is of class $\mathcal C$ we use Fujiki's relative mixed
Hodge structure on this group
\cite[Proposition~1.4.1 and the following paragraph, p.~638]{Fujiki1980}.
A common graph refinement acts by the identity on the open part,
so these identifications are independent of the witness.

Suppose now that $U$ is smooth of pure dimension $d$ and $(M,D)$ is
a class-$\mathcal C$ good compactification.
Theorem~\ref{thm:smooth-basic-mhs} identifies the ordinary structure.
Fujiki's cup product followed by integration then gives
\[
 H_c^k(U,\mathbb Q)\simeq H^{2d-k}(U,\mathbb Q)^\vee(-d)
 \quad\text{in }\mathsf{MHS}_{\mathbb Q}
\]
\cite[\S1.5 and Theorem~1.7.1]{Fujiki1980}.  For disconnected $U$ one sums
the traces on its components.

\section{Double-complex conventions and zigzag calculus}
\label{app:double-complex-conventions}

For $a\in A^{p,q}$, write $|a|=p+q$.  The arrows $\partial$ (right) and
$\bar\partial$ (up) square to zero and anticommute.  Both tensor differentials
use total degree: for $\delta=\partial,\bar\partial$,
\[
 \delta(a\otimes b)=\delta a\otimes b+(-1)^{|a|}a\otimes\delta b.
\]
The first Fr\"olicher sequence starts with $H_{\bar\partial}$, the second
with $H_\partial$.  Their page-$\ell$ differentials have bidegrees
$(\ell,1-\ell)$ and $(1-\ell,\ell)$, respectively.  Conjugation
interchanges the two sequences and reflects every shape across the diagonal.

A bounded double complex over $\mathbb C$ splits into squares and zigzags
\cite[Theorem~3]{Stelzig2019}.  To compute their multiplicities for a
finite-dimensional $A$, use the following conventions
(Theorem~\ref{thm:zigzag-coefficients}).
\begin{itemize}
\item A square with lower left vertex $(p,q)$ has multiplicity
$\operatorname{rank}(\partial\bar\partial:A^{p,q}\to A^{p+1,q+1})$.
Each square based at $(p,q)$ contributes one to this rank. All other
indecomposable summands contribute zero. Squares disappear on both first pages.
\item An even zigzag $S_{i,\ell}^{p,q}$ has $2\ell$ vertices and multiplicity
$\operatorname{rank}d_{i,\ell}^{p,q}$, where $(p,q)$ is the source of the
differential in sequence $i$.  At length two these are the arrows
$\mathsf H_{p,q}$ (right) and $\mathsf V_{p,q}$ (up), in that order.
\item For an odd zigzag $S_d^{p,q}$ the multiplicity is
$\dim\operatorname{gr}_{F_1}^p\operatorname{gr}_{F_2}^q H_{\mathrm{dR}}^d(A)$,
where $F_1,F_2$ come from columns and rows.  The endpoints are $(p,d-p)$ and
$(d-q,q)$.  Both are sources for $p+q<d$ and sinks for $p+q>d$.
When $p+q=d$ they coincide in a dot $D_{p,q}$, whose multiplicity also equals
$\operatorname{rank}(H_{BC}^{p,q}\to H_A^{p,q})$.
\end{itemize}

The effective page-$r$ class retains all odd zigzags and the even zigzags
with $\ell\ge r$ in the first quadrant \cite[Proposition~11 and Corollary~18]{Stelzig2019}.
For forms on a compact complex manifold the finite reduction of
Theorem~\ref{thm:finite-reduction} gives these same coefficients.
For the minimal models and their products see
Section~\ref{sec:zigzags-minimal}, and for the maps between pages
see Section~\ref{sec:motivic-frolicher}.

\section{Exact calculations}
\label{app:exact-computations}

\subsection{Projective and blow-up normalizations}
The two dots of $\mathbf P^1$ give $[\mathcal A_{\mathbf P^1}]_1=1+\tau$,
hence $\mu_{\mathrm{bar}}(\mathbb L)=\tau$.  The blow-up of
$\mathbf P^2$ at a point has barcode $1+2\tau+\tau^2$.

\subsection{The scalar Hopf surface}
The eight basis elements of the scalar Hopf model give
$D_{0,0}\oplus L^-\oplus L^+\oplus D_{2,2}$.
Counting the sinks and sources gives five Bott--Chern and five Aeppli
classes.  Section~\ref{sec:bc-a-frobenius} applies the same count
to the tensor square.

\subsection{A six-weight segment realization}
\label{app:six-weight-lvm}

For the absolute zero divisor of Section~\ref{sec:absolute-lvm-zero-divisors},
we realize the product of a scalar Hopf surface and an elliptic curve
as an LVM quotient. Let $0<|\zeta|,|p|<1$ and choose logarithms with
\[
a=\frac{\log\zeta}{2\pi i},
\qquad
b=\frac{\log p}{2\pi i}.
\]
Their imaginary parts are nonzero.  The four vectors
\[
(a,0),\quad (1,0),\quad (0,1),\quad (0,b)
\]
are real-linearly independent in $\mathbb C^2\cong\mathbb R^4$.  Put
\[
c=-\frac15(1+a,1+b)
\]
and consider the six weights
\[
\begin{aligned}
\Lambda_1=\Lambda_2&=c+(a,0),
&\Lambda_3&=c,\\
\Lambda_4&=c+(1,0),
&\Lambda_5&=c+(0,1),\\
\Lambda_6&=c+(0,b).&&
\end{aligned}
\]
They satisfy the positive convex relation
\[
\frac1{10}\Lambda_1+\frac1{10}\Lambda_2
+\frac15\sum_{j=3}^{6}\Lambda_j=0.
\]
The five distinct points form a real affine simplex containing the origin in its interior.  The labels $3,4,5,6$ are indispensable, and either copy of the repeated first point may be deleted without changing the convex hull.  The visible complex on the labels $1,2$ is therefore $S^0$.  Every convex relation uses all five distinct points, so its support contains at least five labels; weak hyperbolicity follows for the $\mathbb C^2$-action.

Use the chart in which the coordinate associated with $\Lambda_3$ is one.  The admissible open set is
\[
(\mathbb C^2\setminus\{0\})\times(\mathbb C^*)^3,
\]
and the affine $\mathbb C^2$-action is
\[
(T_1,T_2)\cdot(z_1,z_2,t_4,t_5,t_6)
=
\bigl(e^{aT_1}z_1,e^{aT_1}z_2,
      e^{T_1}t_4,e^{T_2}t_5,e^{bT_2}t_6\bigr).
\]
The equations $t_4=t_5=1$ define a global slice modulo the lattice $(2\pi i\mathbb Z)^2$.  Its two generators act by
\[
(z,u)\longmapsto(\zeta z,u),
\qquad
(z,u)\longmapsto(z,pu).
\]
Hence the LVM quotient is
\[
\frac{(\mathbb C^2\setminus\{0\})\times\mathbb C^*}
     {\langle(z,u)\mapsto(\zeta z,u),\ (z,u)\mapsto(z,pu)\rangle}
\cong
H_\zeta\times(\mathbb C^*/p^{\mathbb Z}).
\]
The visible complex $S^0$ is dual to a segment.

\subsection{The Iwasawa manifold and the nilmanifold pair}
\label{app:invariant-form-checks}

For the Iwasawa manifold let $h=(1,2,2,1)$ as in
Theorem~\ref{thm:iwasawa-barcode}. The $h_ph_q$ dots at $(p,q)$ contribute
to both tables. Vertical cohomology also counts both ends of each
horizontal arrow, while Bott--Chern cohomology counts the sinks of
both orientations. Thus the two matrices in the theorem have entries
\[
 h_{\bar\partial}^{p,q}=h_ph_q+(\delta_{p1}+\delta_{p2})h_q,\qquad
 h_{BC}^{p,q}=h_ph_q+\delta_{p2}h_q+\delta_{q2}h_p.
\]
The six arrows in each direction give the first differentials in the
respective sequences. Only the thirty-six dots contribute to total
cohomology, with Betti vector $(1,4,8,10,8,4,1)$.

For the nilmanifold pair of Theorem~\ref{thm:equal-shadows-distinct-classes},
write $A$ for either invariant exterior algebra. In total degree $k$ put
$B=dA^{k-1}$, $Z_p=\ker d\cap F_1^p A^k$ and
$Z'_q=\ker d\cap F_2^q A^k$. The images of $B+Z_p$ and $B+Z'_q$
in $A^k/B$ are the two filtered cohomology spaces. Their intersection
has dimension
\[
 J_{pq}^k
 =\dim(B+Z_p)+\dim(B+Z'_q)-\dim(B+Z_p+Z'_q)-\dim B .
\]
Use the ordered exterior generators
$(\omega^1,\omega^2,\omega^3,\bar\omega^1,\bar\omega^2,\bar\omega^3)$.
Denote these generators by $e_1,\ldots,e_6$ and put $e_{ij}=e_i\wedge e_j$. The two nonzero columns in degree one are
\[
 de_3=e_{12}+e_{14}+D e_{25},\qquad
 de_6=e_{45}-e_{14}-\bar D e_{25}.
\]
In higher degrees apply the Leibniz rule. The columns of the degree-$(k-1)$
matrix span $B$. To obtain $Z_p$, restrict the degree-$k$ matrix to
monomials with at least $p$ holomorphic factors and take its kernel.
For $Z'_q$ use at least $q$ antiholomorphic factors. The only differences in $J^k_{pq}$ occur at $p=q=2$,
in the degrees shown. The columns headed $D_+$ and $D_-$ give
$\dim(B+Z_2+Z'_2)$ for the two parameters.
\[
\begin{array}{c|cc|cc|cc}
 k&\dim B&\dim(B+Z_2)=\dim(B+Z'_2)&D_+&D_-&
 J_{22}^k(X_+)&J_{22}^k(X_-)\\ \hline
 2&2&3 &3 &4 &1&0\\
 3&5&10&15&14&0&1\\
 4&5&12&12&13&7&6
\end{array}
\]
The multiplicity of the odd zigzag with jumps $(p,q)$ in degree $k$ is
\[
 J^k_{pq}-J^k_{p+1,q}-J^k_{p,q+1}+J^k_{p+1,q+1}.
\]
Thus in degrees two and four the difference has coefficient $+1$ at
$(1,1),(2,2)$ and $-1$ at $(1,2),(2,1)$. In degree three the signs are
reversed. These are precisely the odd summands of $T_+-T_-$. The residual
complexes on either side each have Betti polynomial $2t^2+2t^3+2t^4$.
In degree two a length-five zigzag and a dot on $X_+$ account for the
same two dimensions as two length-three zigzags on $X_-$.

The parameters $D_+=1$ and $D_-=\frac12+\frac i2$ lie in the two
$\mathfrak h_5$ cases of \cite[Example~4.8]{ChenNilmanifolds}.
For the full invariant-form complexes the common Betti vector is
$(1,4,8,10,8,4,1)$.  With rows indexed by $q$ and columns by $p$,
the common bidegree tables are
\[
\begin{array}{c@{\qquad}c@{\qquad}c}
 (h^{p,q}_{\bar\partial}) & (h^{p,q}_{BC}) & (h^{p,q}_{A}) \\[3pt]
 \begin{pmatrix}
 1&2&1&1\\2&5&4&2\\2&4&5&2\\1&1&2&1
 \end{pmatrix} &
 \begin{pmatrix}
 1&2&1&1\\2&4&6&2\\1&6&7&3\\1&2&3&1
 \end{pmatrix} &
 \begin{pmatrix}
 1&3&2&1\\3&7&6&1\\2&6&4&2\\1&1&2&1
 \end{pmatrix}.
\end{array}
\]
By conjugation the $\partial$-cohomology table is the transpose of the first matrix.  The Bott--Chern and Aeppli dimensions
each sum to $43$. Each first page has total dimension $36$, equal to the
sum of the Betti numbers. Both sequences therefore degenerate at $E_1$,
and there are no even zigzags to add to the difference.  In particular $b_2=8$ on
both manifolds.  The two lines $F_1^2H^2$ and $F_2^2H^2$ span one
dimension on $X_+$ and two on $X_-$, a distinction invisible in all
three tables.

\section*{Acknowledgments}
The authors used OpenAI's Codex to help revise the exposition and
proofs and to check references.  They used Anthropic's Claude for
critical readings of earlier drafts.  Both tools also assisted with
exact arithmetic checks of the finite calculations.

\input{main.bbl}

\end{document}

%% file: main.bbl
\providecommand{\bysame}{\leavevmode\hbox to3em{\hrulefill}\thinspace}
\providecommand{\MR}{\relax\ifhmode\unskip\space\fi MR }
\providecommand{\MRhref}[2]{%
  \href{http://www.ams.org/mathscinet-getitem?mr=#1}{#2}
}
\providecommand{\href}[2]{#2}